\documentclass[10pt,a4paper,reqno]{amsart}
\usepackage[T1]{fontenc}
\usepackage{lmodern}
\usepackage{amsmath,amssymb}
\usepackage[a4paper,textwidth=155mm,textheight=243mm,centering,headsep=7mm]{geometry}
\usepackage[protrusion=true,expansion=false]{microtype}
\usepackage[hidelinks,unicode]{hyperref}
\hypersetup{
  pdftitle={Complete Monotonicity, Logarithmic Complete Monotonicity and Stieltjes Transforms in a Problem of Qi, Guo and Chen},
  pdfauthor={Valmir Krasniqi},
  pdfkeywords={gamma function, complete monotonicity, logarithmic complete monotonicity, Stieltjes transform, Volterra equation, quadratic convergence}}
\newtheorem{theorem}{Theorem}[section]
\newtheorem{proposition}[theorem]{Proposition}
\newtheorem{lemma}[theorem]{Lemma}
\newtheorem{corollary}[theorem]{Corollary}
\newtheorem{conjecture}[theorem]{Conjecture}
\numberwithin{equation}{section}
\newcommand{\R}{\mathbb{R}}
\newcommand{\dd}{\,\mathrm{d}}
\newcommand{\CM}{\mathrm{CM}}
\newcommand{\LC}{\mathrm{LC}}
\newcommand{\St}{\mathcal{S}}
\newcommand{\pos}{(0,\infty)}
\newcommand{\DOI}[1]{\href{https://doi.org/#1}{\textup{doi:}#1}}
\begin{document}
\title[The gamma function problem of Qi, Guo and Chen]
{Complete monotonicity, logarithmic complete\\
monotonicity and Stieltjes transforms in a\\
problem of Qi, Guo and Chen}
\author{Valmir Krasniqi}
\address{Institute of Science, Technology, Engineering and Mathematics (STEM),\newline
Rr. Nekibe Kelmendi Nr. 26, 10000 Prishtin\"e, Republic of Kosovo\newline
Member of the National Council of Science of the Republic of Kosovo}
\email{valmir@stem-ks.org}

\begin{abstract}
We answer a question of Qi, Guo and Chen (2006) by determining when
$x^{-c}\Gamma(1+x)^{1/x}(1+a/x)^{x+b}$ is completely monotone,
logarithmically completely monotone or a Stieltjes transform on
$(0,\infty)$. For $a>0$ and $c\geq1$ the first two properties hold
precisely for $b\geq\alpha_a(c)$ and $b\geq\beta_a(c)$, respectively.
We prove the strict separation
$-c+ae^{-2-c/a}<\alpha_a(c)<\beta_a(c)$.
A unique maximizer determines $\beta_a(c)$. We characterize
$\alpha_a(c)$ implicitly by the vanishing of the minimum of an
inverse Laplace density on an explicit compact interval.
For $0<a\leq1$ and every $c\geq1$ this density has a unique positive
zero at the threshold, and the zero is double. For $c>1$ the zero
and the threshold are real analytic functions of $c$.
We conjecture that $1/(c+\alpha_a(c))$ is a Bernstein function of $c$.
Its first derivative is positive, and each higher derivative has
the predicted sign for sufficiently small $a$ or sufficiently large $c$.
A decreasing Newton iteration converges quadratically for all
$a>0$ and $c\geq1$, even when uniqueness of the minimizer is unknown.
For $a=c=1$ a rational starting value gives $0<e_{n+1}<e_n^2$
from the first step. We also characterize the Stieltjes property
of the logarithm.
\end{abstract}
\maketitle

\section{The problem and the main results}\label{sec:intro}

By Stirling's formula, the geometric mean $(n!)^{1/n}$ of the
first $n$ positive integers is asymptotic to $n/e$. Since
$(1+1/n)^n\to e$, the product of $(n!)^{1/n}/n$ and $(1+1/n)^n$
tends to one. Its continuous analogue is
\[
 \Phi(x)=\dfrac{\Gamma(x+1)^{1/x}}{x}
              \left(1+\dfrac1x\right)^x,\qquad x>0.
\]
Qi, Guo and Chen \cite[Theorem~1.1]{QGC06} proved that $\Phi$
decreases to one and that the derivatives of $\log\Phi$ alternate
strictly in sign. In particular, $\Phi(x)>1$ gives
\[
 \Gamma(x+1)^{1/x}>x\left(1+\dfrac1x\right)^{-x}.
\]
How far can one decrease the exponent $x$ in $\Phi$ without losing
these derivative inequalities? Replacing $x$ by $x-\lambda$ in the
exponent leads to two different optimal shifts, according as one
tests the derivatives of the product or those of its logarithm.

Both questions are special cases of a problem of Qi, Guo and Chen
\cite[p.~84, formula~(11)]{QGC06} concerning the three-parameter family
\begin{equation}\label{eq:F}
 F(x)=F_{a,b,c}(x)=\dfrac{[\Gamma(x+1)]^{1/x}}{x^c}
              \left(1+\dfrac{a}{x}\right)^{x+b},
 \qquad x>0.
\end{equation}

\smallskip
\noindent\textbf{Open problem} (Qi, Guo and Chen, 2006~\cite[\S\,3, p.~87]{QGC06}).
\emph{``Under what conditions on $a$, $b$ and $c$ is the function $F(x)$
defined by (11) completely monotonic, or logarithmically completely monotonic,
or a Stieltjes transform on $(0,\infty)$?''}
\smallskip

Here (11) refers to \eqref{eq:F}. We give the parameter set for each
of the three properties separately. We take $a\geq0$ and $b,c\in\R$.
For $a<0$
the base $1+a/x$ is negative on $(0,-a)$, where $x+b$ takes
noninteger values, so the expression does not define a real function
on the whole positive half-line.

The distinction between the two optimal shifts persists throughout
the family. For every $a>0$ and $c\geq1$ there is a nonempty interval
of $b$ for which $F_{a,b,c}$ is completely monotone but fails to be
logarithmically completely monotone. The strict bounds in
\eqref{eq:order} identify the separation between the endpoints of
this interval, which is given in \eqref{eq:cmgap}.

\begingroup
\setlength{\abovedisplayskip}{2.1pt plus 2pt minus 1pt}
\setlength{\belowdisplayskip}{\abovedisplayskip}
\subsection*{Definitions}
For the first three classes we follow the conventions of \cite[Definitions~1--2, formula~(9)]{QGC06}.
A function $f\in C^\infty(0,\infty)$ is \emph{completely monotone}
($f\in\CM$) if
\[
 (-1)^n f^{(n)}(x)\geq0
 \qquad (x>0,\ n=0,1,2,\ldots).
\]
A positive smooth function $f$ is \emph{logarithmically completely
monotone} ($f\in\LC$) if
\[
 (-1)^n(\log f)^{(n)}(x)\geq0
 \qquad (x>0,\ n=1,2,\ldots).
\]
The first definition requires $f\geq0$ at order zero. The second
places no sign restriction on $\log f$ itself. We write
$\CM_{\mathrm{s}}$ and $\LC_{\mathrm{s}}$ for the corresponding
strict classes, with all the indicated inequalities strict. In
particular, $f\in\LC_{\mathrm{s}}$ if and only if
\[
 (-1)^n(\log f)^{(n)}(x)>0\qquad(x>0,\ n=1,2,\ldots).
\]
Equivalently, $-(\log f)'\in\CM_{\mathrm{s}}$. Likewise, $f\in\LC$
if and only if $-(\log f)'\in\CM$. In general
$\LC_{\mathrm{s}}\subsetneq\LC$, since $f(x)=e^{-x}$ belongs to
$\LC$ and $(\log f)''=0$. For \eqref{eq:F} the two conditions
coincide by Lemma~\ref{lem:criterion}.

A \emph{Stieltjes transform} ($f\in\St$) admits a representation
\[
 f(x)=d+\int_{[0,\infty)}\dfrac{\dd\mu(s)}{x+s}
 \quad(x>0),\qquad
 \int_{[0,\infty)}\dfrac{\dd\mu(s)}{1+s}<\infty ,
\]
where $d\geq0$ and $\mu$ is a nonnegative Borel measure on
$[0,\infty)$. Dominated convergence gives $d=f(+\infty)$.
An atom at the origin contributes $\mu(\{0\})/x$.

A nonnegative function $f\in C^\infty(0,\infty)$ is a
\emph{Bernstein function} ($f\in\mathrm{BF}$) if
\[
 (-1)^{n-1}f^{(n)}(x)\geq0
 \qquad (x>0,\ n=1,2,\ldots).
\]
Equivalently, $f'\in\CM$. On $(1,\infty)$ we apply this definition
to the translate $u\mapsto f(1+u)$, $u>0$.

\subsection*{Relations between the classes}\label{knownclasses}
The classical inclusions on $\pos$ are
\[
 \St\setminus\{0\}\ \subsetneq\ \LC\ \subsetneq\ \CM
\]
(see Berg \cite[Theorems~1.1 and~1.2]{Berg} and Guo, Li and Qi
\cite[formula~(1.5)]{GLQ}). Every nonzero Stieltjes transform is
positive and belongs to $\LC$ by Berg's theorem. The zero function
itself belongs to $\St$ and $\CM$ and has no logarithm.

For the second inclusion, put $g=-(\log f)'$ with $f\in\LC$.
Leibniz's rule applied to $f'=-gf$ gives
\[
 (-1)^{n+1}f^{(n+1)}
 =\sum_{k=0}^n\binom nk
   \bigl((-1)^k g^{(k)}\bigr)
   \bigl((-1)^{n-k}f^{(n-k)}\bigr).
\]
Since $f>0$ and $g\in\CM$, induction gives $f\in\CM$. For
$g\in\CM_{\mathrm{s}}$ the term $k=n$ is strictly positive, proving
$\LC_{\mathrm{s}}\subseteq\CM_{\mathrm{s}}$.
For a positive smooth $f$, Horn's infinite divisibility criterion
\cite[Theorem~4.4]{Horn}, in the formulation of Berg
\cite[Theorem~1.1]{Berg}, reads
\[
 f\in\LC\quad\Longleftrightarrow\quad
 f^p\in\CM\quad\text{for every }p>0.
\]
Indeed, if $f\in\LC$, then $\log(f^p)=p\log f$ gives
$f^p\in\LC\subseteq\CM$. Conversely, $(f^p-1)/p\to\log f$ with
all derivatives as $p\downarrow0$, by smoothness of $e^{p\log f(x)}$
in $(p,x)$. At every order $n\geq1$ the sign passes to the limit.

Both inclusions are proper. For $f(x)=x^{-2}$ one has
$-(\log f)'=2/x$, hence $f\in\LC_{\mathrm{s}}$. If $u\in\St$ then
$xu(x)$ is nondecreasing, since $x/(x+s)$ is nondecreasing for every
$s\geq0$. As $xf(x)=1/x$ decreases, $f\notin\St$.
For the second inclusion take $h(x)=1+2e^{-x}\in\CM_{\mathrm{s}}$.
Writing $q=-(\log h)'$, we have
\[
 q(x)=\dfrac{2}{2+e^x},\qquad
 q''(x)=\dfrac{2e^x(e^x-2)}{(2+e^x)^3}<0
 \qquad(0<x<\log 2).
\]
Thus $q\notin\CM$ and $h\notin\LC$.
The Stieltjes property need not pass to the logarithm either.
A unit mass at zero gives $1/x\in\St$, whereas $-\log x<0$ for
$x>1$ rules out $-\log x\in\St$.

\subsection*{Necessary conditions and dependence on the shift}
For $a>0$, Stirling's formula and the expansion
$\log\Gamma(1+x)=-\gamma_{\rm E} x+O(x^2)$ at zero give
\[
 F_{a,b,c}(x)\sim e^{a-1}x^{1-c}\quad(x\to\infty),\qquad
 F_{a,b,c}(x)\sim e^{-\gamma_{\rm E}}a^b x^{-(b+c)}\quad(x\downarrow0),
\]
where $\gamma_{\rm E}$ denotes Euler's constant. A positive
nonincreasing function can neither diverge at infinity nor tend to
zero at the left endpoint. This proves the necessary conditions
$c\geq1$ and $b+c\geq0$ of S.~Guo and F.~Qi \cite[Theorem~1]{GQ09}.
In fact $b+c>0$ is necessary. At $b=-c$ we have
\[
 \log F_{a,-c,c}(x)
 =\dfrac{\log\Gamma(1+x)}x+x\log(1+a/x)-c\log(x+a).
\]
The first term extends analytically through zero. The derivative of
the sum is $\log(a/x)+O(1)$ as $x\downarrow0$, hence positive for
all sufficiently small $x$.
\par\endgroup

Increasing $b$ by $u>0$ multiplies $F_{a,b,c}$ by $(1+a/x)^u$.
This factor belongs to $\LC_{\mathrm{s}}$, since
\[
 -\dfrac{\mathrm{d}}{\mathrm{d}x}\log\bigl((1+a/x)^u\bigr)
 =u\left(\dfrac1x-\dfrac1{x+a}\right)
 =u\int_0^\infty e^{-xt}(1-e^{-at})\dd t.
\]
Leibniz's rule and additivity of the logarithm show that $\CM$ and
$\LC$, respectively, are closed under multiplication. Membership in
either class is therefore preserved as $b$ increases. For $a=c=1$
the result for $\Phi$ covers $b\geq0$, while the endpoint argument
excludes $b\leq-1$. The two thresholds lie strictly between these
values.

\subsection*{Main results}
For $a\geq0$ and $t>0$, write $w_a(t)=1-e^{-at}$ and set
\begin{equation}\label{eq:T}
 T(t)=t\int_t^\infty \dfrac{\mathrm{d}u}{u(e^u-1)},
 \qquad A_a(t)=T(t)+\dfrac{w_a(t)}t-ae^{-at}.
\end{equation}

\begin{theorem}\label{thm:main}
Let $a\geq0$ and $b,c\in\R$. Then $F_{a,b,c}\in\LC$ if and only if
$F_{a,b,c}\in\LC_{\mathrm{s}}$. For $a=0$ the sole condition is $c\geq1$.
For $a>0$ the necessary and sufficient conditions are
\begin{equation}\label{eq:range}
 c\geq1,\qquad b\geq\beta_a(c).
\end{equation}
For each $a>0$ and $c\geq1$, the equation
\begin{equation}\label{eq:root}
 C_a(t)=c,\qquad C_a(t)= A_a(t)-\dfrac{e^{at}-1}{a}A_a'(t),
\end{equation}
has a unique positive solution $\tau=\tau_a(c)$, and
\begin{equation}\label{eq:beta}
 \beta_a(c)=\dfrac{A_a(\tau)-c}{1-e^{-a\tau}}
           =\dfrac{e^{a\tau}}{a}A_a'(\tau).
\end{equation}
\end{theorem}

\begin{theorem}\label{thm:st}
Let $a\geq0$ and $b,c\in\R$. Then $F_{a,b,c}\in\St$ if and only if
$(a,b,c)$ satisfies one of the conditions
\begin{equation}\label{eq:strange}
 \begin{array}{lll}
 a=0,   & c=1,              & b\in\R,\\
 0<a<1, & c=1,              & a-1\leq b\leq0,\\
 a=1,   & 1\leq c\leq 3/2,  & b=1-c .
 \end{array}
\end{equation}
The logarithm $\log F_{a,b,c}$ belongs to $\St$ if and only if
\begin{equation}\label{eq:logrange}
 c=1,\qquad a\geq1,\qquad b\geq a-1+\dfrac{\lceil a\rceil-1}{a}.
\end{equation}
Thus $F_{a,b,c}$ and $\log F_{a,b,c}$ both belong to $\St$ exactly
when $(a,b,c)=(1,0,1)$.
\end{theorem}

For ordinary complete monotonicity, fix $a>0$ and $c\geq1$.
Let $D_b$ denote the continuous density on $\pos$
determined by
\begin{equation}\label{eq:cmintro}
 e^{1-a}F_{a,b,c}(x)=\mathbf{1}_{\{c=1\}}+
                  \int_0^\infty e^{-xt}D_b(t)\dd t.
\end{equation}
The density may change sign. The absolutely convergent convolution
series \eqref{eq:cmseries} gives $D_b$ explicitly.
The interval $[r_0,U_0]$ in \eqref{eq:cmwindow} depends only on
$a$ and $c$.

\begin{theorem}\label{thm:cm}
Let $a\geq0$ and $b,c\in\R$. Then $F_{a,b,c}\in\CM$ if and only if
$F_{a,b,c}\in\CM_{\mathrm{s}}$. For $a=0$ the sole condition is $c\geq1$.
For $a>0$ the necessary and sufficient conditions are
\begin{equation}\label{eq:cmrange}
 c\geq1,\qquad b\geq\alpha_a(c).
\end{equation}
For each $a>0$ and $c\geq1$, the equation
\begin{equation}\label{eq:cmroot}
 \min_{r_0\leq t\leq U_0}D_b(t)=0
\end{equation}
has a unique solution $b=\alpha_a(c)$ in $(-c+ae^{-2-c/a},a)$.
Moreover,
\begin{equation}\label{eq:order}
 -c+ae^{-2-c/a}<\alpha_a(c)<\beta_a(c).
\end{equation}
\end{theorem}

In particular, for every $a>0$ and $c\geq1$,
\begin{equation}\label{eq:cmgap}
 F_{a,b,c}\in\CM\setminus\LC
 \quad\Longleftrightarrow\quad \alpha_a(c)\leq b<\beta_a(c).
\end{equation}
Proposition~\ref{prop:finite} characterizes $\alpha_a(c)$ as the
largest of finitely many candidate values obtained from two analytic
equations and a derivative bound. Proposition~\ref{prop:cmexample}
gives a rational triple satisfying \eqref{eq:cmgap}.

Uniqueness of the threshold leaves open how many points attain the
minimum in \eqref{eq:cmroot}. For $0<a\leq1$ we settle this question
first at $c=1$ by a Stieltjes representation, then for $c>1$ by a
convolution that keeps $d=b+c$ fixed. Primes on $D_b$ denote
derivatives in $t$ and dots denote derivatives in $b$.

\begin{samepage}
\begin{theorem}\label{thm:contact}
Suppose that $0<a\leq1$ and $c\geq1$.
Put $\alpha=\alpha_a(c)$. The system
\begin{equation}\label{eq:stationaryCM}
 D_b(t)=D_b'(t)=0,\qquad b>-c,\quad t>0,
\end{equation}
has exactly one solution $(\alpha,t_{a,c})$. The point $t_{a,c}$
lies in $(r_0,U_0)$ and is the unique global minimizer of $D_\alpha$
on $\pos$. More precisely,
\begin{equation}\label{eq:doubleCM}
 \begin{gathered}
 D_\alpha(t_{a,c})=D_\alpha'(t_{a,c})=0,\qquad
 D_\alpha''(t_{a,c})>0,\\
 D_\alpha(t)>0\qquad(t>0,\ t\ne t_{a,c}).
 \end{gathered}
\end{equation}
For fixed $0<a\leq1$, the functions $d_a(c)=c+\alpha_a(c)$ and
$c\mapsto t_{a,c}$ are real analytic on $(1,\infty)$ and satisfy
\[
 d_a'(c)<0,\qquad \partial_c t_{a,c}>0\qquad(c>1).
\]
For $c=1$, write $t_a=t_{a,1}$. If $0<a\leq1/2$ and $r_a$ is the
unique positive solution of $e^{ar}=1+r$, then
\[
 t_a>r_a>\dfrac{\log(1/a)}a .
\]
In particular, $a t_a\to\infty$ as $a\downarrow0$. For $a=c=1$ we have
$e^{-4}<t_1<21/10$.
\end{theorem}
\end{samepage}

The two equations in \eqref{eq:stationaryCM} determine the
threshold and the point of contact simultaneously. At their common
zero the Jacobian determinant is
$\dot D_\alpha(t_{a,c})D_\alpha''(t_{a,c})>0$, as we show in
Section~\ref{sec:short}. Section~\ref{sec:bernstein} studies the reciprocal
$B_a(c)=1/d_a(c)$. We prove that $B_a'(c)>0$ and obtain
$aB_a''(c)\to-\psi'(c)$ as $a\downarrow0$, where
$\psi=\Gamma'/\Gamma$. We also prove the alternating signs of the
derivatives of each fixed order for sufficiently large $c$.

The lower bound for $t_a$ shows that no bounded interval contains
all contact points for $0<a\leq1$, even at $c=1$.
For $a=c=1$, put $\alpha=\alpha_1(1)$, $t_*=t_1$ and
$I=[e^{-4},25]$. At each step we take the smallest Newton correction
in $b$ as $t$ ranges over $I$. This choice avoids having to locate
$t_*$ in advance. To state the error bound, set
$v(t)=(1-e^{-t})/t$ for $t>0$, $v(0)=1$, and define
\[
 \mathcal C(t)=\int_0^t v(y)\dfrac{1-e^{-(t-y)}}{1-e^{-t}}\dd y
 \quad(t>0),\qquad \mathcal C_{25}=\mathcal C(25).
\]

\begin{samepage}
\begin{theorem}\label{thm:quadratic}
The two thresholds for $a=c=1$ satisfy
\begin{equation}\label{eq:shortorder}
 -\dfrac{69}{100}<\alpha_1(1)<\beta_1(1)<-\dfrac{171}{250}.
\end{equation}
If $b\geq\alpha$, then $\dot D_b(t)>0$ for all $t>0$. Define
\begin{equation}\label{eq:cmstep}
 R(b,t)=\dfrac{D_b(t)}{\dot D_b(t)},\qquad
 s(b)=\min_{t\in I}R(b,t),\qquad
 b_0=-\dfrac{171}{250},\quad b_{n+1}=b_n-s(b_n).
\end{equation}
The sequence $(b_n)$ decreases strictly to $\alpha$. Its errors
$e_n=b_n-\alpha$ satisfy, for $n\geq0$,
\begin{equation}\label{eq:cmsharp}
 0<e_{n+1}<\mathcal C(21/10)e_n^2<e_n^2,\qquad
 0<e_n<\left(\dfrac3{500}\right)^{2^n}.
\end{equation}
For $\alpha\leq b\leq b_0$, every minimizer of $R(b,\cdot)$ on
$I$ lies in $[e^{-4},21/10)$, and $\mathcal C(21/10)<999/1000$.
The order of convergence is exactly two, with
\begin{equation}\label{eq:cmasymptotic}
 \lim_{n\to\infty}\dfrac{e_{n+1}}{e_n^2}
 =\dfrac{\ddot D_\alpha(t_*)}{2\dot D_\alpha(t_*)}
 \in\bigl(0,\mathcal C(t_*)\bigr),\qquad
 \mathcal C(t_*)<\min\left\{\mathcal C(21/10),\dfrac{t_*}{2}\right\}.
\end{equation}
\end{theorem}
\end{samepage}
The proof first treats the whole interval $I$. This gives the estimates
\begin{equation}\label{eq:cmrate}
 \begin{aligned}
 0<e_{n+1}&<\mathcal C_{25}e_n^2,\qquad
                0<\mathcal C_{25}<\dfrac{751}{200}<4,\\
 0<e_n&<\dfrac1{\mathcal C_{25}}
       \left(\dfrac{3\mathcal C_{25}}{500}\right)^{2^n}
       \leq\dfrac14\left(\dfrac{3}{125}\right)^{2^n}.
 \end{aligned}
\end{equation}
Here $\mathcal C_{25}$ is the least constant $B$ for which
$(v*v)(t)\leq2Bv(t)$ on $[0,25]$. Locating the minimizers gives
the sharper bound \eqref{eq:cmsharp} for the same iteration.

The minimum in \eqref{eq:cmstep} is exact. Corollary~\ref{cor:integral}
replaces it by a logarithmic integral with a one-sided correction.
Theorem~\ref{thm:generaliteration} gives the quadratic iteration
for all $a>0$ and $c\geq1$. Its limiting error constant is a maximum
over the zeros of the density at the threshold.

For $\Phi_\lambda=F_{1,-\lambda,1}$ the two criteria become
\[
 \Phi_\lambda\in\LC_{\mathrm{s}}\ \Longleftrightarrow\
 \lambda\leq-\beta_1(1),\qquad
 \Phi_\lambda\in\CM_{\mathrm{s}}\ \Longleftrightarrow\
 \lambda\leq-\alpha_1(1).
\]
In particular,
\[
 \dfrac{171}{250}<-\beta_1(1)<-\alpha_1(1)<\dfrac{69}{100}.
\]
Numerically, $-\beta_1(1)\approx0.6841376178$ and
$-\alpha_1(1)\approx0.6854795886$. The gap is about $0.001342$.
The larger shift is determined by \eqref{eq:stationaryCM} at $a=c=1$,
and $-b_n$ approaches it from below. At this shift,
$\Phi_{-\alpha_1(1)}$ still decreases strictly to one. It follows
that for every $x>0$,
\[
 \Gamma(x+1)^{1/x}>x\left(1+\dfrac1x\right)^{-x-\alpha_1(1)}
 >x\left(1+\dfrac1x\right)^{-x-\beta_1(1)}
 >x\left(1+\dfrac1x\right)^{2/3-x}.
\]
The best shift for the pointwise inequality alone is a separate
question.

\subsection*{Earlier results}
At $a=0$ the family reduces to $G_c(x)=x^{-c}\Gamma(x+1)^{1/x}$.
Qi and Chen \cite[Theorem~2]{QC04} proved that $1+\log G_1$ is
strictly completely monotone and $G_1\in\LC_{\mathrm{s}}$.
Alzer and Berg \cite[remark following Theorem~3.2]{AB06} showed
that $G_1$ and $1/G_0$ are Stieltjes transforms and determined the
ranges of $c$ for which $G_c$ and $1/G_c$ are completely monotone.
Qi and Guo \cite[Theorems~3 and~4, p.~1286]{QG10} obtained the same
ranges for logarithmic complete monotonicity,
\[
 G_c\in\LC\ \Longleftrightarrow\ c\geq1,\qquad
 1/G_c\in\LC\ \Longleftrightarrow\ c\leq0.
\]
M.-Q. An \cite{An12} proved that the shifted quotient
$\Gamma(x+1)^{1/x}/(x+\delta)^c$ belongs to $\LC$ for $c\geq1$
and $0\leq\delta\leq1$. Setting $\delta=0$ recovers $G_c$.

As observed in \cite[p.~84]{QGC06}, $\Phi=F_{1,0,1}$ is the quotient
of the Stieltjes transforms $G_1(x)$ and $(1+1/x)^{-x}$.
A quotient of Stieltjes transforms can even be increasing, as
$(x+2)^{-1}/(x+1)^{-1}$ shows. Berg \cite[Theorem~1.3]{Berg}
proved that both $\Phi$ and $\log\Phi$ are Stieltjes transforms.
We extend his argument to \eqref{eq:F}, obtaining necessity from
the boundary values of an analytic logarithm. Guo, Li and Qi
\cite[Theorem~1.2]{GLQ} proved that $F_{1,0,c}$ belongs to $\LC$
exactly for $c\geq1$ and its reciprocal exactly for $c\leq0$.
They asked in \cite[Remark~1.1]{GLQ} whether $F_{1,0,c}$ or its
logarithm belongs to $\St$ for $c\ne1$. Theorem~\ref{thm:st}
excludes both possibilities.

Chen \cite[Theorem~4, p.~814]{Chen07} proved that
\[
 F_{1,-1/2,1}(x)=
 \dfrac{\Gamma(x+1)^{1/x}}{\sqrt{x(x+1)}}\left(1+\dfrac1x\right)^x
 \ \in\LC_{\mathrm{s}}.
\]
His factorization \cite[p.~822]{Chen07} extends to
\begin{equation}\label{eq:chenfactor}
 F_{a,b,c}(x)=\dfrac{\Gamma(x+1)^{1/x}}{(x+a)^c}
                     \left(1+\dfrac ax\right)^{x+b+c}.
\end{equation}
For $0<a\leq1$ and $c\geq1$, An's theorem \cite{An12} applies to
the first factor. By Qi, Niu and Cao \cite[Theorem~2]{QNC} and
Chen \cite[Lemma~2]{Chen07}, the second belongs to $\LC$ if
$b+c\geq a/2$. Hence $\beta_a(c)\leq a/2-c$ in this range.
Proposition~\ref{prop:threshold} proves strict inequality throughout.

For $F_{1,b,1}$, Qi, Niu and Cao \cite[Theorem~1]{QNC} obtained the
sufficient condition $b\geq b^*$. Denote the maximum defining their
constant by $b_{\mathrm{QNC}}=b^*$. Theorem~\ref{thm:quadratic} and
Proposition~\ref{prop:QNC} give
\[
 -\dfrac{69}{100}<\alpha_1(1)<\beta_1(1)<-\dfrac{171}{250}
 <-\dfrac23<b_{\mathrm{QNC}}.
\]
Thus $b=-2/3$ falls outside their sufficient range, although
$F_{1,-2/3,1}\in\LC_{\mathrm{s}}\setminus\St$ by
Theorems~\ref{thm:main} and~\ref{thm:st}. Together with
\eqref{eq:cmgap}, this shows that both inclusions on
page~\pageref{knownclasses} are proper within the family \eqref{eq:F}.

S.~Guo and F.~Qi \cite{GQ09} considered $F_{a,b,c}^{\,p}$ for
$p\ne0$. Since $\log(F^p)=p\log F$, logarithmic complete monotonicity
reduces to that of $F$ for $p>0$ and of $1/F$ for $p<0$.
Their sufficient conditions cover both signs of $p$ and yield an
exact criterion for $p<0$, $a>0$ and $b\geq2a$. For $p>0$ the
sharp criterion is \eqref{eq:range} when $a>0$, and $c\geq1$
when $a=0$. For $p<0$ and $a>0$,
Theorem~\ref{thm:recip} extends the criterion $c\leq-b$ to
$b\geq b_{\rm r}(a)$, where $-1<b_{\rm r}(a)<0$. Below $b_{\rm r}(a)$ an interior
minimum imposes a stricter bound.

Alzer and Berg \cite[remark following Theorem~4]{AB02} asked when
$e^a-(1+a/x)^{x+b}$ is completely monotone. For $b=0$, rescaling
gives $e^a-H_a(y)$ with $H_a(y)=(1+1/y)^{ay}$. Berg, Massa and
Peron \cite{BMP} studied the sign of the inverse Laplace density of
$e^a-H_a$. Their computations indicate that at the critical value
of $a$ this density has a unique positive zero of multiplicity two
\cite[Fig.~2]{BMP}. Theorem~\ref{thm:contact} proves the corresponding
assertion for the density of the gamma product \eqref{eq:F}
when $0<a\leq1$ and $c\geq1$.
Berg and Pedersen \cite[Theorem~1.2]{BP}
found distinct upper thresholds in $a$ for $H_a'\in\LC$ and
$H_a'\in\CM$. For the product \eqref{eq:F} the corresponding
thresholds are lower bounds on $b$ for each $a>0$ and $c\geq1$.

\section{Laplace and Stieltjes representations}\label{sec:kernel}

The Laplace kernel $K$ of $-(\log F)'$ is affine in $b$ and $c$.
For $a>0$, division by $w_a(t)>0$ shows that $K\geq0$ precisely
when $b\geq(A_a(t)-c)/w_a(t)$ for every $t>0$. For $a=0$ the kernel
is $c-T(t)$, whose infimum is $c-1$.
When $c=1$ we have $K(0+)=0$ for every $b$. For $a>0$ and $c\geq1$,
the convexity estimate in Lemma~\ref{lem:J} singles out the unique
interior maximizer of the quotient and gives a double zero of $K$
at $b=\beta_a(c)$.
For the Stieltjes property, the decisive quantity is the inverse
Laplace transform of $K(t)/t$, which must lie in $[0,1]$ almost everywhere.

Karp and Prilepkina \cite{KP16} combined the Laplace representations
of a ratio of gamma products and its logarithmic derivative to derive
a convolution equation. The same argument gives \eqref{eq:volterra}.
Here $K$ may change sign even when $D_b\geq0$. The Volterra equation
bounds the location of the first possible loss of positivity of $D_b$.
At $b=\beta_a(c)$ the isolated zero of $K$ disappears under convolution
with the representing measure. Strict positivity of $D_b$ on a compact
interval then permits a decrease in $b$, yielding \eqref{eq:order}.

For $0<a\leq1$ we use the Stieltjes criterion a second time at $c=1$.
If $0<d=1+b<a$, multiplication by $(x+a)/(x+d)$ gives a Stieltjes
transform. Its representing measure makes $e^{at}D_b(t)$ strictly
convex as a function of $e^{(a-d)t}$. For $c>1$ we hold $d=b+c$
fixed and multiply the product at $c=1$ by $(x+a)^{1-c}$.
This represents the new density by an integral of the old one.
The unit atom at $c=1$ contributes a separate term that is essential
to the sign argument in Section~\ref{sec:short}.

\subsection{The Laplace kernel}

Put $r(t)=1/(e^t-1)$. The function $T$ in \eqref{eq:T} satisfies
\begin{equation}\label{eq:Tbounds}
 T(0+)=1,\qquad 0<T(t)<e^{-t},\qquad
 T'(t)=\dfrac{T(t)}t-r(t).
\end{equation}
The substitution $u=tv$ gives
\[
 T(t)=\int_1^\infty \dfrac{tv}{e^{tv}-1}\,\dfrac{\mathrm{d}v}{v^2}.
\]
As $t\downarrow0$ the integrand is bounded by its limit $v^{-2}$,
so dominated convergence gives $T(0+)=1$. The inequality
$r(u)=e^{-u}(1+r(u))<e^{-u}(1+1/u)$ yields
\[
 T(t)<t\int_t^\infty e^{-u}
       \left(\dfrac1u+\dfrac1{u^2}\right)\dd u=e^{-t}.
\]
The identity for $T'$ follows by differentiating \eqref{eq:T}.
In particular, $|T'(t)|\leq e^{-t}/t+r(t)\to0$ as $t\to\infty$.
Similarly, $A_a(t)>0$, $A_a(0+)=1$ and $A_a(\infty)=0$ by
\eqref{eq:Tbounds} and the identity
\begin{equation}\label{eq:Aint}
 A_a(t)-T(t)=\int_0^a(e^{-st}-e^{-at})\dd s .
\end{equation}

\begin{lemma}\label{lem:criterion}
Let $a\geq0$, $b,c\in\R$ and set
\begin{equation}\label{eq:K}
 K(t)=c-A_a(t)+b w_a(t).
\end{equation}
For every $x>0$ and every integer $n\geq1$,
\begin{equation}\label{eq:moment}
 (-1)^n(\log F_{a,b,c})^{(n)}(x)
 =\int_0^\infty t^{n-1}e^{-xt}K(t)\dd t.
\end{equation}
The function $F_{a,b,c}$ belongs to $\LC$ if and only if $K\geq0$
on $\pos$, and $1/F_{a,b,c}$ belongs to $\LC$ if and only if
$K\leq0$ there. In each case all the defining inequalities are strict.
\end{lemma}

\begin{proof}
Since $\psi=\Gamma'/\Gamma$ and $\Gamma(1)=1$,
\[
 \dfrac{\log\Gamma(x+1)}x=\int_0^1\psi(1+sx)\dd s.
\]
Applying $-\mathrm{d}^2/\mathrm{d}y^2$ to the logarithm of the
Weierstrass product for $1/\Gamma(1+y)$ gives the trigamma series.
It converges locally uniformly for $y>0$, and Tonelli's theorem gives
\[
 \psi'(1+y)=\sum_{k=1}^\infty\dfrac1{(k+y)^2}
 =\sum_{k=1}^\infty\int_0^\infty u e^{-(k+y)u}\dd u
 =\int_0^\infty\dfrac{u e^{-yu}}{e^u-1}\dd u.
\]
Differentiating the integral of $\psi$ and using this representation,
we obtain
\begin{align*}
 \dfrac{\mathrm{d}}{\mathrm{d}x}
 \left(\dfrac{\log\Gamma(x+1)}x\right)
 &=\int_0^\infty \dfrac{u}{e^u-1}
      \int_0^1 s e^{-sxu}\dd s\dd u\\
 &=\int_0^\infty \dfrac{1}{u(e^u-1)}
      \int_0^u t e^{-xt}\dd t\dd u
   =\int_0^\infty e^{-xt}T(t)\dd t .
\end{align*}
Here we used $t=su$ and Tonelli's theorem for nonnegative integrands.
Integrating the Laplace representation of $1/(x+s)$ over $0<s<a$
gives the first of the elementary identities
\[
 \log(1+a/x)=\int_0^\infty e^{-xt}\dfrac{w_a(t)}t\dd t,
 \qquad
 \dfrac{a(x+b)}{x(x+a)}
 =\dfrac{a}{x+a}+b\left(\dfrac1x-\dfrac1{x+a}\right).
\]
The second follows by partial fractions. The logarithmic derivative
of \eqref{eq:F}, including the term $-c/x$ from $x^{-c}$, now gives
\eqref{eq:moment} for $n=1$. Since $K$ is bounded and continuous,
successive differentiations under the integral are valid for $x>0$.

Both sign criteria follow from the Bernstein--Widder theorem
\cite[Theorem~8]{Widder} and the uniqueness of the Laplace transform.
One can also recover the sign of $K$ directly from \eqref{eq:moment}.
Fix $t_0>0$, put $x_n=n/t_0$ and let $X_n$ have the gamma density
$x_n^nt^{n-1}e^{-x_nt}/\Gamma(n)$. Then
\[
 \dfrac{x_n^n}{\Gamma(n)}(-1)^n(\log F_{a,b,c})^{(n)}(x_n)
    =\mathbb E[K(X_n)]\longrightarrow K(t_0).
\]
Indeed, $\mathbb E[X_n]=t_0$ and $\operatorname{Var}(X_n)=t_0^2/n$,
so $X_n\to t_0$ in probability. Boundedness and continuity of $K$
give the asserted convergence of the expectations. In particular,
$F_{a,b,c}\in\LC$ implies $K(t_0)\geq0$ for each $t_0>0$.
The converse is immediate from \eqref{eq:moment}. The same argument
with $-K$ in place of $K$ applies to the reciprocal.

For strictness, suppose first that $F_{a,b,c}\in\LC$. Then $K\geq0$,
and in fact $K$ is strictly positive for all sufficiently large $t$.
When $a=0$ we have $K=c-T$ and $K(0+)=c-1\geq0$, whence
$K(t)\to c\geq1$. When $a>0$, \eqref{eq:Tbounds} gives
\[
 K(t)=b+c-\dfrac1t+O(e^{-\min\{a,1\}t})\qquad(t\to\infty).
\]
Nonnegativity forces $b+c\geq0$, and equality is impossible since
it would imply $tK(t)\to-1$. Thus $K(t)\to b+c>0$ for $a>0$.
In either case take $T_+>0$ such that $K(t)>0$ for $t\geq T_+$.
For every $x>0$ and every integer $n\geq1$, \eqref{eq:moment} gives
\[
 (-1)^n(\log F_{a,b,c})^{(n)}(x)
 \geq\int_{T_+}^\infty t^{n-1}e^{-xt}K(t)\dd t>0.
\]
Hence $F_{a,b,c}\in\LC_{\mathrm{s}}$. The reverse implication holds
by definition.

Suppose instead that $K\leq0$. For $a=0$ the two endpoint limits
of $K$ differ. For $a>0$ the term $-1/t$ in the expansion at infinity
persists even when $b+c=0$. Thus $K$ cannot vanish identically.
By continuity, $-K$ is positive on some interval, which gives the
strict inequalities for the reciprocal by \eqref{eq:moment}.
\end{proof}

The limit $K(0+)=c-1$ shows that $F_{a,b,c}\in\LC$ requires $c\geq1$.
For $a=0$ this condition suffices, as \eqref{eq:Tbounds} gives
$K(t)=c-T(t)>0$. For $a>0$ and $c\geq1$ the condition on $b$
reduces to $b\geq\sup_{t>0} B_{a,c}(t)$, where
\begin{equation}\label{eq:B}
 B_{a,c}(t)=\dfrac{A_a(t)-c}{w_a(t)},\qquad
 K(t)=w_a(t)\bigl(b-B_{a,c}(t)\bigr).
\end{equation}

\subsection{The Stieltjes criterion}\label{sub:density}

Write $F=F_{a,b,c}$. For $s>0$ set
\begin{equation}\label{eq:eta}
 \eta(s)=c-\dfrac{\lfloor s\rfloor}{s}
                +(b-s)\mathbf{1}_{(0,a)}(s).
\end{equation}
This bounded, piecewise continuous function occurs in the integral
for $\log F$. It need not be the density of a Stieltjes measure
for $F$. At $(a,b,c)=(1,0,1)$ it agrees almost everywhere with
Berg's density \cite[formula~(3)]{Berg}.

\begin{proof}[Proof of Theorem~\ref{thm:st}]
Expand $1/(e^u-1)=\sum_{n\geq1}e^{-nu}$ in \eqref{eq:T} and set
$nu=ts$ in the $n$th integral. By Tonelli's theorem,
\[
 \dfrac{T(t)}t=\sum_{n=1}^\infty\int_n^\infty
        e^{-ts}\dfrac{\dd s}{s}
       =\int_0^\infty e^{-ts}\dfrac{\lfloor s\rfloor}{s}\dd s.
\]
Integration by parts in \eqref{eq:Aint} gives
$(A_a(t)-T(t))/t=\int_0^a s e^{-ts}\dd s$.
Together with $w_a(t)/t=\int_0^a e^{-ts}\dd s$, this yields
\begin{equation}\label{eq:inverse}
 \dfrac{K(t)}t=\int_0^\infty e^{-ts}\eta(s)\dd s,\qquad
 -(\log F)'(x)=\int_0^\infty\dfrac{\eta(s)}{(x+s)^2}\dd s.
\end{equation}
For the second identity insert the first into \eqref{eq:moment}
with $n=1$. Fubini's theorem applies since the double integral of
$t e^{-(x+s)t}|\eta(s)|$ over the positive quadrant is at most
$\|\eta\|_\infty/x$. Integrating from $1$ to $x$ and then allowing
a complex argument gives the extension of $\log F$ to the slit plane
$\Omega=\mathbb C\setminus(-\infty,0]$,
\begin{equation}\label{eq:extension}
 L(z)=\log F(1)+\int_0^\infty
 \left(\dfrac1{z+s}-\dfrac1{1+s}\right)\eta(s)\dd s .
\end{equation}
The difference in parentheses is $O(s^{-2})$ as $s\to\infty$,
uniformly for $z$ in compact subsets of $\Omega$. Hence $L$ is
holomorphic on $\Omega$, and $e^L$ is a holomorphic extension of $F$.

Krein's criterion states that a holomorphic function
on $\Omega$ restricts to a Stieltjes transform on the positive axis
if and only if it is nonnegative there and has nonpositive imaginary
part in the upper half-plane. See Alzer and Berg \cite[discussion
preceding Theorem~3.2]{AB06} and Karp and Prilepkina
\cite[Theorem~13]{KP}. As in Berg's treatment of $\Phi$
\cite[Theorem~1.3]{Berg}, taking imaginary parts in
\eqref{eq:extension} gives the Poisson integral
\begin{equation}\label{eq:poisson}
 -\operatorname{Im}L(x+iy)=
 \int_0^\infty\dfrac{y\,\eta(s)}{(x+s)^2+y^2}\dd s,\qquad y>0.
\end{equation}
At every continuity point $u>0$ of $\eta$, we have
\begin{equation}\label{eq:boundary}
 \lim_{y\downarrow0}-\operatorname{Im}L(-u+iy)=\pi\eta(u).
\end{equation}
Indeed, extend $\eta$ by zero on $(-\infty,0]$ and substitute
$s=u+yv$ at $x=-u$ in \eqref{eq:poisson}. The resulting integrand
$\eta(u+yv)/(1+v^2)$ on $\R$ is bounded in modulus by
$\|\eta\|_\infty/(1+v^2)$, so dominated convergence applies.

We deduce the criterion
\begin{equation}\label{eq:strip}
 F\in\St\quad\Longleftrightarrow\quad
 0\leq\eta(s)\leq1\quad\text{for almost every }s>0.
\end{equation}
If $0\leq\eta\leq1$ almost everywhere, the integral in
\eqref{eq:poisson} lies in $[0,\pi)$, since the Poisson kernel is
positive on $\R$ and has integral $\pi$ over the whole line. Thus
$\operatorname{Im}e^L\leq0$ in the upper half-plane, and sufficiency
follows from Krein's criterion.

Conversely, let $F\in\St$. A positive constant would contradict
the strictness assertion of Lemma~\ref{lem:criterion}. The measure
in the Stieltjes representation of $F$ is therefore nonzero, so
$\operatorname{Im}F<0$ in the upper half-plane. By conjugation
and positivity on the positive axis, $F$ omits $(-\infty,0]$
throughout $\Omega$. Its principal logarithm agrees with $L$ on
$(0,\infty)$ and hence on $\Omega$. Thus $0<-\operatorname{Im}L<\pi$
in the upper half-plane. At every continuity point of $\eta$,
\eqref{eq:boundary} now gives $0\leq\eta\leq1$, as required.

For $s>a$ we have $\eta(s)=c-\lfloor s\rfloor/s\to c-1$ as
$s\to\infty$, whence $c\geq1$. If $0\leq a<1$, the identity
$\eta=c$ on $(a,1)$ forces $c=1$. This suffices for $a=0$.
For $0<a<1$ it remains to impose $0\leq1+b-s\leq1$ on $(0,a)$,
or equivalently $a-1\leq b\leq0$.

When $a=1$, the bounds on $b+c-s$ over $(0,1)$ give $b+c=1$.
On $(1,\infty)$ the essential infimum and supremum of
$\lfloor s\rfloor/s$ are $1/2$ and $1$, respectively. Thus the
remaining condition is $1\leq c\leq3/2$. Finally, when $a>1$,
the right limits of $\eta$ at $0$ and $1$ are $b+c$ and $b+c-2$,
which cannot both belong to $[0,1]$. This proves \eqref{eq:strange}.

If $\log F\in\St$, then $\log F$ has a finite nonnegative limit
at infinity. Since $\log F(x)=(1-c)\log x+a-1+o(1)$, necessarily
$c=1$ and $a\geq1$. The sign of the imaginary part in
\eqref{eq:poisson} and the boundary limit \eqref{eq:boundary}
also require $\eta\geq0$ almost everywhere. Conversely, under these
three conditions, integration of \eqref{eq:inverse} from $x$ to
infinity gives, by Tonelli's theorem,
\[
 \log F(x)=a-1+\int_0^\infty\dfrac{\eta(s)}{x+s}\dd s .
\]
For $s>a$, $\eta(s)=(s-\lfloor s\rfloor)/s$ is nonnegative and
$\eta(s)/(1+s)$ is integrable at infinity. On $(0,a)$ the condition
is $1+b\geq s+\lfloor s\rfloor/s$. The right-hand side increases
between consecutive integers, with derivative $1-\lfloor s\rfloor/s^2$,
and has an upward jump at each positive integer. Its supremum on
$(0,a)$ is therefore its left limit $a+(\lceil a\rceil-1)/a$ at $a$.
This proves \eqref{eq:logrange}. The intersection of
\eqref{eq:strange} and \eqref{eq:logrange} consists of the single
triple $(1,0,1)$.
\end{proof}

For the reciprocal, replacing $L$ by $-L$ in the proof of
\eqref{eq:strip} changes $\eta$ to $-\eta$. Increasing $c$ by one
adds one to $\eta$, so
\[
 \dfrac1{F_{a,b,c}}\in\St
 \quad\Longleftrightarrow\quad -1\leq\eta\leq0\ \text{a.e.}
 \quad\Longleftrightarrow\quad F_{a,b,c+1}\in\St .
\]
The same equivalence follows from the invariance of
$\St\setminus\{0\}$ under $f(x)\mapsto1/(xf(x))$
\cite[Remark~1.4]{Berg}.

\section{Strict convexity of an auxiliary function}\label{sec:convex}

Set $U=-T'$ and $P=T''$. For $a>0$ put
\begin{equation}\label{eq:J}
 J_a(t)=e^{at}U(t)+\int_0^a s e^{(a-s)t}\dd s.
\end{equation}
Differentiating \eqref{eq:Aint} gives
\begin{equation}\label{eq:Aprime}
 e^{at}A_a'(t)=a^2-J_a(t),
\end{equation}
so the slope of $A_a$ as a function of $w_a$ is
$A_a'(t)/w_a'(t)=a-J_a(t)/a$.

\begin{lemma}\label{lem:P}
Let $r=r(t)=1/(e^t-1)$, $\vartheta=1+r-1/t$ and $\Delta_0=1+r/2$. For $t>0$,
\begin{equation}\label{eq:h}
 \vartheta>\dfrac12,\qquad 0<\vartheta'\leq\dfrac1{12},\qquad
 P=r\vartheta,\qquad U\geq\dfrac{P}{\Delta_0}.
\end{equation}
As $t\downarrow0$, $U(t)=\tfrac12\log(1/t)+O(1)$.
\end{lemma}

\begin{proof}
Differentiating \eqref{eq:Tbounds} and using $r'=-r(1+r)$, we get
$P=-r/t-r'=r\vartheta$. Moreover,
\[
 \vartheta'=\dfrac1{t^2}-\dfrac1{4\sinh^2(t/2)}>0
\]
since $2\sinh(t/2)>t$. The expansion $r=1/t-1/2+O(t)$ gives
$\vartheta(0+)=1/2$, and hence $\vartheta>1/2$. The inequality $\vartheta'\leq1/12$
is equivalent to $(12-t^2)(\cosh t-1)\leq 6t^2$, which follows
by comparing coefficients in
\[
 (12-t^2)(\cosh t-1)-6t^2
  =\sum_{m=2}^\infty
   \dfrac{12-2m(2m-1)}{(2m)!}\,t^{2m}\leq0 .
\]
By \eqref{eq:Tbounds}, $T'(\infty)=0$. Since $\vartheta$ is increasing and
$\int_t^\infty r(u)\dd u=\log(1+r(t))$, we obtain
\begin{equation}\label{eq:U}
 U(t)=\int_t^\infty r(u)\vartheta(u)\dd u
 \geq \vartheta(t)\log(1+r(t))
 \geq \dfrac{r(t)\vartheta(t)}{1+r(t)/2}.
\end{equation}
For the last inequality, observe that $\log(1+y)-2y/(2+y)$
vanishes at zero and has derivative $y^2/((1+y)(2+y)^2)$.
Near zero, $P(t)=1/(2t)+O(1)$. Integrating this expansion from
$t$ to $1$ and adding $U(1)$ gives the stated asymptotic formula
for $U$.
\end{proof}

\begin{lemma}\label{lem:J}
For every $a>0$ we have $J_a''(t)>0$ on $\pos$.
\end{lemma}

\begin{proof}
Since $U'=-P$, two differentiations of \eqref{eq:J} give
\begin{align}
 e^{-at}J_a''(t)
 &=a^2U(t)-2aP(t)-P'(t)+\mathcal V_a(t),\label{eq:Jsecond}\\
 \mathcal V_a(t)&=\int_0^a s(a-s)^2 e^{-st}\dd s.\notag
\end{align}
Substituting $P'=r \vartheta'-r(1+r)\vartheta$ and using \eqref{eq:h} to estimate
$U$ from below, we find
\begin{align}
 \dfrac{e^{-at}J_a''(t)}r
 &\geq \vartheta\left(\dfrac{a^2}{\Delta_0}-2a+1+r\right)-\vartheta'
      +\dfrac{\mathcal V_a(t)}r \notag\\
 &=\vartheta\left(\dfrac{(a-\Delta_0)^2}{\Delta_0}+\dfrac r2\right)-\vartheta'
      +\dfrac{\mathcal V_a(t)}r .\label{eq:square}
\end{align}
Put $d=\min\{a,1\}$. Restrict the integral defining $\mathcal V_a(t)$ to
$[0,d]$ and use $a-s\geq d-s\geq0$ there. Then
\[
 \mathcal V_a(t)\geq\int_0^d s(d-s)^2 e^{-st}\dd s
       \geq \dfrac{d^4}{12}e^{-2dt/5}
       \geq \dfrac{d^4}{12}e^{-t/2}.
\]
The weight $s(d-s)^2$ on $[0,d]$ has mass $d^4/12$ and, after
normalization, mean $2d/5$. The second inequality is therefore
Jensen's inequality for $s\mapsto e^{-st}$. The last uses
$2d/5\leq1/2$.

For $a\geq1$, the bound $(a-\Delta_0)^2/\Delta_0\geq(1-d)^2$ is immediate since
$d=1$. For $a\leq1$, the difference between the two sides is
$(\Delta_0-1)(1-a^2/\Delta_0)\geq0$. The coefficient of $\vartheta$ in \eqref{eq:square}
is strictly positive because $r>0$, so replacing $\vartheta$ by $1/2$
preserves the lower bound. With $\vartheta'\leq1/12$ and $e^{-t}=r/(1+r)$
we obtain
\begin{equation}\label{eq:lastbound}
 \dfrac{12e^{-at}J_a''(t)}r
 \geq 6(1-d)^2+3r-1+\dfrac{d^4}{\sqrt{r(1+r)}}.
\end{equation}
For $r\geq1/3$ the right-hand side is positive. For $0<r<1/3$,
the bounds $d\leq1$ and $1+r<4/3$ give
\begin{align*}
 3r+\dfrac{d^4}{\sqrt{r(1+r)}}
 &\geq d^4\left(3r+\dfrac{\sqrt{3}}{4\sqrt r}
                     +\dfrac{\sqrt{3}}{4\sqrt r}\right)\\
 &\geq 3d^4\left(\dfrac9{16}\right)^{1/3}
 >\dfrac94 d^4,
\end{align*}
where the second inequality is the arithmetic--geometric mean
inequality. Bounding $9d^4/4$ from below by its tangent at $d=2/3$
gives
\[
 6(1-d)^2+\dfrac94d^4
 \geq 6(1-d)^2+\dfrac83d-\dfrac43
 =6\left(d-\dfrac79\right)^2+\dfrac{28}{27}>1.
\]
Substitution in \eqref{eq:lastbound} proves $J_a''(t)>0$ also
for $0<r<1/3$.
\end{proof}

\section{The logarithmic threshold}\label{sec:maximum}

\subsection{The unique maximizer}

\begin{proof}[Proof of Theorem~\ref{thm:main}]
Section~\ref{sec:kernel} settles the case $a=0$ and rules out
$c<1$. Suppose $a>0$ and $c\geq1$. As $t\downarrow0$, $J_a(t)\to\infty$ by
Lemma~\ref{lem:P}. At the other endpoint, the estimate
\[
 J_a(t)\geq\int_0^{a/2}s e^{(a-s)t}\dd s
          \geq\dfrac{a^2}{8}e^{at/2}
\]
shows that $J_a(t)\to\infty$ as $t\to\infty$. Thus $J_a$ attains
its minimum at some $m_a>0$. By Lemma~\ref{lem:J}, $J_a'$ increases
strictly, so $m_a$ is unique and $J_a'$ is negative to the left
of $m_a$ and positive to its right.

Substituting \eqref{eq:Aprime} into \eqref{eq:root} and differentiating,
we get
\begin{equation}\label{eq:C}
 C_a(t)=A_a(t)+\dfrac{w_a(t)}a\bigl(J_a(t)-a^2\bigr),
 \qquad C_a'(t)=\dfrac{w_a(t)}a J_a'(t).
\end{equation}
As $t\downarrow0$, $w_a(t)=O(t)$ and $J_a(t)=O(1+|\log t|)$.
Since $A_a(0+)=1$, we have $C_a(0+)=1$. As $t\to\infty$,
$w_a(t)\to1$, $A_a(t)\to0$ and $J_a(t)\to\infty$, whence
$C_a(t)\to\infty$. By \eqref{eq:C}, $C_a$ decreases strictly from
$1$ to $C_a(m_a)<1$ and then increases strictly to infinity.
Consequently \eqref{eq:root} has exactly one positive solution
$\tau$ for each $c\geq1$, and $\tau>m_a$.

Differentiating the quotient in \eqref{eq:B} yields
\begin{equation}\label{eq:Bprime}
 B_{a,c}'(t)=\dfrac{ae^{-at}}{w_a(t)^2}\bigl(c-C_a(t)\bigr).
\end{equation}
Hence $B_{a,c}$ increases strictly on $(0,\tau)$ and decreases
strictly on $(\tau,\infty)$. The maximum is nondegenerate since
$\tau>m_a$ implies $C_a'(\tau)>0$ and
\[
 B_{a,c}''(\tau)=-\dfrac{ae^{-a\tau}}{w_a(\tau)^2}C_a'(\tau)<0.
\]
Evaluating $B_{a,c}$ at $\tau$ and using $C_a(\tau)=c$ gives
the two expressions in \eqref{eq:beta}.

By \eqref{eq:B}, $K(\tau)<0$ for $b<\beta_a(c)$, while $K>0$
throughout $\pos$ for $b>\beta_a(c)$. When $b=\beta_a(c)$,
$K$ is positive except at $\tau$, where $K(\tau)=K'(\tau)=0$.
In this case \eqref{eq:Aprime} yields
\begin{equation}\label{eq:double}
 K'(t)=e^{-at}\bigl(J_a(t)-a^2+ab\bigr),\qquad
 K''(\tau)=e^{-a\tau}J_a'(\tau)>0 .
\end{equation}
The zero at $\tau$ has order exactly two. At $b=\beta_a(c)$, the
integrand in \eqref{eq:moment} remains positive for every $t>0$
other than $\tau$. The integral is therefore strictly positive for
each $x>0$ and $n\geq1$, giving $F_{a,\beta_a(c),c}\in\LC_{\mathrm{s}}$.
\end{proof}

\subsection{Dependence on the parameters}\label{sec:threshold}

The maximum in \eqref{eq:beta} is nondegenerate, so its location
depends smoothly on $a$ and $c$.

\begin{proposition}\label{prop:threshold}
For $a>0$ and $c\geq1$,
\begin{equation}\label{eq:bounds}
 -c<\beta_a(c)<\dfrac a2,\qquad
 \beta_a(c)<-c+\dfrac a2\quad\text{if }0<a\leq1.
\end{equation}
The threshold $\beta_a(c)$ is strictly increasing in $a$, and
strictly decreasing and strictly convex in $c$. With $\tau=\tau_a(c)$,
we have
\begin{align}
 \dfrac{\partial\beta_a(c)}{\partial a}
 &=\dfrac{\tau\bigl(a-\beta_a(c)\bigr)}{e^{a\tau}-1},\label{eq:ba}\\
 \beta_a'(c)&=-\dfrac1{w_a(\tau)},&
 \beta_a''(c)&=\dfrac{ae^{-a\tau}}{w_a(\tau)^2 C_a'(\tau)}.
 \label{eq:bc}
\end{align}
At $c=1$ both derivatives with respect to $c$ are right derivatives.
For each fixed $c\geq1$,
\begin{equation}\label{eq:alim}
 \lim_{a\downarrow0}\beta_a(c)=-c,\qquad
 \lim_{a\to\infty}\dfrac{\beta_a(c)}a=\dfrac12 .
\end{equation}
\end{proposition}

\begin{proof}
Since $B_{a,c}(t)$ decreases strictly to $-c$ for $t>\tau$, its
maximum exceeds $-c$. For the two upper bounds, write
\begin{equation}\label{eq:split}
 B_{a,c}(t)=\dfrac{T(t)-c}{w_a(t)}
             +a\left(\dfrac1{at}-\dfrac1{e^{at}-1}\right).
\end{equation}
By \eqref{eq:Tbounds} the first term is negative, and by
Lemma~\ref{lem:P} the expression in parentheses equals
$1-\vartheta(at)<1/2$. For $a\leq1$ we have the stronger estimate
$T(t)<e^{-t}\leq ce^{-at}$, so $(T(t)-c)/w_a(t)<-c$.
Setting $t=\tau$ proves \eqref{eq:bounds}.

Since $C_a'(\tau)>0$, the implicit function theorem applied to
\eqref{eq:root} gives the smooth dependence of $\tau_a(c)$ on both
parameters. In differentiating $\beta_a(c)=B_{a,c}(\tau_a(c))$,
the terms involving derivatives of $\tau_a(c)$ vanish by
\eqref{eq:Bprime}. The identities $\partial_a A_a(t)=at e^{-at}$
and $\partial_a w_a(t)=t e^{-at}$ give \eqref{eq:ba}, and the
coefficient of $c$ in \eqref{eq:B} gives the first formula in
\eqref{eq:bc}. Differentiating the latter once more and using
$\partial_c\tau_a(c)=1/C_a'(\tau)$ gives the second formula.
The asserted signs follow from \eqref{eq:bounds} and \eqref{eq:C}.

As $a\downarrow0$, the bounds $-c<\beta_a(c)<-c+a/2$ in
\eqref{eq:bounds} give the first limit in \eqref{eq:alim}.
For the second, fix $y>0$ and set $t=y/a$ in \eqref{eq:split}.
Since $w_a(y/a)=1-e^{-y}$ and $T$ is bounded, the first term
in \eqref{eq:split}, divided by $a$, tends to zero. Thus
\[
 \liminf_{a\to\infty}\dfrac{\beta_a(c)}a
 \geq \dfrac1y-\dfrac1{e^y-1}.
\]
The right-hand side tends to $1/2$ as $y\downarrow0$. The matching
upper bound $\beta_a(c)/a<1/2$ in \eqref{eq:bounds} proves the limit.
\end{proof}

\begin{corollary}\label{cor:astar}
Fix $b\in\R$ and $c\geq1$. If $b\leq-c$, then
$F_{a,b,c}\notin\LC$ for every $a>0$. If $b>-c$, the equation
$\beta_a(c)=b$ has a unique positive solution $a=a_*(b,c)$.
In this case $F_{a,b,c}\in\LC$ for $a>0$ if and only if
$a\leq a_*(b,c)$. In particular,
\[
 1<a_*(0,1)<2.
\]
\end{corollary}

\begin{proof}
By Proposition~\ref{prop:threshold}, $a\mapsto\beta_a(c)$ is
continuous and strictly increasing from $-c$ to infinity. The
description of the admissible $a$ follows from Theorem~\ref{thm:main}.
For $b=0$ and $c=1$, \eqref{eq:bounds} gives $\beta_1(1)<-1/2$.
At $a=2$, however, $F_{2,0,1}$ fails to be decreasing, since
\[
 \left(\dfrac{F_{2,0,1}(8)}{F_{2,0,1}(4)}\right)^8
 =\dfrac{7\cdot5^{65}}{2^{103}\cdot3^{32}}>1.
\]
Direct comparison of the two integers proves the inequality.
Their ratio is about $1.009668059$.
Consequently $\beta_2(1)>0$, and $1<a_*(0,1)<2$ by strict
monotonicity. Since $-c+a/2=0$ at $(a,c)=(2,1)$, the second
bound in \eqref{eq:bounds} does not extend to all $a>1$.
\end{proof}

\section{Ordinary complete monotonicity}\label{sec:cm}

When $a=0$, Stirling's formula makes $c\geq1$ necessary for complete
monotonicity, and Theorem~\ref{thm:main} gives strict complete
monotonicity throughout this range. For $a>0$, the asymptotics in
Section~\ref{sec:intro} again rule out $c<1$. We henceforth fix
$a>0$ and $c\geq1$ and write $F_b=F_{a,b,c}$ and $K_b=c-A_a+bw_a$.

By Horn's characterization and Theorem~\ref{thm:main},
\[
 F_b^{\,p}\in\CM\ \text{for every }p>0
 \quad\Longleftrightarrow\quad b\geq\beta_a(c).
\]
To determine the range of $b$ for which $F_b$ itself belongs to
$\CM$, we construct the inverse Laplace measure of $e^{1-a}F_b$
for arbitrary $b\in\R$ and examine its sign.

\subsection{The inverse Laplace measure}
Let $\mathcal L$ denote the Laplace transform and $*$ convolution
on $[0,\infty)$. Put
\begin{equation}\label{eq:cmh}
 \sigma=c-1,\qquad
 h_b(t)=\dfrac{K_b(t)-\sigma}{t}
       =\dfrac{1-A_a(t)+bw_a(t)}{t},\qquad
 v_a(t)=\dfrac{w_a(t)}{t}.
\end{equation}
We identify each locally integrable function on $[0,\infty)$ with
the measure having that density. Let $\delta_0$ denote unit mass at
the origin and set
\[
 \nu_0=\delta_0,\qquad
 \nu_\sigma(\dd t)=\dfrac{t^{\sigma-1}}{\Gamma(\sigma)}\dd t
       \quad(\sigma>0).
\]
With the convention $h_b^{*0}=\delta_0$, define
\begin{equation}\label{eq:cmseries}
 \mu_b=\nu_\sigma*\sum_{n=0}^\infty\dfrac{h_b^{*n}}{n!}
      =\mathbf{1}_{\{\sigma=0\}}\delta_0+D_b(t)\dd t .
\end{equation}
For $c=1$ the first term of the series for $D_b$ is $h_b$.
For $c>1$ it is $t^{\sigma-1}/\Gamma(\sigma)$.

\begin{lemma}\label{lem:cmdens}
The series \eqref{eq:cmseries} defines a locally finite signed Radon
measure $\mu_b$ satisfying \eqref{eq:cmintro}. The restriction of
$\mu_b$ to $\pos$ has density $D_b(t)$, jointly real analytic in
$(b,t)\in\R\times\pos$. For every $x>0$ the weighted measure
$e^{-xt}\mu_b(\dd t)$ has finite total variation and density
$e^{-xt}D_b(t)$ on $\pos$. We have
\begin{equation}\label{eq:cmcriterion}
 F_b\in\CM\quad\Longleftrightarrow\quad
 D_b(t)\geq0\quad\text{for all }t>0.
\end{equation}
Moreover, for $t>0$,
\begin{align}
 tD_b(t)&=\int_{[0,t]}K_b(t-s)\,\mu_b(\dd s),\label{eq:volterra}\\
 \partial_bD_b(t)&=\int_{[0,t]}v_a(t-s)\,\mu_b(\dd s).
 \label{eq:cmdb}
\end{align}
\end{lemma}

\begin{proof}
As $t\downarrow0$, integration of the expansion
$1/[t(e^t-1)]=t^{-2}-(2t)^{-1}+O(1)$ gives
\[
 T(t)=1+\tfrac12 t\log t+O(t),\qquad
 h_b(t)=\tfrac12\log(1/t)+O(1).
\]
At infinity, \eqref{eq:Tbounds} and \eqref{eq:cmh} give $h_b(t)=O(1/t)$.
Thus $\mathcal L|h_b|(x)<\infty$ for $x>0$. Since
$\mathcal L\nu_\sigma(x)=x^{-\sigma}$, replacing $h_b$ by $|h_b|$
in \eqref{eq:cmseries} gives absolute convergence in total variation
after multiplication by $e^{-xt}$ and the bound
\begin{equation}\label{eq:cmabsolute}
 \int_{[0,\infty)} e^{-xt}\,|\mu_b|(\dd t)
 \leq x^{-\sigma}\exp\bigl(\mathcal L|h_b|(x)\bigr).
\end{equation}

For the analyticity required in Proposition~\ref{prop:finite}, extend
$T(z)/z$ to the right half-plane as the primitive of $-1/[z(e^z-1)]$
with value $T(1)$ at $z=1$. The expansion at the origin remains valid
there with the principal branch of the logarithm. If $z$ ranges over
a compact subset of this half-plane and $b$ over a bounded subset of
$\mathbb C$, then $|h_b(zu)|\leq C|zu|^{-1/2}$ for $0<u\leq1$.
For $n\geq1$ and $\sigma>0$, scaling the convolution variables
by $t$ shows that the density of $\nu_\sigma*h_b^{*n}$ extends
to $\operatorname{Re}z>0$ as
\[
 \dfrac{z^{\sigma+n-1}}{\Gamma(\sigma)}
 \int_{\substack{u_j>0\\ \sum_{j=1}^n u_j<1}}
 \left(1-\sum_{j=1}^n u_j\right)^{\sigma-1}
 \prod_{j=1}^n h_b(zu_j)\dd u_1\cdots\dd u_n .
\]
For $\sigma=0$ the corresponding expression is $z^{n-1}$ times
the integral of the product over the $(n-1)$-simplex, with
$u_n=1-\sum_{j<n}u_j$. For $n=1$ this reduces to $h_b(z)$.
In either case the Dirichlet integral bounds the modulus by
\begin{equation}\label{eq:cmdirichlet}
 \dfrac{(C\sqrt{\pi})^n |z|^{\sigma+n/2-1}}{\Gamma(\sigma+n/2)}.
\end{equation}
The integrable majorants give joint holomorphy of each term in
$b$ and $z$. After division by $n!$ the bounds are locally summable,
so the sum is holomorphic as well. Restriction to real $b$ and
positive $t$ proves the asserted real analyticity.

By \eqref{eq:moment} with $n=1$, the functions
$\log F_b(x)+\sigma\log x$ and $\mathcal Lh_b(x)$ have the same
derivative. Stirling's formula and dominated convergence give their
respective limits $a-1$ and $0$ at infinity. Exponentiation and
\eqref{eq:cmseries} yield
\[
 F_b(x)=e^{a-1}x^{-\sigma}\exp\bigl(\mathcal Lh_b(x)\bigr)
       =e^{a-1}\mathcal L\mu_b(x).
\]
This proves \eqref{eq:cmintro}. Suppose $F_b\in\CM$ and let
$\rho$ be the positive measure representing $e^{1-a}F_b$ in the
Bernstein--Widder theorem. For any fixed $\xi>0$ the measures
$e^{-\xi t}\rho(\dd t)$ and $e^{-\xi t}\mu_b(\dd t)$ are finite
and have the same Laplace transform. Uniqueness, followed by removal
of the weight, gives $\mu_b=\rho\geq0$. Continuity then gives
$D_b(t)\geq0$ at every $t>0$. Conversely, if $D_b\geq0$ on $\pos$,
then $\mu_b\geq0$ since its only possible atom has mass one.
This proves \eqref{eq:cmcriterion}.

The convolution theorem applied to $-F_b'=F_b\,\mathcal L K_b$
gives \eqref{eq:volterra} by uniqueness of the Laplace transform.
When $c=1$ the atom at zero contributes $K_b(t)$ to the integral.
For the parameter derivative, use $h_{b+u}=h_b+u v_a$ in
\eqref{eq:cmseries} to obtain
\begin{equation}\label{eq:cmincrement}
 \mu_{b+u}=\mu_b*
 \left(\delta_0+\sum_{n=1}^\infty\dfrac{u^n}{n!}v_a^{*n}\right).
\end{equation}
The estimate \eqref{eq:cmabsolute} justifies the convolution and
rearrangement of the series in exponentially weighted total variation,
locally uniformly in $u$. On the right the coefficient of $u$ is
$v_a*\mu_b$. On the left, the bounds in \eqref{eq:cmdirichlet} give locally
uniform convergence for complex $u$ and permit differentiation of the
density at $u=0$ on compact subintervals of $\pos$. Comparing coefficients
gives \eqref{eq:cmdb}. With $K_b(0)=\sigma$ and $v_a(0)=a$, both
integrals in \eqref{eq:volterra} and \eqref{eq:cmdb} are continuous
for $t>0$, so the identities hold pointwise.
\end{proof}

\subsection{A compact interval for the sign test}
The endpoints of the interval depend only on $a$ and $c$. Put
\begin{equation}\label{eq:cmwindow}
 \begin{aligned}
 x_0&=ae^{-2-c/a}, & b_-&=-c+x_0, & M_0&=a+c,\\
 \kappa&=x_0/2, & T_\infty&=4/x_0, &
 r_0&=e^{-3(1+a^2/2+ac)},\\
 U_0&=T_\infty+\dfrac{2(\kappa+M_0)M_0 T_\infty}{\kappa}.
 \end{aligned}
\end{equation}
Then $0<r_0<1<U_0$. Write
$\mathcal M(b)=\min_{r_0\leq t\leq U_0}D_b(t)$.

\begin{lemma}\label{lem:cmbracket}
For $b\leq b_-$ we have $F_b'(x_0)>0$, whereas for $b=a$ we have
$D_a(t)>0$ for all $t>0$. For every $b\in[b_-,a]$ we have
\begin{equation}\label{eq:cmendpoints}
 h_b(t)\geq1\quad(0<t\leq r_0),\qquad
 |K_b(t)|\leq M_0\quad(t>0),\qquad K_b(t)\geq\kappa\quad(t\geq T_\infty).
\end{equation}
In particular, $D_b(t)>0$ on $(0,r_0]$ and
$\mu_b([0,r_0])\geq r_0^\sigma/\Gamma(1+\sigma)$.
\end{lemma}

\begin{proof}
Let $\mathfrak g(x)=\log\Gamma(1+x)/x$. By the proof of
Lemma~\ref{lem:criterion}, $\mathfrak g'=\mathcal L T>0$. Substituting
$b_-=-c+x_0$ in the logarithmic derivative gives
\[
 (\log F_{b_-})'(x_0)=\mathfrak g'(x_0)+\log(1+a/x_0)
                      -\dfrac{2a+c}{x_0+a}>0,
\]
since $\log(1+a/x_0)>2+c/a$. The coefficient of $b$ in
$(\log F_b)'(x)$ is $-a/[x(x+a)]<0$, so the same sign holds for
$b<b_-$. At the other endpoint,
$t h_a(t)=1-T(t)+a-w_a(t)/t>0$, since $T(t)<1$ and $w_a(t)<at$.
Thus \eqref{eq:cmseries} gives $D_a(t)>0$.

For $0<t\leq1$,
\[
 \dfrac{1-T(t)}t
 =\int_t^\infty\left(\dfrac1u-\dfrac1{e^u-1}\right)\dfrac{\dd u}{u}
 \geq\dfrac13\log(1/t).
\]
Indeed, $e^u\geq1+u+u^2/2$ gives
$1/u-1/(e^u-1)\geq1/(2+u)$, which is at least $1/3$ on $(0,1]$.
Bounding the integrand in \eqref{eq:Aint} by $(a-s)t$ and by $w_a(t)$
in turn gives
\[
 0\leq A_a(t)-T(t)\leq
 \min\{a^2t/2,\,a w_a(t)\}.
\]
Since $b\geq-c$ and $w_a(t)/t\leq a$, it follows that
$h_b(t)\geq\dfrac13\log(1/t)-a^2/2-ac$ on $(0,1]$.
The choice of $r_0$ now gives the first bound in \eqref{eq:cmendpoints}.
On $(0,r_0]$ each convolution in \eqref{eq:cmseries} involves only
values of $h_b$ in that interval. For $\sigma>0$ the term $\nu_\sigma$
alone gives a positive density and mass
$r_0^\sigma/\Gamma(1+\sigma)$ on $[0,r_0]$. For $\sigma=0$ the atom
has mass one and the term $h_b$ gives a positive density.

The estimate $A_a-T\leq a w_a$, together with $0<T<1$ and
$-c\leq b\leq a$, gives $-1-a\leq K_b(t)\leq c+a$.
Since $c\geq1$, this implies $|K_b|\leq M_0$. Finally,
$b+c\geq x_0$, $a-b\geq0$ and $T(t)<e^{-t}<1/t$ give
\[
 K_b(t)=b+c-T(t)-\dfrac{w_a(t)}t+(a-b)e^{-at}
       \geq x_0-\dfrac2t .
\]
For $t\geq T_\infty$ the last expression is at least $x_0/2=\kappa$.
\end{proof}

\begin{lemma}\label{lem:cmcompact}
For $b\in[b_-,a]$ we have $F_b\in\CM$ if and only if
$\mathcal M(b)\geq0$. In this case $D_b(t)>0$ for every $t\geq U_0$.
\end{lemma}

\begin{proof}
Fix $t\geq U_0$ and suppose that $D_b\geq0$ on $(0,t]$. Then
$N(s)=\mu_b([0,s])$ is nondecreasing on $[0,t]$, and
$N(t)>0$ by Lemma~\ref{lem:cmbracket}. For $t-T_\infty\leq s\leq t$,
\eqref{eq:volterra} gives $sD_b(s)\leq M_0 N(s)\leq M_0 N(t)$.
Since $t-T_\infty>0$,
\[
 N(t)-N(t-T_\infty)=\int_{t-T_\infty}^tD_b(s)\dd s
          \leq\dfrac{M_0 T_\infty}{t-T_\infty}N(t).
\]
In \eqref{eq:volterra} the kernel $K_b(t-s)$ is at least $\kappa$
on $[0,t-T_\infty]$ and at least $-M_0$ on $(t-T_\infty,t]$ by \eqref{eq:cmendpoints}.
Hence
\begin{align*}
 tD_b(t)&\geq\kappa N(t-T_\infty)-M_0\bigl(N(t)-N(t-T_\infty)\bigr)\\
 &\geq\left(\kappa-\dfrac{(\kappa+M_0)M_0 T_\infty}{t-T_\infty}\right)N(t)
 \geq\dfrac{\kappa}{2}N(t)>0.
\end{align*}
For $t\geq U_0$, nonnegativity on $(0,t]$ thus implies strict
positivity at $t$.

If $\mathcal M(b)\geq0$, Lemma~\ref{lem:cmbracket} gives
$D_b\geq0$ on $(0,U_0]$. If $D_b$ took a negative value beyond
$U_0$, continuity at $t_0=\inf\{t>U_0:D_b(t)<0\}$ would give
$D_b(t_0)=0$ and $D_b\geq0$ on $(0,t_0]$, contrary to the estimate
above. Thus $D_b\geq0$ on $\pos$, with strict inequality for
$t\geq U_0$. By \eqref{eq:cmcriterion} this implies $F_b\in\CM$. Conversely,
$F_b\in\CM$ implies $D_b\geq0$ on $\pos$, hence $\mathcal M(b)\geq0$.
\end{proof}

\begin{proof}[Proof of Theorem~\ref{thm:cm}]
In view of the cases settled at the beginning of the section, take
$a>0$ and $c\geq1$. By Lemma~\ref{lem:cmdens}, $D_b(t)$ is jointly
continuous on the compact rectangle $[b_-,a]\times[r_0,U_0]$.
Its minimum over $t$ is therefore continuous in $b$.
Lemmas~\ref{lem:cmbracket} and~\ref{lem:cmcompact} give
$\mathcal M(b_-)<0<\mathcal M(a)$, so \eqref{eq:cmroot} has a solution
in $(b_-,a)$.

Suppose $\mathcal M(b)\geq0$ for some $b\in[b_-,a]$. Then
$\mu_b\geq0$. For $u>0$ all terms of the sum in
\eqref{eq:cmincrement} are nonnegative and the first, $u v_a$,
is strictly positive on $\pos$. Retaining $u v_a$ and the zeroth term $\delta_0$ of the
convolution series in \eqref{eq:cmincrement} gives
\begin{equation}\label{eq:cmimprove}
 D_{b+u}(t)\geq D_b(t)+u\int_{[0,t]}v_a(t-s)\,\mu_b(\dd s)>0
 \qquad(t>0),
\end{equation}
since $\mu_b$ assigns positive mass to every neighbourhood of zero.
By compactness $\mathcal M(b+u)>0$. Thus \eqref{eq:cmroot} has a
unique solution $\alpha_a(c)$ in $[b_-,a]$ and every
$b\geq\alpha_a(c)$ is admissible. No monotonicity of $\mathcal M$
below its zero is needed. Indeed, $\mathcal M(b)\geq0$ for any
$b\in[b_-,\alpha_a(c))$ would imply $\mathcal M(\alpha_a(c))>0$.
Lemma~\ref{lem:cmbracket} excludes all $b<b_-$. For every admissible
$b$, Lemma~\ref{lem:cmbracket} or \eqref{eq:cmimprove} gives
$D_b>0$ on $(0,r_0]$. Differentiating \eqref{eq:cmintro} under the
integral, as permitted by \eqref{eq:cmabsolute} with $x/2$ in place of
$x$, yields strict complete monotonicity even at $b=\alpha_a(c)$.

To compare the thresholds, put $\beta=\beta_a(c)$. By
Theorem~\ref{thm:main}, $F_\beta\in\LC\subseteq\CM$. Hence
$\beta\geq\alpha_a(c)$ and $\mu_\beta\geq0$. Also $\beta<a$ by
\eqref{eq:bounds}. The only zero of the nonnegative kernel $K_\beta$
is $\tau_a(c)$. For fixed $t>0$, the density $D_\beta(s)$ is
strictly positive for $0<s<\min\{t,r_0\}$, and $K_\beta(t-s)$
can vanish at most once on this interval. The integral in
\eqref{eq:volterra} is therefore strictly positive for every $t>0$.
By continuity on $[r_0,U_0]$ we have $\mathcal M(\beta)>0$,
which proves $\alpha_a(c)<\beta_a(c)$.
\end{proof}

\subsection{A finite characterization and an example}
At the threshold, $D_b$ vanishes at an interior minimum. A lower
bound on $\partial_bD_b$ at such a point reduces the search for
$\alpha_a(c)$ to a finite set of solutions of two analytic equations.

\begin{proposition}\label{prop:finite}
Set
\[
 \Lambda=\dfrac{1-e^{-aU_0}}{U_0}
           \dfrac{r_0^\sigma}{\Gamma(1+\sigma)}.
\]
In $[b_-,a]\times[r_0,U_0]$ the system
\begin{equation}\label{eq:cmcontacts}
 D_b(t)=0,\qquad \partial_t D_b(t)=0,\qquad
 \partial_b D_b(t)\geq\Lambda
\end{equation}
has a nonempty finite set of solutions. The largest value of $b$
among these solutions is $\alpha_a(c)$.
\end{proposition}

\begin{proof}
Put $\alpha=\alpha_a(c)$. Lemmas~\ref{lem:cmbracket}
and~\ref{lem:cmcompact} give $D_\alpha>0$ at both endpoints of
$[r_0,U_0]$. Since $\mathcal M(\alpha)=0$, some interior point
$t_*$ satisfies $D_\alpha(t_*)=\partial_tD_\alpha(t_*)=0$.
The function $v_a(t)=\int_0^a e^{-st}\dd s$ is decreasing.
Restricting the integral in \eqref{eq:cmdb} to $[0,r_0]$, we obtain
\[
 \left.\partial_bD_b(t_*)\right|_{b=\alpha}
 \geq v_a(U_0)\mu_\alpha([0,r_0])\geq\Lambda>0.
\]
Thus $(\alpha,t_*)$ solves \eqref{eq:cmcontacts}, and
\eqref{eq:cmimprove} excludes every $b>\alpha$.

The solution set is closed in the given rectangle. At any solution,
$\partial_bD_b(t)>0$, so the analytic implicit function theorem
represents the zero set of $D_b(t)$ locally as a graph $b=\varphi(t)$.
Along this graph,
\[
 \varphi'(t)=-\dfrac{\partial_tD_b(t)}{\partial_bD_b(t)}
                  \bigg|_{b=\varphi(t)} .
\]
If distinct solutions accumulated at the given point, their
$t$-coordinates would be distinct zeros of $\varphi'$ accumulating
in its domain. Analyticity would force $\varphi'$ to vanish
identically near the point. For the resulting constant value of $b$,
$D_b$ would vanish on an open interval and hence on $\pos$, contrary
to Lemma~\ref{lem:cmbracket}. This argument applies also at boundary
points of the rectangle, since the implicit function is defined in
an open neighbourhood. Every solution is therefore isolated, and
compactness gives finiteness.
\end{proof}

The uniqueness assertion in Theorem~\ref{thm:cm} concerns $b$.
The density at the threshold is nonnegative, real analytic and
positive near zero. The first nonzero term of its Taylor expansion
at any zero must therefore have even degree and positive coefficient.
The argument leaves open the number and orders of the zeros.
For $0<a\leq1$ and $c\geq1$,
Theorem~\ref{thm:contact} determines both without imposing the
derivative bound in \eqref{eq:cmcontacts}. In general, finiteness
alone gives no procedure for isolating all the solutions of
\eqref{eq:cmcontacts}.

The strict separation in \eqref{eq:order} also admits an elementary
illustration with rational parameters. The proof requires no
evaluation of either threshold.

\begin{proposition}\label{prop:cmexample}
For $a=1$, $b=-1000$ and $c=1000+1/13$,
\[
 F_{1,-1000,13001/13}\in\CM_{\mathrm{s}}\setminus\LC.
\]
\end{proposition}

\begin{proof}
Write $F=F_{a,b,c}$ for this choice of parameters. Its kernel is
\[
 K(t)=\dfrac1{13}+1001e^{-t}-\dfrac{1-e^{-t}}t-T(t).
\]
In particular,
\[
 K(12)<-\dfrac1{156}+\left(1001+\dfrac1{12}\right)e^{-12}<0,
\]
so $F\notin\LC$ by Lemma~\ref{lem:criterion}. The bounds
$e^{12}>156169$, $e^{11}<61000$ and $e^7<1200$ used here and below
follow from $271/100<e<272/100$ by integer arithmetic.

To prove complete monotonicity, set $g=\mathbf{1}_{[5,7]}/16$ and
\[
 G(x)=1+\mathcal Lg(x)=1+\dfrac{e^{-5x}-e^{-7x}}{16x}.
\]
Then $G\in\CM_{\mathrm{s}}$. Since $\|g\|_1=1/8$, expansion of
$\log(1+\mathcal Lg)$ gives $-(\log G)'=\mathcal L Q$, where
\[
 Q(t)=t\sum_{n=1}^\infty\dfrac{(-1)^{n-1}}{n}g^{*n}(t).
\]
Indeed, $g^{*n}$ is supported on $[5n,7n]$ and
$\|g^{*n}\|_\infty\leq(1/16)(1/8)^{n-1}$. Since $t/n\leq7$ on this
support, the differentiated series under the Laplace integral is
dominated by $e^{-xt}$ times a convergent geometric series.

It suffices to prove $K>Q$, for then $F/G$ is logarithmically
completely monotone. By \eqref{eq:Tbounds},
\[
 K(t)>S(t):=\dfrac1{13}-\dfrac1t+1000e^{-t}.
\]
For $0<t\leq1$ the bound $(1-e^{-t})/t\leq1$ gives
$K(t)>1/13-1+1000/e>0$. On $[1,11]$ we have $S'(t)<0$ because
$e^t/t^2\leq\max\{e,e^{11}/121\}<1000$. Moreover,
\[
 S(11)>-\dfrac2{143}+\dfrac1{61}>0,\qquad
 S(7)>\dfrac1{13}-\dfrac17+\dfrac56>\dfrac7{16}.
\]
Since $S(t)>0$ for $t\geq13$, we have $K>0$ outside $(11,13)$.

On $[5,7]$ we have $Q(t)=t/16\leq7/16<S(7)\leq S(t)$. On $[10,14]$
only the second convolution contributes, giving
\[
 Q(t)=-\dfrac{t(2-|t-12|)}{512}\leq0.
\]
In particular, $Q(t)\leq-11/512<-2/143<K(t)$ on $[11,13]$.
For $t\geq15$,
\[
 |Q(t)|\leq\dfrac72\sum_{n=3}^\infty 8^{-n}
 =\dfrac1{128}<\dfrac2{195}\leq\dfrac1{13}-\dfrac1t<K(t).
\]
At all remaining points $Q=0$ and $K>0$. Thus
$-(\log(F/G))'=\mathcal L(K-Q)$ is completely monotone and
$F/G\in\LC\subseteq\CM$. Since $G\in\CM_{\mathrm{s}}$, Leibniz's
rule gives $F=G(F/G)\in\CM_{\mathrm{s}}$.
\end{proof}

\subsection{The double zero of the density at the threshold}\label{sec:short}

We first fix $0<a\leq1$ and $c=1$. We abbreviate $F_{a,b,1}$ to $F_b$ and
write $\alpha=\alpha_a(1)$. By Theorem~\ref{thm:cm} and
\eqref{eq:bounds},
\[
 0<1+\alpha<1+\beta_a(1)<a/2.
\]
In particular, $\alpha$ lies in $(-1,a-1)$. For each $b$ in this
range the density in \eqref{eq:eta} is negative precisely on
$(1+b,a)$, up to endpoint values. Its endpoints determine a rational
factor that makes the product a Stieltjes transform.

\begin{lemma}\label{lem:stfactor}
Let $0<a\leq1$, $c=1$, $-1<b<a-1$ and $d=1+b$. There is a positive
measure $\omega_b$ on $[0,\infty)$ with
$\int_{[0,\infty)}(1+s)^{-1}\omega_b(\dd s)<\infty$ such that
\begin{equation}\label{eq:stfactor}
 \mathcal G_b(x)=e^{1-a}\dfrac{x+a}{x+d}F_b(x)
       =1+\int_{[0,\infty)}\dfrac{\omega_b(\dd s)}{x+s}.
\end{equation}
For $L_{a,d}=(\partial_t+d)(\partial_t+a)$ one has
\begin{equation}\label{eq:contactpositive}
 L_{a,d}D_b(t)=\int_{[0,\infty)}(s-d)^2e^{-st}\,\omega_b(\dd s)>0
 \qquad(t>0).
\end{equation}
\end{lemma}

\begin{proof}
Since $0<d<a\leq1$, the density in \eqref{eq:eta} is, up to its
values at the endpoints,
\[
 \eta_b(s)=
 \begin{cases}
 d-s,&0<s<a,\\
 1,&a<s<1,\\
 1-\lfloor s\rfloor/s,&s>1 .
 \end{cases}
\]
The middle interval is empty when $a=1$. By \eqref{eq:inverse},
$h_b=\mathcal L\eta_b$. The bound $|\eta_b(s)|\leq1/s$ for $s>1$
gives absolute convergence of the iterated integral in
$\mathcal L h_b(x)$. Fubini's theorem and Lemma~\ref{lem:cmdens}
therefore give
\[
 \log\bigl(e^{1-a}F_b(x)\bigr)
       =\int_0^\infty\dfrac{\eta_b(s)}{x+s}\dd s .
\]
The set on which $\eta_b<0$ is $(d,a)$ up to endpoints. Since
$\log((x+a)/(x+d))=\int_d^a(x+s)^{-1}\dd s$, we obtain
\[
 \log\mathcal G_b(x)=
     \int_0^\infty\dfrac{\xi_b(s)}{x+s}\dd s,\qquad
 \xi_b=\eta_b+\mathbf1_{(d,a)} .
\]
On $(d,a)$ the new density is $1+d-s$, which lies between $0$ and
$1$ because $a\leq1$. On $(0,d)$ it is $d-s$, and on $(a,\infty)$
it agrees with $\eta_b$. Hence $0\leq\xi_b\leq1$ almost everywhere.

The integral extends holomorphically to the cut plane. For real $x$
and $y>0$, the Poisson integral in \eqref{eq:poisson} gives
\[
 0\leq-\operatorname{Im}\log\mathcal G_b(x+iy)
 =\int_0^\infty\dfrac{y\xi_b(s)}{(x+s)^2+y^2}\dd s<\pi.
\]
Thus $\operatorname{Im}\mathcal G_b\leq0$ in the upper half-plane.
The Stieltjes criterion \cite[Theorem~13]{KP} gives
\eqref{eq:stfactor}, with constant term $\mathcal G_b(+\infty)=1$.

Put $E_a(t)=e^{-at}$ and
$g_b(t)=\int_{[0,\infty)}e^{-st}\,\omega_b(\dd s)$.
Tonelli's theorem gives $\mathcal G_b=1+\mathcal Lg_b$.
The integrability of $(1+s)^{-1}$ against $\omega_b$ implies that
$g_b$ is integrable near zero and permits differentiation of every
order under the integral for $t>0$. Inverting the identity
\[
 e^{1-a}F_b(x)=\left(1-\dfrac{a-d}{x+a}\right)\mathcal G_b(x)
\]
and using uniqueness of the Laplace transform, we find
\begin{equation}\label{eq:gconv}
 D_b=g_b-(a-d)(E_a+E_a*g_b),\qquad
 D_b'+aD_b=g_b'+d g_b .
\end{equation}
The term $E_a$ comes from the unit atom at zero. The second identity
follows from $(E_a*g_b)'=g_b-aE_a*g_b$. Applying $\partial_t+d$
to both sides yields $L_{a,d}D_b=(\partial_t+d)^2g_b$, which is
the integral in \eqref{eq:contactpositive}.

If this integral vanished for some $t>0$, the measure $\omega_b$
would be concentrated at $d$. Its mass there would be finite, and
$d>0$ would imply $\mathcal G_b(0+)<\infty$. On the other hand,
the expansion of $\log\Gamma(1+x)$ at zero and the limit
$(1+a/x)^x\to1$ give
\[
 \mathcal G_b(x)\sim
 \dfrac{e^{1-a-\gamma_{\rm E}}a^{b+1}}d\,x^{-d}
 \qquad(x\downarrow0).
\]
This contradiction proves strict positivity.
\end{proof}

To interpret \eqref{eq:contactpositive}, put $k=a-d>0$, $u=e^{kt}$
and $Y_f(u)=e^{at}f(t)$ for $f\in C^2(0,\infty)$. Since
$\mathrm{d}/\mathrm{d}u=(ku)^{-1}\mathrm{d}/\mathrm{d}t$,
\begin{equation}\label{eq:contactconvex}
 Y_f'(u)=\dfrac{e^{dt}}k(f'+af)(t),\qquad
 Y_f''(u)=\dfrac{e^{(2d-a)t}}{k^2}L_{a,d}f(t).
\end{equation}
Thus $L_{a,d}f>0$ makes $Y_f$ strictly convex on $(1,\infty)$.
The intercept of the tangent at $u$ is
\begin{equation}\label{eq:contacttangent}
 Y_f(u)-uY_f'(u)=-\dfrac{e^{at}}{k}(f'+df)(t).
\end{equation}
In particular, if $f'+af>0>f'+df$ at one point and $L_{a,d}f>0$
everywhere, the tangent there has positive slope and positive
intercept. Convexity gives $Y_f>0$ on $(1,\infty)$, hence $f>0$
on $\pos$.

\begin{proof}[Proof of Theorem~\ref{thm:contact} for $c=1$]
By Theorem~\ref{thm:cm}, $D_\alpha$ is nonnegative and vanishes at
some $t_a\in[r_0,U_0]$. The strict endpoint estimates in
Lemmas~\ref{lem:cmbracket} and~\ref{lem:cmcompact} place $t_a$ in the
interior of this interval. In particular, $D_\alpha'(t_a)=0$.

Suppose that $(b,t)$ satisfies \eqref{eq:stationaryCM}.
For $b>\alpha$, \eqref{eq:cmimprove} gives $D_b>0$ everywhere.
It follows that $-1<b\leq\alpha<a-1$, so Lemma~\ref{lem:stfactor}
applies. Put $d=1+b$. By \eqref{eq:contactconvex}, $Y_{D_b}$ is strictly convex,
and both its value and its derivative vanish at $u=e^{(a-d)t}$.
Its tangent at $u$ is therefore the horizontal axis. At every other
point its graph lies strictly above this tangent. Multiplication
by $e^{-at}$ preserves the sign, so $D_b$ is nonnegative on $\pos$
and vanishes only at $t$. By \eqref{eq:cmcriterion} and
Theorem~\ref{thm:cm} we have $b\geq\alpha$. Thus $b=\alpha$ and
$t=t_a$, proving uniqueness of both the pair and the global minimizer.

At $t=t_a$, both $D_\alpha$ and $D_\alpha'$ vanish.
Expanding the operator in \eqref{eq:contactpositive} now gives
\[
 D_\alpha''(t_a)=L_{a,1+\alpha}D_\alpha(t_a)>0 .
\]
To locate this zero for $0<a\leq1/2$, put
$\ell_a=\log(1/a)/a$. The function $1+t-e^{at}$ is strictly
concave, vanishes at zero, has positive derivative there and tends
to $-\infty$. Its unique positive zero $r_a$ exceeds $\ell_a$
because $\log(1/a)>1-a$ gives $e^{a\ell_a}<1+\ell_a$.
For $0<t\leq r_a$ put $u=e^{-at}$. Then $T(t)<e^{-t}\leq u^2$
by \eqref{eq:Tbounds}, and $(1-u)/t\leq a$. Since $1+\alpha>0$,
\eqref{eq:cmh} gives
\[
 \begin{aligned}
 t h_\alpha(t)
   &=(1+\alpha)(1-u)+(1+a)u-T(t)-\dfrac{1-u}t\\
   &>u(1-u)+au-\dfrac{1-u}t
     \geq(1-u)\left(u-\dfrac{1-u}t\right)\geq0 .
 \end{aligned}
\]
The last inequality follows from $e^{at}\leq1+t$. Every argument
of $h_\alpha$ in the convolutions in \eqref{eq:cmseries} lies
in $(0,t]$ up to a null set. Hence $D_\alpha(t)\geq h_\alpha(t)>0$
there. This proves $t_a>r_a>\ell_a$ and $at_a\to\infty$.
For $a=1$, Proposition~\ref{prop:short}
gives $e^{-4}<t_1<25$ independently of uniqueness. The improvement
$t_1<21/10$ is proved with \eqref{eq:cmsharp}, using only the
preliminary bound.
\end{proof}

\begin{proof}[Proof of Theorem~\ref{thm:contact} for $c>1$]
Fix $0<a\leq1$. To distinguish the densities for different values
of $c$, write $D_b^{(c)}$ for $D_b$ in \eqref{eq:cmintro}. Put
\begin{equation}\label{eq:tiltedCM}
 d_a(c)=c+\alpha_a(c),\qquad
 H(d,c,t)=e^{at}D_{d-c}^{(c)}(t),\qquad h=c-1.
\end{equation}
By \eqref{eq:order} and \eqref{eq:bounds},
$0<d_a(c)<c+\beta_a(c)<a/2$. At $b=\alpha_a(c)$ the density
is nonnegative and has a zero in $(r_0,U_0)$ by \eqref{eq:cmroot}
and Lemmas~\ref{lem:cmbracket} and~\ref{lem:cmcompact}. This zero
is stationary. For any solution of \eqref{eq:stationaryCM},
\eqref{eq:cmimprove} excludes $b>\alpha_a(c)$. It therefore suffices
to consider $0<d=b+c\leq d_a(c)$.

The identity
\[
 F_{a,d-c,c}(x)=(x+a)^{-h}F_{a,d-1,1}(x)
\]
reduces the question to the case $c=1$. Set
$Y(t)=e^{at}D_{d-1}^{(1)}(t)$ and $k=a-d>0$.
By Lemma~\ref{lem:stfactor},
\[
 Y''(t)-kY'(t)=e^{at}L_{a,d}D_{d-1}^{(1)}(t)>0 .
\]
Thus $e^{-kt}Y'(t)$ is strictly increasing. We also have
\[
 Y(s)=\tfrac12\log(1/s)+O(1),\qquad sY'(s)=O(1)
 \qquad(s\downarrow0).
\]
Indeed, in the proof of Lemma~\ref{lem:cmdens} the estimate
$|h_{d-1}(z)|\leq C|z|^{-1/2}$ holds down to zero in
$|\arg z|\leq\pi/3$, locally uniformly in complex $d$.
By \eqref{eq:cmdirichlet} with $\sigma=0$, the terms of order
$n\geq2$ in \eqref{eq:cmseries} then have bounded sum near zero.
The first term gives the logarithm, and the Cauchy estimate for
the bounded remainder on $|z-s|=s/2$ gives the derivative bound.
In particular, $Y'$ is negative somewhere, hence negative near zero.

Convolution with $e^{-at}t^{h-1}/\Gamma(h)$ and the substitution
$s=tv$ give
\[
 P(t):=\dfrac{\Gamma(h)}{t^h}H(d,c,t)
 =\dfrac1t+\int_0^1(1-v)^{h-1}Y(tv)\dd v .
\]
The first term comes from the unit atom in \eqref{eq:cmintro} at
$c=1$. The bound on $sY'(s)$ permits differentiation under the
integral, giving
\[
 Q(t):=t^2P'(t)
 =-1+\int_0^t s(1-s/t)^{h-1}Y'(s)\dd s .
\]
If $Q$ has a zero, $Y'$ must take positive values. In this case
there is a unique $r>0$ with $Y'(r)=0$, and $Y''>kY'>0$ on
$(r,\infty)$. Clearly $Q(t)<0$ for $0<t\leq r$.

For $0<h\leq1$ and $t>r$, the integral over $(0,r)$ is
nondecreasing in $t$, since $Y'<0$ there and $(1-s/t)^{h-1}$
is nonincreasing in $t$. The integral over $(r,t)$ is
\[
 t^2\int_{r/t}^1 v(1-v)^{h-1}Y'(tv)\dd v .
\]
Its derivative is strictly positive. The term at the moving
endpoint vanishes, the weight is integrable at $1$, and both
$Y'$ and $Y''$ are positive for $r<tv<t$. Hence $Q'(t)>0$
for $t>r$.

For $h>1$, write $W_t(s)=(1-s/t)^{h-1}$ and
$m_t(s)=(h-1)s/[t(t-s)]$. We have $W_t(t)=0$ and
$\partial_t W_t(s)=m_t(s)W_t(s)$, whose singularity at $s=t$
is at worst of integrable order $h-2$. At a zero $t$ of $Q$,
$\int_0^t sW_t(s)Y'(s)\dd s=1$, so
\[
 Q'(t)=m_t(r)+
 \int_0^t s W_t(s)\bigl(m_t(s)-m_t(r)\bigr)Y'(s)\dd s>0 .
\]
Indeed, $m_t$ is strictly increasing in $s$, and $Y'$ changes
sign from negative to positive at $r$.

In either case every zero of $Q$ is a crossing from negative to
positive, so there is at most one. At a stationary zero $t$ of
$H$, both $P(t)$ and $Q(t)$ vanish. Thus $P$ has its unique
global minimum there, with $P''(t)=Q'(t)/t^2>0$. The same
conclusions hold for $D_{d-c}^{(c)}$, since $P(t)=P'(t)=0$
and the factor relating these functions is strictly positive.
By \eqref{eq:cmcriterion} we have $d\geq d_a(c)$, so equality
holds. This proves \eqref{eq:doubleCM} and uniqueness in
\eqref{eq:stationaryCM}.

We next examine the dependence on $c$. The integral for $P$ is
jointly holomorphic in $d,c,t$ near each real triple with $c>1$
and $t>0$. Indeed, the complex estimates above and
Lemma~\ref{lem:cmdens} give the integrable majorant
$C(1+|\log v|)(1-v)^{\varepsilon-1}$ on small neighbourhoods
with $\operatorname{Re}h\geq\varepsilon>0$. Thus $H$ is jointly
real analytic. At $d=d_a(c)$ and $t=t_{a,c}$ put
$U(s)=H(d,c,s)$ and $V(y)=(e^{ay}-1)/y$. All partial derivatives
in the following formulas are evaluated at $(d,c,t)$. We claim
\begin{equation}\label{eq:contactpartials}
 \begin{aligned}
 H_d&=\int_0^t V(y)U(t-y)\dd y>0,&
 H_c&=\int_0^t \dfrac{U(t-y)}{y}\dd y>0,\\
 H_{td}&=\int_0^t V'(y)U(t-y)\dd y>0,&
 H_{tc}&=-\int_0^t \dfrac{U(t-y)}{y^2}\dd y<0 .
 \end{aligned}
\end{equation}
The formula for $H_d$ follows from \eqref{eq:cmdb} and holds at
every $t>0$ with $d,c$ fixed. Differentiating the convolution
in the form $\int_0^t V(t-s)U(s)\dd s$ gives the formula for
$H_{td}$, since $V(0)U(t)=0$ at the contact. Both signs follow
from $V(y)=\int_0^a e^{ry}\dd r$ and the positivity of $U$ away
from $t$.

For $u>0$, convolution at fixed $d$ gives
\[
 H(d,c+u,t)=\dfrac1{\Gamma(u)}\int_0^t y^{u-1}U(t-y)\dd y .
\]
For $u>2$, differentiation in $t$ before the substitution $y=t-s$
gives
\[
 H_t(d,c+u,t)=\dfrac{u-1}{\Gamma(u)}
                   \int_0^t y^{u-2}U(t-y)\dd y .
\]
At the fixed contact, $U(t-y)=O(y^2)$ as $y\downarrow0$, and
$U$ is integrable near zero. Consequently the last integral is
real analytic in $u>0$, and the identity extends to all $u>0$.
Divide both identities by $u$ and let $u\downarrow0$. Since
$H=H_t=0$ and $u\Gamma(u)\to1$, dominated convergence gives
the two remaining formulas in \eqref{eq:contactpartials}.

At the contact, the Jacobian determinant of $(H,H_t)$ in
$(d,t)$ equals $H_d H_{tt}>0$. The analytic implicit function
theorem and uniqueness in \eqref{eq:stationaryCM} show that
$d_a(c)$ and $t_{a,c}$ are real analytic for $c>1$.
Differentiating the two equations gives
\begin{equation}\label{eq:contactslopes}
 d_a'(c)=-\dfrac{H_c}{H_d}<0,\qquad
 \dfrac{\partial t_{a,c}}{\partial c}
 =-\dfrac{H_{tc}+d_a'(c)H_{td}}{H_{tt}}>0 .
\end{equation}
\end{proof}

For $0<a\leq1$ and $c\geq1$ put $\alpha=\alpha_a(c)$.
Equation~\eqref{eq:cmdb} gives $\dot D_\alpha(t_{a,c})>0$, since $v_a>0$
and $\mu_\alpha$ has positive mass in every neighbourhood of zero.
In the original variables the Jacobian determinant is therefore
\[
 \left.\det\dfrac{\partial(D_b,D_b')}{\partial(b,t)}
 \right|_{(\alpha,t_{a,c})}
 =\dot D_\alpha(t_{a,c})D_\alpha''(t_{a,c})>0 .
\]
For $a>1$ the Stieltjes factor at $c=1$ can fail. Indeed, for
$0<d=1+b<1$, multiplying $F_b$ by $(x+a)/(x+d)$ changes the
density in \eqref{eq:extension} to $1+d-s-1/s<0$ on
$(1,\min\{a,2\})$. Thus the argument does not settle uniqueness
in this range.

\smallskip
\noindent\emph{The other stationary point.}
If either $c=1$ and $0<a\leq1$, or $a=1$ and $1<c\leq3/2$,
the density $D_\alpha$ has precisely two stationary points on
$\pos$. The first is the minimum $t_{a,c}$ and the second is a
strict local maximum.

\begin{proof}
Put $d=c+\alpha$ and
$\mathcal G(x)=e^{1-a}(x+a)F_{a,\alpha,c}(x)/(x+d)$.
For $c=1$, Lemma~\ref{lem:stfactor} gives $\mathcal G\in\St$.
For $a=1$ and $1<c\leq3/2$, the logarithm of $\mathcal G$ has
the representation \eqref{eq:extension} with the normalization
$\log\mathcal G(1)$ and density
\[
 \eta(s)+\mathbf1_{(d,1)}(s)=
 \begin{cases}
 d-s,&0<s<d,\\
 1+d-s,&d<s<1,\\
 c-\lfloor s\rfloor/s,&s>1 .
 \end{cases}
\]
This follows by writing $\log((x+1)/(x+d))=\int_d^1(x+s)^{-1}\dd s$.
Since $\lfloor s\rfloor/s>1/2$ for $s>1$, this density takes
values in $[0,1]$. The proof of \eqref{eq:strip} therefore gives
$\mathcal G\in\St$ in this case as well.

Write $\mathcal G=\mathbf1_{\{c=1\}}+\mathcal Lg$, where
$g(t)=\int_{[0,\infty)} e^{-st}\,\omega(\dd s)$ and $\omega$ is
the Stieltjes measure of $\mathcal G$. The constant follows from
Stirling's formula. As in \eqref{eq:gconv}, with $E_a(t)=e^{-at}$,
\[
 D_\alpha=g-(a-d)\bigl(\mathbf1_{\{c=1\}}E_a+E_a*g\bigr),
 \qquad L_{a,d}D_\alpha=(\partial_t+d)^2g .
\]
At zero $\mathcal G(x)$ is asymptotic to a positive multiple of
$x^{-d}$ with $0<d<1$. Hence $\omega$ has no atom at zero and
cannot be concentrated at $d$. It follows that $g(t)\to0$ at
infinity by dominated convergence and
\[
 L_{a,d}D_\alpha'(t)
 =-\int_{[0,\infty)}s(s-d)^2e^{-st}\,\omega(\dd s)<0 .
\]
By \eqref{eq:contactconvex}, $e^{at}D_\alpha'(t)$ is strictly
concave as a function of $e^{(a-d)t}$, so $D_\alpha'$ has at
most two zeros. It changes from negative to positive at
$t_{a,c}$ by \eqref{eq:doubleCM}. Since $0\leq D_\alpha\leq g$
and $D_\alpha$ is positive to the right of $t_{a,c}$, its
derivative must be negative somewhere on that interval. Thus a
second zero exists and is a strict local maximum of $D_\alpha$.
\end{proof}

In Sections~\ref{sec:starting} and~\ref{sec:quadratic} we take $a=c=1$ and write
$t_*=t_1$, $\alpha=\alpha_1(1)$ and $I=[e^{-4},25]$. In particular,
$L_d=L_{1,d}$, $k=1-d$ and $Y_f(e^{kt})=e^tf(t)$.

\subsection{Bounds for the thresholds and the contact point}\label{sec:starting}

The two outer inequalities in \eqref{eq:shortorder} require different
estimates. For the upper bound on $\beta_1(1)$ it suffices to prove
that $h_b$ is positive when $b=-171/250$. For the lower bound on
$\alpha$, a negative value of $h_b$ alone would only rule out
logarithmic complete monotonicity. At $b=-69/100$ we therefore
compare $h_b$ with a function whose convolution powers can be
evaluated explicitly.

\begin{lemma}\label{lem:hand}
Let $C_{\rm E}=(\log(2\pi)-\gamma_{\rm E})/2$. For $0<t\leq4$,
\begin{align}
 h_b(t)={}& C_{\rm E}-\dfrac12\log t
 +\dfrac{bt-1+(1+(1-b)t)e^{-t}}{t^2} \notag\\
 &+\dfrac{t}{12}-\dfrac{t^3}{2160}
 +\dfrac{t^5}{151200}-\dfrac{t^7}{8467200}+\mathcal E(t),
 \label{eq:hlocal}\\
 0<&\,\mathcal E(t)<\dfrac{t^9}{431101440},\qquad
 0<\mathcal E'(t)<\dfrac{t^8}{47900160}.\notag
\end{align}
\end{lemma}

\begin{proof}
By \eqref{eq:inverse},
\[
 h_b(t)=\dfrac{1-T(t)}{t}+\int_0^1(b-s)e^{-ts}\dd s .
\]
The integral is the fraction in \eqref{eq:hlocal}. To expand the
first term, we remove its logarithmic singularity and differentiate.
This gives
\[
 \dfrac{\mathrm{d}}{\mathrm{d}t}
 \left(\dfrac{1-T(t)}t+\dfrac12\log t\right)
 =\dfrac1t\left(\dfrac12\coth(t/2)-\dfrac1t\right)
 =\sum_{j\geq1}\dfrac{\mathcal B_{2j}t^{2j-2}}{(2j)!},
\]
where $\mathcal B_j$ denotes the $j$th Bernoulli number. Since
$|\mathcal B_{2j}|/(2j)!=2\zeta(2j)/(2\pi)^{2j}$, the terms alternate
and decrease in absolute value for $0<t<2\pi$. The remainder after
$j=4$ is positive and smaller than the term with $j=5$, namely
$t^8/47900160$. Integration from zero to $t$ gives the four powers
in \eqref{eq:hlocal} and the stated bounds on $\mathcal E$ and $\mathcal E'$.

Let $C_0$ denote the constant of integration. As $t\downarrow0$,
$h_b(t)=-\tfrac12\log t+C_0+b-\tfrac12+O(t)$.
The substitution $u=xt$ in $\log F_b=\mathcal Lh_b$ gives
\[
 x\log F_b(x)=\tfrac12(\log x+\gamma_{\rm E})
                  +C_0+b-\tfrac12+o(1)\qquad(x\to\infty).
\]
Here $\int_0^\infty e^{-u}\log u\dd u=-\gamma_{\rm E}$, and for
any fixed $\varepsilon>0$ the contribution from $t\geq\varepsilon$
is exponentially small since $\mathcal L|h_b|(1)<\infty$.
On the other hand, Stirling's formula gives
$x\log F_b(x)=\tfrac12\log(2\pi x)+b-\tfrac12+o(1)$.
Comparison of the constant terms yields $C_0=C_{\rm E}$.
\end{proof}

\begin{proof}[Proof of \eqref{eq:shortorder}]
All terminating decimals in this proof denote exact rational numbers.
For the evaluations of \eqref{eq:hlocal} we bound $e^{-x}$, $x>0$,
from below and above by its Taylor polynomials at zero of degrees
$27$ and $26$, respectively. For $1/2\leq y\leq2$ set
$z=(y-1)/(y+1)$. Integrating the geometric series for $1/(1-z^2)$
gives
\[
 \left|\log y-2\sum_{j=0}^{13}\dfrac{z^{2j+1}}{2j+1}\right|
 \leq\dfrac{2|z|^{29}}{29(1-z^2)}.
\]
For other positive arguments we first extract a power of two.

We shall use the bounds
\begin{equation}\label{eq:handconstants}
 0.63033070<C_{\rm E}<0.63033071 .
\end{equation}
In the identity $\pi=16\arctan(1/5)-4\arctan(1/239)$, retaining
eight terms of each alternating series and bounding each error by
the first omitted term gives $3.14159265358<\pi<3.14159265360$.
With $H_{10}=7381/2520$, Euler--Maclaurin summation gives
\[
 \left|\gamma_{\rm E}-\left(H_{10}-\log10-\dfrac1{20}
      +\sum_{j=1}^{4}\dfrac{\mathcal B_{2j}}{2j\,10^{2j}}\right)\right|
 \leq\dfrac1{240\cdot10^8}.
\]
Indeed, the cosine series of the periodic Bernoulli polynomial of
order eight bounds its absolute value by $|\mathcal B_8|$. The
remainder is therefore at most $|\mathcal B_8|/8!$ times the integral
of $|(u^{-1})^{(8)}|$ over $[10,\infty)$. Applying the logarithm
estimate to $2$, $5/4$ and $\pi/4$ now gives \eqref{eq:handconstants},
since $10=2^3(5/4)$ and $2\pi=2^3(\pi/4)$.

\smallskip
\noindent\emph{Upper bound for $\beta_1(1)$.}
Take $b=-171/250$, so that $d=1+b=79/250$. Since
$h_b=\mathcal L\eta_b$,
\begin{equation}\label{eq:kernelconvex}
 L_dh_b(t)=\int_0^\infty(s-d)(s-1)\eta_b(s)e^{-st}\dd s>0 .
\end{equation}
In fact, $(s-d)(s-1)$ and $\eta_b(s)$ have the same sign almost
everywhere, and their product is positive on $(0,d)$.

At $t=319/200$, substitution in \eqref{eq:hlocal} gives
\[
 66<10^6h_b(t)<71,\qquad -43<10^6h_b'(t)<-38 .
\]
For these estimates it suffices to use
$0.2029085<e^{-t}<0.2029086$ and $0.4668737<\log t<0.4668738$
together with \eqref{eq:handconstants}. The derivative of the
numerator in \eqref{eq:hlocal} is $b-(b+(1-b)t)e^{-t}$.
At this point $10^6(h_b'+h_b)>66-43>0$ and
$10^6(h_b'+dh_b)<-38+71\cdot79/250<0$. By
\eqref{eq:contactconvex}--\eqref{eq:contacttangent} the tangent
to $Y_{h_b}$ has positive slope and positive intercept. Strict
convexity then gives $h_b>0$ on $\pos$. Theorem~\ref{thm:main}
implies $b\geq\beta_1(1)$. Equality would force $K_b=t h_b$ to
vanish at the maximizer in \eqref{eq:beta}, so $\beta_1(1)<-171/250$.

\smallskip
\noindent\emph{Lower bound for $\alpha$.}
Take $b=-69/100$, $d=1+b$ and $h=h_b$. Set
\[
 \lambda=\dfrac{10}{3},\qquad q(t)=\dfrac{e^{-\lambda t}}{2\sqrt t},
 \qquad f=h-q,\qquad T_0=\dfrac{17}{10}.
\]
We claim that $h(t)\leq q(t)$ for $0<t\leq T_0$. By the gamma
integral, the Laplace density of $q$ vanishes on $(0,\lambda)$ and
equals $1/(2\sqrt{\pi(s-\lambda)})$ for $s>\lambda$. On the latter
interval it exceeds $1/s\geq\eta_b(s)$, since
$s^2\geq4\lambda(s-\lambda)>4\pi(s-\lambda)$.
The sign argument in \eqref{eq:kernelconvex} applies to the present
value of $d$ as well. Thus the Laplace density of $L_df$ is
nonnegative to the left of $\lambda$ and negative to its right.
Differentiating $e^{\lambda t}L_df(t)$ under the integral introduces
the factor $\lambda-s$, so the derivative is strictly positive.
By \eqref{eq:contactconvex}, $Y_f''$ can change sign at most once,
from negative to positive.

For $\tau=3/4$, Lemma~\ref{lem:hand} and the preceding rational
bounds give
\[
 \begin{aligned}
 0.0428<h(\tau)<0.043,\qquad
 &-0.1795<h'(\tau)<-0.1793,\\
 h(1)<0.013,\qquad h'(1)<-0.075,\qquad
 &h(T_0)<-0.0024 .
 \end{aligned}
\]
The exponential bounds and $1.732<\sqrt3<1.733$ give
$0.0473<q(\tau)<0.0475$ and $q(1)<0.018$. Write $W=f'+f$.
Since $q'=-(\lambda+1/(2t))q$, we obtain
\[
 f(\tau)<-0.004,\qquad
 0<W(\tau)=h'(\tau)+h(\tau)+3q(\tau)<0.007,\qquad W(1)<0 .
\]
For the last inequality we used $W(1)=h'(1)+h(1)+(17/6)q(1)$.

Put $k=69/100$ and $u(t)=e^{kt}$. By \eqref{eq:contactconvex},
$Y_f'$ is positive at $u(\tau)$ and negative at $u(1)$. By the sign pattern of $Y_f''$,
$Y_f'$ either decreases throughout or decreases to a minimum and
then increases. In either case $Y_f'>0$ on $(1,u(\tau))$, whence
$Y_f(u)<Y_f(u(\tau))<0$ there. On $[u(\tau),u(1)]$, the maximum of
$Y_f'$ is attained at $u(\tau)$. Integrating this upper bound gives
\[
 e^{-\tau}Y_f(u)\leq f(\tau)+W(\tau)\dfrac{e^{k/4}-1}{k}
 <-0.004+\dfrac{0.007}{3}<0 ,
\]
where $e^{k/4}\leq(1-k/4)^{-1}$. Beyond $u(1)$ the derivative $Y_f'$
can cross zero only from below. Consequently $Y_f$ attains its maximum
on $[u(1),u(T_0)]$ at an endpoint. We have just proved $Y_f(u(1))<0$,
and $h(T_0)<0<q(T_0)$ gives $Y_f(u(T_0))<0$. This proves the claim.

Suppose, for a contradiction, that $\alpha\leq-69/100=b$.
By Theorem~\ref{thm:cm}, $\mu_b=\delta_0+D_b(t)\dd t$
is nonnegative. On $[0,T_0]$ we have the identity of measures
\[
 \sum_{m=0}^\infty\dfrac{q^{*m}}{m!}
 =\mu_b*\sum_{m=0}^\infty\dfrac{(q-h)^{*m}}{m!}.
\]
Indeed, both $h$ and $q$ are integrable on $(0,T_0)$, so the
convolution series converge absolutely in total variation on $[0,T_0]$. The identity follows from
\eqref{eq:cmseries} by the binomial formula, with zeroth powers
equal to $\delta_0$. All terms on the right are nonnegative on
$[0,T_0]$. Retaining the contributions from $\mu_b*\delta_0$ and
$\delta_0*(q-h)$ and cancelling $q$ yields
\[
 D_b(t)\leq h(t)+\sum_{m=2}^\infty\dfrac{q^{*m}(t)}{m!}
 \qquad\text{for almost every }t\in(0,T_0).
\]
The beta integral gives
$q^{*m}(t)=e^{-\lambda t}(\sqrt{\pi}/2)^m t^{m/2-1}/\Gamma(m/2)$.
For $m\geq2$ the ratio of the term of index $m+2$ to that of index
$m$ in the series is $\pi t/[2m(m+1)(m+2)]$, uniformly bounded
by $\pi T_0/48<1/8$. The even and odd subseries therefore converge
uniformly on $[0,T_0]$ after continuous extension of their terms
to zero. Since $D_b$ and $h$ are continuous on $(0,T_0]$, the
inequality holds throughout that interval, in particular at $T_0$.
Thus
\[
 D_b(T_0)\leq h(T_0)+\dfrac{e^{-\lambda T_0}}{T_0}
               \sum_{m=2}^{\infty}a_m,\qquad
 a_m=\dfrac{(\sqrt{\pi T_0}/2)^m}{m!\,\Gamma(m/2)} .
\]
Now $a_2=\pi T_0/8<0.67$, $a_3=\pi T_0^{3/2}/24<0.30$, and
$a_{m+2}/a_m=\pi T_0/[2m(m+1)(m+2)]<1/8$ for $m\geq2$.
Since $e^{-17/3}<0.0035$, summing the two geometric majorants gives
\[
 D_b(T_0)<-0.0024+
       \dfrac{0.0035}{1.7}(0.67+0.30)\dfrac87<0 ,
\]
contrary to $D_b\geq0$. Hence $\alpha>-69/100$. The strict
inequality $\alpha<\beta_1(1)$ follows from Theorem~\ref{thm:cm}.
\end{proof}

By \eqref{eq:shortorder}, $-3/4<\alpha<0$.
For $a=c=1$, \eqref{eq:cmwindow} gives $r_0=e^{-15/2}$ and
$U_0=20e^3+64e^6$. For $-3/4\leq b\leq0$, an estimate for
the integral of the negative part of $K_b-1/8$ allows us to replace
$[r_0,U_0]$ by $I=[e^{-4},25]$.

\begin{proposition}\label{prop:short}
For $-3/4\leq b\leq0$ let $m(b)=\min_{t\in I}D_b(t)$.
Then $F_b\in\CM$ if and only if $m(b)\geq0$. The unique solution of
$m(b)=0$ in this range is $b=\alpha$, and every positive zero of
$D_\alpha$ lies in the interior of $I$.
\end{proposition}

\begin{proof}
Fix $-3/4\leq b\leq0$. Since $\sigma=0$ and
$0\leq A_1(t)-T(t)\leq t/2$, the estimate for $(1-T(t))/t$
in the proof of Lemma~\ref{lem:cmbracket}, together with
$w_1(t)/t\leq1$, gives
\[
 h_b(t)\geq\dfrac13\log(1/t)-\dfrac12-\dfrac34
          \geq\dfrac1{12}\qquad(0<t\leq e^{-4}).
\]
On this interval the first term of the density in \eqref{eq:cmseries}
is $h_b$ and every higher convolution power is nonnegative. Thus
$D_b(t)>0$ for $0<t\leq e^{-4}$.

For $u>0$ write
\[
 K_b(u)=1+\bigl(e^{-u}-T(u)\bigr)-\dfrac{w_1(u)}u+bw_1(u).
\]
By \eqref{eq:Tbounds}, $e^{-u}-T(u)>0$. Using
$w_1(u)/u\leq\min\{1,1/u\}$ and $bw_1(u)\geq-3/4$
gives the lower bound in
\begin{equation}\label{eq:shortK}
 \max\left\{-\dfrac34,\dfrac14-\dfrac1u\right\}<K_b(u)\leq1.
\end{equation}
The upper bound follows from $A_1(u)>0$ and $b\leq0$.
Set $\zeta_b(u)=\max\{1/8-K_b(u),0\}$. By \eqref{eq:shortK},
$\zeta_b(u)\leq7/8$ for $0<u\leq1$, $\zeta_b(u)\leq1/u-1/8$ for $1\leq u\leq8$,
and $\zeta_b(u)=0$ for $u\geq8$. Consequently,
\begin{equation}\label{eq:shortq}
 \int_0^8 \zeta_b(u)\dd u
 \leq \dfrac78+\int_1^8\left(\dfrac1u-\dfrac18\right)\dd u
 =\log 8.
\end{equation}

Suppose that $t\geq25$ and $D_b\geq0$ on $(0,t]$. Write
$N(s)=\mu_b([0,s])$. The unit atom at zero gives $N(t)\geq1$.
For $t-8\leq s\leq t$, the upper bound in \eqref{eq:shortK}
and the Volterra equation \eqref{eq:volterra} imply
\[
 sD_b(s)\leq N(s)\leq N(t),\qquad
 D_b(s)\leq\dfrac{N(t)}{t-8}.
\]
Using $K_b\geq1/8-\zeta_b$ in the same equation gives
\begin{align*}
 tD_b(t)&\geq\dfrac{N(t)}8-\int_{[0,t]}\zeta_b(t-s)\,\mu_b(\dd s)\\
 &=\dfrac{N(t)}8-\int_0^8 \zeta_b(u)D_b(t-u)\dd u\\
 &\geq N(t)\left(\dfrac18-\dfrac{\log8}{t-8}\right)>0 .
\end{align*}
The atom contributes nothing to the integral involving $\zeta_b$ because
$\zeta_b(t)=0$. The last inequality follows from \eqref{eq:shortq} and
$\log8<21/10<17/8$, since
$e^{7/10}>1+7/10+49/200+343/6000>2$.

Suppose $m(b)\geq0$. Our estimate near zero gives $D_b\geq0$ on
$(0,25]$. If the set $\{t>25:D_b(t)<0\}$ were nonempty, its
infimum $t_0$ would satisfy $t_0\geq25$, $D_b(t_0)=0$ and
$D_b\geq0$ on $(0,t_0]$, by continuity. This contradicts the
strict inequality just proved. Thus $D_b\geq0$ on $\pos$, and
\eqref{eq:cmcriterion} gives $F_b\in\CM$. Conversely, the same
criterion gives $m(b)\geq0$ whenever $F_b\in\CM$.

At $b=\alpha$, Theorem~\ref{thm:cm} and \eqref{eq:cmroot} give
$D_\alpha\geq0$ and at least one positive zero. The two strict
estimates place every such zero in $(e^{-4},25)$, so $m(\alpha)=0$.
For $b<\alpha$ in the stated range, the equivalence just proved
gives $m(b)<0$. For $b>\alpha$, \eqref{eq:cmimprove} and
compactness give $m(b)>0$.
\end{proof}

\subsection{Quadratic convergence to the threshold}\label{sec:quadratic}

If $\dot D_b>0$ on $I$, the largest $\xi$ for which
\[
 D_b(t)-\xi\dot D_b(t)\geq0\qquad(t\in I)
\]
is precisely $s(b)$. Thus the iteration linearizes the entire family
of inequalities before taking the minimum. In the terminology of
Newton's method for generalized equations \cite{FS}, put
$G(b)=D_b|_I$ and $M=\{f\in C(I):\min_I f=0\}$. The Newton step for
$G(b)\in M$ solves $G(b)+G'(b)(y-b)\in M$, giving $y=b-s(b)$.
Indeed, each of the linearized inequalities requires
$y\geq b-R(b,t)$, with equality for at least one $t\in I$.

For completeness, write the inclusion as $0\in G(b)+(-M)$. The minimum is Lipschitz continuous in the
supremum norm with constant one. Hence $M$ is closed and the
constant set-valued map $b\mapsto -M$ has closed graph. By
Lemma~\ref{lem:cmdens}, the first two parameter derivatives of $D_b$
are continuous and bounded on compact rectangles in $\R\times\pos$.
Taylor's formula, uniformly for $t\in I$, gives
$G'(b)\xi=\xi\dot D_b|_I$ and shows that $G'$ is locally Lipschitz.

The linearization at the solution has an explicit inverse.
By \eqref{eq:cmdb} the unit atom of $\mu_\alpha$ gives
$\dot D_\alpha(t)\geq v(t)\geq v(25)>0$ on $I$. For $z\in C(I)$,
the inclusion $G(\alpha)+G'(\alpha)\xi-z\in M$ requires
$\xi\geq(z(t)-D_\alpha(t))/\dot D_\alpha(t)$ for every $t$, with
equality somewhere. The quotient is continuous on $I$, so there
is exactly one solution,
\[
 \xi(z)=\max_{t\in I}\dfrac{z(t)-D_\alpha(t)}{\dot D_\alpha(t)} .
\]
Taking the difference of two such maxima in either order yields
\[
 |\xi(z)-\xi(w)|\leq\dfrac{\|z-w\|_\infty}{v(25)} .
\]
This verifies the strong regularity condition of \cite{FS}. Our
estimates below are independent of that local theory and apply from
the prescribed initial value $b_0=-171/250$.

\begin{proof}[Proof of Theorem~\ref{thm:quadratic}, first estimates]
We have proved \eqref{eq:shortorder} in Section~\ref{sec:starting}.
Recall that $v=v_1$, so that
$v(t)=\int_0^1e^{-st}\dd s$ and $v(0)=1$. Differentiating
\eqref{eq:cmincrement} once and twice at $u=0$ gives
\begin{equation}\label{eq:cmdots}
 \dot D_b=v*\mu_b,\qquad \ddot D_b=(v*v)*\mu_b .
\end{equation}
The coefficient argument in Lemma~\ref{lem:cmdens} justifies both
differentiations. For $b\geq\alpha$ the measure $\mu_b$ is positive
and has a unit atom at zero. Hence $\dot D_b(t)\geq v(t)>0$ and
$\ddot D_b(t)\geq(v*v)(t)>0$ for $t>0$.

For $0<y<t$ the two functions $e^{-sy}$ and $e^{-s(t-y)}$ decrease
strictly with $s$. Integrating the product of their differences
over the unit square gives
\[
 v(t)-v(y)v(t-y)=\dfrac12\int_0^1\int_0^1
 (e^{-sy}-e^{-ry})(e^{-s(t-y)}-e^{-r(t-y)})\dd r\dd s>0 .
\]
Integration in $y$ yields $(v*v)(t)<tv(t)$. Convolving with $\mu_b$
and using $t-s\leq t$ on $[0,t]$ now gives
\[
 0<\ddot D_b(t)<t\dot D_b(t)\qquad(b\geq\alpha,\ t>0).
\]
The atom at zero ensures strictness.

We need a sharper bound when $t$ is near the right endpoint of $I$.
For $0<y<t$, the identity $t/[y(t-y)]=1/y+1/(t-y)$ and the symmetry
under $y\mapsto t-y$ give
\begin{align*}
 \dfrac{(v*v)(t)}{v(t)}
 &=\int_0^t\dfrac{(1-e^{-y})(1-e^{-(t-y)})}{1-e^{-t}}
      \left(\dfrac1y+\dfrac1{t-y}\right)\dd y\\
 &=2\int_0^t v(y)\dfrac{1-e^{-(t-y)}}{1-e^{-t}}\dd y
 <2\int_0^t v(y)\dd y .
\end{align*}
For $0<y\leq1$, Taylor's formula gives
$e^{-y}>1-y+y^2/2-y^3/6$, whence
\[
 \int_0^1v(y)\dd y
  <\int_0^1(1-y/2+y^2/6)\dd y=\dfrac{29}{36}.
\]
On $[1,25]$ we retain the contribution of $e^{-y}/y$ on $[1,2]$ to
obtain
\[
 \int_1^{25}v(y)\dd y
 =\log25-\int_1^{25}\dfrac{e^{-y}}y\dd y
 <\log25-\dfrac1{2e^2}<\dfrac{13}{4}-\dfrac1{18}.
\]
Indeed $e<3$ follows by summing the exponential series with
$n!\geq2^{n-1}$ for $n\geq1$, strictly for $n\geq3$, and
$e^{13/8}>\sum_{j=0}^5(13/8)^j/j!>5$ gives $\log25<13/4$.
Since $29/36+13/4-1/18=4$, we conclude that
$(v*v)(t)<8v(t)$ for $0<t\leq25$. The inequality also holds at
zero, where $(v*v)(0)=0$. By \eqref{eq:cmdots},
\[
 \ddot D_b(t)=\int_{[0,t]}(v*v)(t-s)\,\mu_b(\dd s)
 <8\int_{[0,t]}v(t-s)\,\mu_b(\dd s)=8\dot D_b(t)
 \qquad(0<t\leq25).
\]

Fix $b>\alpha$ and put $\delta=b-\alpha$. For $t\in I$, integrating
$0<\partial_b\log\dot D_b(t)<8$ gives
\[
 e^{-8(b-x)}\dot D_b(t)\leq\dot D_x(t)\leq\dot D_b(t)
 \qquad(\alpha\leq x\leq b),
\]
with strict upper inequality for $x<b$. In the identity
\[
 R(b,t)=\dfrac{D_\alpha(t)}{\dot D_b(t)}
        +\int_\alpha^b\dfrac{\dot D_x(t)}{\dot D_b(t)}\dd x ,
\]
the first term is nonnegative on $I$ and vanishes at $t=t_*$.
Integration in $x$ gives the lower bound for every $t\in I$ and
the strict upper bound at $t_*$, whence
\begin{equation}\label{eq:cmdecrement}
 \dfrac{1-e^{-8\delta}}8\leq s(b)\leq R(b,t_*)<\delta .
\end{equation}
Thus $\alpha<b-s(b)<b$. Since $e^{-x}\leq1-x+x^2/2$ for $x\geq0$,
\[
 0<b-s(b)-\alpha\leq
 \delta-\dfrac{1-e^{-8\delta}}8\leq4\delta^2 .
\]
By \eqref{eq:shortorder}, $0<b_0-\alpha<3/500$. Setting
$z_n=4(b_n-\alpha)$, we have $0<z_0<3/125$ and $0<z_{n+1}\leq z_n^2$.
Iteration gives $z_n\leq z_0^{2^n}<(3/125)^{2^n}$. This proves
$e_n<\tfrac14(3/125)^{2^n}$ and the asserted monotone convergence.
We now sharpen the bound and compute the limiting error constant.

\smallskip
\noindent\emph{The convolution constant.}
To sharpen the estimates, retain the factor
$(1-e^{-(t-y)})/(1-e^{-t})$ in the symmetric integral above. We have
\[
 \mathcal C(t)=\dfrac{(v*v)(t)}{2v(t)}
    =\int_0^t v(y)\dfrac{e^t-e^y}{e^t-1}\dd y .
\]
We set $\mathcal C(0)=0$. The inequality $(v*v)(t)<tv(t)$ gives
$0<\mathcal C(t)<t/2$ for $t>0$, and hence continuity at zero.
For $0<y<t$,
\[
 \dfrac{\partial}{\partial t}\left(\dfrac{e^t-e^y}{e^t-1}\right)
 =\dfrac{e^t(e^y-1)}{(e^t-1)^2}>0 .
\]
When $t$ increases, the integrand increases on the original interval
and is positive in the interior of the added interval. Thus
$\mathcal C$ is strictly increasing. In particular, $\mathcal C_{25}$
is the least constant $B$ for which $(v*v)(t)\leq2Bv(t)$ throughout
$[0,25]$, since equality holds at $t=25$ for $B=\mathcal C_{25}$.

We give an explicit rational upper bound for $\mathcal C_{25}$.
Put $A=\int_0^{25}v(y)\dd y$. Integration by parts, using
$(1-e^{-y})\log y\to0$ as $y\downarrow0$, gives
\[
 A=(1-e^{-25})\log25-\int_0^{25}e^{-y}\log y\dd y
   =\log25+\gamma_{\rm E}+\int_{25}^\infty\dfrac{e^{-y}}y\dd y .
\]
For the second equality we used
$\int_0^\infty e^{-y}\log y\dd y=-\gamma_{\rm E}$ and integrated
the tail by parts. The last integral is less than $1/(25\cdot2^{25})$.
The Euler--Maclaurin estimate used in the derivation of
\eqref{eq:handconstants} gives
\[
 \gamma_{\rm E}+\log10
 <\dfrac{7381}{2520}-\dfrac1{20}+\dfrac1{1200}
 =\dfrac{72571}{25200}.
\]
Indeed, the three subsequent Bernoulli terms and the upper bound
on the remainder have sum at most
$-1/(120\cdot10^4)+1/(252\cdot10^6)<0$.
For $z=3/7$, integration of the geometric series gives
\[
 \log(5/2)
 <2\sum_{j=0}^{5}\dfrac{z^{2j+1}}{2j+1}
      +\dfrac{2z^{13}}{13(1-z^2)}
 =\dfrac{5181766142001}{5655154484980}<\dfrac{9163}{10000}.
\]
As $25=10(5/2)$, these estimates give
\[
 A<\dfrac{72571}{25200}+\dfrac{9163}{10000}
       +\dfrac{1}{25\cdot2^{25}}<\dfrac{18981}{5000}.
\]
To estimate the difference $A-\mathcal C_{25}$, observe that
$1/y\geq(50-y)/625$ for $0<y\leq25$, since $(25-y)^2\geq0$.
The numerator $e^y-2+e^{-y}$ is nonnegative. Consequently
\[
 \begin{aligned}
 A-\mathcal C_{25}
 &=\dfrac1{e^{25}-1}\int_0^{25}\dfrac{e^y-2+e^{-y}}y\dd y\\
 &>\dfrac1{625(e^{25}-1)}\int_0^{25}(50-y)(e^y-2)\dd y\\
 &=\dfrac{26e^{25}-1926}{625(e^{25}-1)}
   =\dfrac{26}{625}-\dfrac{1900}{625(e^{25}-1)}
   >\dfrac{83}{2000},
 \end{aligned}
\]
where the last inequality follows from $e^{25}>2^{25}$.
We obtain
\[
 \mathcal C_{25}<\dfrac{18981}{5000}-\dfrac{83}{2000}
                  =\dfrac{37547}{10000}<\dfrac{751}{200}.
\]

\smallskip
\noindent\emph{The refined error estimate.}
For $b\geq\alpha$ and $0<t\leq25$, \eqref{eq:cmdots} gives
\[
 \ddot D_b(t)=2\int_{[0,t]}\mathcal C(t-y)v(t-y)\,\mu_b(\dd y)
            <2\mathcal C(t)\dot D_b(t).
\]
Indeed, $\mathcal C(t-y)<\mathcal C(t)$ for $0<y<t$, and $\mu_b$
assigns positive mass to $(0,t)$ because $D_b$ is strictly positive
near zero. The contribution from the atom at zero is the same on
both sides. At $b=\alpha$ and $t=t_*$ this gives
\[
 0<\dfrac{\ddot D_\alpha(t_*)}{2\dot D_\alpha(t_*)}
    <\mathcal C(t_*)<\min\{\mathcal C_{25},t_*/2\},
\]
since $\mathcal C$ is strictly increasing, $t_*<25$, and
$\mathcal C(t)<t/2$ for every $t>0$.

For $b=\alpha+\delta>\alpha$ and $t\in I$ set
\[
 H_b(t)=\dfrac{\displaystyle\int_\alpha^b
                    (x-\alpha)\ddot D_x(t)\dd x}{\dot D_b(t)} .
\]
Here the dots refer to differentiation in the parameter, evaluated
at $x$. Integration by parts gives
\[
 \int_\alpha^b(x-\alpha)\ddot D_x(t)\dd x
    =\delta\dot D_b(t)-D_b(t)+D_\alpha(t),
 \qquad
 \delta-R(b,t)=H_b(t)-\dfrac{D_\alpha(t)}{\dot D_b(t)} .
\]
For $\alpha\leq x\leq b$, we have $\dot D_x(t)\leq\dot D_b(t)$
because $\ddot D_x(t)>0$. It follows that
\[
 0<H_b(t)<2\mathcal C(t)\int_\alpha^b(x-\alpha)\dd x
          =\mathcal C(t)\delta^2 .
\]
Choose any minimizer $t_b$ of $R(b,\cdot)$ on $I$. The last
identity for $\delta-R$ at $t_*$ and $t_b$, together with
$D_\alpha(t_*)=0$ and $D_\alpha(t_b)\geq0$, gives
\begin{equation}\label{eq:csqueeze}
 0<H_b(t_*)\leq\delta-s(b)\leq H_b(t_b)
     <\mathcal C_{25}\delta^2 .
\end{equation}
In particular $0<e_{n+1}<\mathcal C_{25}e_n^2$. Iteration yields
\[
 \mathcal C_{25}e_n\leq(\mathcal C_{25}e_0)^{2^n}
              <\left(\dfrac{3\mathcal C_{25}}{500}\right)^{2^n}.
\]
Since $\mathcal C_{25}<4$ and $2^n-1\geq0$, replacing
$\mathcal C_{25}^{\,2^n-1}$ by $4^{2^n-1}$ gives the last bound
in \eqref{eq:cmrate}. The optimality of $\mathcal C_{25}$ for
the convolution inequality alone does not imply optimality for
the errors of the iteration.

To determine the exact order of convergence, substitute
$x=\alpha+u\delta$ in $H_b(t)$. This gives
\[
 \dfrac{H_b(t)}{\delta^2}
 =\int_0^1 u\,\dfrac{\ddot D_{\alpha+u\delta}(t)}
                         {\dot D_{\alpha+\delta}(t)}\dd u
 \longrightarrow\dfrac{\ddot D_\alpha(t)}{2\dot D_\alpha(t)}
 \quad(\delta\downarrow0)
\]
uniformly for $t\in I$. Indeed, the derivatives are uniformly
continuous on $[\alpha,\alpha+1]\times I$, and the denominator
is at least $v(25)$. Let $b\downarrow\alpha$. Every accumulation
point $t_0$ of $t_b$ satisfies $R(\alpha,t_0)=0$ by joint
continuity and \eqref{eq:cmdecrement}. By \eqref{eq:doubleCM} and
compactness, $t_b\to t_*$. Dividing \eqref{eq:csqueeze} by $\delta^2$
and using uniform convergence now gives
\[
 \lim_{\delta\downarrow0}
 \dfrac{\delta-s(\alpha+\delta)}{\delta^2}
 =\dfrac{\ddot D_\alpha(t_*)}{2\dot D_\alpha(t_*)}>0 .
\]
Taking $\delta=e_n$ proves the limit and the exact order in
\eqref{eq:cmasymptotic}.
\end{proof}

\begin{proof}[Proof of the sharper bound in Theorem~\ref{thm:quadratic}]
Put $q=21/10$, $\beta=\beta_1(1)$ and fix $\alpha<b\leq b_0$.
By \eqref{eq:shortorder}, $0<\delta=b-\alpha<0.006$.
We shall prove that $R(b,t)>\delta$ for $q\leq t\leq25$.
Since $s(b)<\delta$ by \eqref{eq:cmdecrement}, this will place
every minimizer $t_b$ to the left of $q$. All terminating decimals
below denote exact rational numbers.

\smallskip
\noindent\emph{Bounds for the mass.}
Write $N_b(t)=\mu_b([0,t])$ and $M(t)=\int_0^t h_{b_0}(u)\dd u$.
By \eqref{eq:cmincrement}, $0\leq\mu_\alpha\leq\mu_b\leq\mu_{b_0}$.
Since $h_{b_0}>0$ by the proof of \eqref{eq:shortorder}, integrating
the $j$th convolution power in \eqref{eq:cmseries} over $[0,t]$
and enlarging the simplex $\sum u_i\leq t$, $u_i\geq0$, to the
cube $[0,t]^j$ gives an upper bound $M(t)^j$. Thus \eqref{eq:cmdots}
and $v\leq1$ give
\[
 \dot D_b(t)\leq N_b(t)\leq N_{b_0}(t)\leq e^{M(t)} .
\]
Set $P_j(x)=\sum_{i=1}^j(-1)^{i+1}x^i/(i\,i!)$. Taylor's formula
for $e^{-u}$ gives
$P_{2j}(x)<\int_0^x v(u)\dd u<P_{2j+1}(x)$ for $x>0$.
In particular $P_{12}(4)>1.965$. The fraction in
\eqref{eq:hlocal} equals $b_0v+v'$ for $b=b_0$. Integrating the
upper bound obtained by stopping after the positive term of degree
five, we get
\[
 \begin{aligned}
 M(4)&<4(C_{\rm E}+1/2-\log2)+\dfrac{16}{24}-\dfrac{256}{8640}
       +\dfrac{4096}{907200}+b_0 P_{12}(4)+v(4)-1\\
 &<4(0.631+0.5-0.693)+\dfrac{16}{24}-\dfrac{256}{8640}
       +\dfrac{4096}{907200}-0.684\cdot1.965-\dfrac34<0.3 .
 \end{aligned}
\]
Here we used \eqref{eq:handconstants}, $v(4)<1/4$ and
$\log2>2\sum_{j=0}^2 3^{-2j-1}/(2j+1)>0.693$.
For $u\geq4$ the formula for $K_b$ in the proof of
Proposition~\ref{prop:short} gives
$K_{b_0}(u)<0.316+1.684e^{-u}<0.35$, since
$e^4>\sum_{j=0}^7 4^j/j!>50$. Hence
$M(25)<0.3+0.35\log(25/4)<1$, since $e^2>25/4$.
We conclude that
\[
 N_b(4)<1.35,\qquad N_b(25)<3 ,
\]
using $e^{0.3}<1+0.3+0.3^2/[2(1-0.1)]=1.35$ by the ratio of
successive terms from the quadratic term onwards.

\smallskip
\noindent\emph{Location of the minimizers.}
Write $K_-=K_{-69/100}$. We first show that $K_-(t)>0.0027$ for
$t\geq q$. At $q$ we have
\[
 e^{-q}>\sum_{j=0}^{13}\dfrac{(-q)^j}{j!}>0.12245,\qquad
 \log q<2\sum_{j=0}^3\dfrac{z^{2j+1}}{2j+1}
             +\dfrac{2z^9}{9(1-z^2)}<0.74194,\quad z=\dfrac{11}{31}.
\]
The logarithm bound follows by integrating the geometric series
as in the proof of \eqref{eq:shortorder}. Using $C_{\rm E}>0.63033$ and
the positive remainder in \eqref{eq:hlocal} gives
\[
 \begin{aligned}
 K_-(q)&>q\left(0.63033-\dfrac{0.74194}{2}+\dfrac q{12}
        -\dfrac{q^3}{2160}+\dfrac{q^5}{151200}
        -\dfrac{q^7}{8467200}\right)\\
 &\qquad+\dfrac{-0.69q-1+(1+1.69q)\cdot0.12245}{q}>0.0027 .
 \end{aligned}
\]
The estimates for $h=h_{-69/100}$ in the proof of
\eqref{eq:shortorder} give $K_-'(1)=h(1)+h'(1)<0$ and
$K_-(17/10)<0$. Thus $K_-'(\xi)>0$ for some $17/10<\xi<q$.
By \eqref{eq:Aprime} and Lemma~\ref{lem:J}, the function
$e^tK_-'(t)=J_1(t)-1-69/100$ is strictly convex. Its secant
from $1$ to $\xi$ has positive slope, so $K_-'(t)>0$ for
$t\geq\xi$. This proves the claimed lower bound.

Since $K_\beta\geq0$ and $\beta-\alpha<0.006$, we have
$K_\alpha=K_\beta-(\beta-\alpha)w_1\geq-0.006$ everywhere.
Also $K_\alpha\geq K_-$, and \eqref{eq:Tbounds} gives
$K_\alpha(t)>1+\alpha-1/t>0.31-1/t$.
Separating the unit atom in \eqref{eq:volterra}, we obtain
\[
 \begin{aligned}
 tD_\alpha(t)&\geq K_\alpha(t)-0.006\bigl(N_\alpha(t)-1\bigr)\\
 &>\begin{cases}
 0.0027-0.006\cdot0.35=0.0006,&q\leq t\leq4,\\
 0.06-0.006\cdot2=0.048,&4\leq t\leq25 .
 \end{cases}
 \end{aligned}
\]
Since $t_*\in I$ and $D_\alpha(t_*)=0$, we have $t_*<q$.
For $b=\alpha$, the only minimizer of $R(\alpha,\cdot)$ is $t_*$
by Theorem~\ref{thm:contact} and $\dot D_\alpha>0$.
For $\alpha<b\leq b_0$ the upper bounds for $t^2\delta^2N_b(t)/2$
on the two intervals are $0.0003888$ and $0.03375$, respectively. Since $H_b(t)<\mathcal C(t)\delta^2<t\delta^2/2$,
we have $D_\alpha(t)>\dot D_b(t)H_b(t)$ throughout $[q,25]$.
The identity for $\delta-R(b,t)$ preceding \eqref{eq:csqueeze}
now gives $R(b,t)>\delta$ there, as required.

\smallskip
\noindent\emph{The error bound.}
By \eqref{eq:csqueeze} and $t_b<q$,
\[
 0<\delta-s(b)\leq H_b(t_b)<\mathcal C(q)\delta^2 .
\]
The lower bound for $e^{-q}$ gives $e^q-1<7.17$. Since
$e^y-2+e^{-y}\geq y^2+y^4/12$, we have
\[
 \begin{aligned}
 \mathcal C(q)
 &=\int_0^q v(y)\dd y-\dfrac1{e^q-1}
                    \int_0^q\dfrac{e^y-2+e^{-y}}y\dd y\\
 &<P_7(q)-\dfrac{q^2/2+q^4/48}{7.17}<\dfrac{999}{1000}.
 \end{aligned}
\]
Taking $b=b_n$ gives $0<e_{n+1}<\mathcal C(q)e_n^2<e_n^2$.
Iteration from $e_0<3/500$ yields
$0<e_n\leq e_0^{2^n}<(3/500)^{2^n}$, proving \eqref{eq:cmsharp}.
\end{proof}

\smallskip
\noindent\emph{Numerical illustration.}
For $a=c=1$, solving the system \eqref{eq:stationaryCM} gives
\[
 \alpha_1(1)\approx-0.685479588632,\qquad
 t_*\approx1.663500354112,\qquad
 \dfrac{\ddot D_\alpha(t_*)}{2\dot D_\alpha(t_*)}\approx0.772124127394 .
\]
The second stationary point of $D_\alpha$ is near $6.27314434$.
For these approximations we inverted $F_b(z)-1$ by Talbot's method
\cite{Talbot} and repeated the calculation by the method of
de~Hoog, Knight and Stokes \cite{deHoog}. We used
$\log\Gamma(1+z)/z-\log z+(z+b)(\log(z+1)-\log z)$ for the
logarithm of $F_b$, with branches real on the positive axis.
For $t>0$ we used the identity
$t^2D_b'(t)=\mathcal L^{-1}[2F_b'(z)+zF_b''(z)](t)$,
which follows by integration by parts. For the first and second derivatives in $b$ we inverted
$F_b(z)(\log(z+1)-\log z)^j$, $j=1,2$. Newton's method for the
two equations, started at $(-0.685,1.66)$ with 34 decimal digits
of working precision, gave the same displayed digits with both
inversions. These values illustrate the theorem. Its bounds assume exact minima
and do not depend on numerical inversion.

\smallskip
\noindent\emph{Replacing the minimum by an integral.}
The logarithmic integral used below is the normalized form of the
smoothing approximation studied by Lin, Xu and Ye \cite[\S\,5]{LXY}.
A suitable choice of its exponent preserves the asymptotic constant
in \eqref{eq:cmasymptotic}. The estimates are for exact integrals.
Since $p_2=10^{128}$, the choice below is intended to quantify
the effect of replacing a minimum by an integral. A numerical
implementation would also have to bound the quadrature error.

\begin{corollary}\label{cor:integral}
For $b\geq\alpha$ and $p>0$ put
\[
 S_p(b)=-\dfrac1p\log\left(\dfrac1{|I|}
                  \int_I e^{-pR(b,t)}\dd t\right).
\]
Let $\varepsilon_n=10^{-4\cdot4^n}$, $p_n=\varepsilon_n^{-2}$ and
\begin{equation}\label{eq:cmintegral}
 c_0=-\dfrac{171}{250},\qquad
 c_{n+1}=c_n-S_{p_n}(c_n)+\varepsilon_n .
\end{equation}
Then $0<c_n-\alpha<(3/50)10^{-2^n}$ for every $n\geq0$, and
\eqref{eq:cmasymptotic} holds with $e_n$ replaced by $c_n-\alpha$.
\end{corollary}

\begin{proof}
We estimate $|R_t|$ on $[\alpha,0)\times I$. With $d=1+b$ and $a=1$,
\eqref{eq:stfactor} gives
\[
 \int_{[0,\infty)}\dfrac{\omega_b(\dd s)}{1+s}
 =\mathcal G_b(1)-1=\dfrac{2^{1+d}}{1+d}-1\leq3 .
\]
Since $b\geq\alpha$, \eqref{eq:gconv} yields $0\leq D_b\leq g_b$.
For $t\in I$ we have $t\geq e^{-4}>1/64$ and
\[
 (1+s)e^{-st}\leq1+1/t,\qquad
 s(1+s)e^{-st}\leq1/t+4/t^2,\qquad
 (1+s)\int_0^{25}e^{-su}\dd u\leq26.
\]
For the last inequality, the integral is at most $25$ and its
product with $s$ is at most $1$. Integrating these estimates against
$\omega_b(\dd s)/(1+s)$ gives $g_b(t)\leq195$,
$|g_b'(t)|\leq3(64+4\cdot64^2)$ and $\int_0^{25}g_b\leq78$.
By \eqref{eq:gconv}, $|D_b'|\leq|g_b'|+dg_b+D_b<50000$.
Using $1/(1+t)\leq v(t)\leq1$ and $|v'|\leq1/2$ in
$\dot D_b=v+v*D_b$ and $(\dot D_b)'=v'+D_b+v'*D_b$, we obtain
\[
 1/26\leq\dot D_b\leq79,\qquad |(\dot D_b)'|<240,\qquad
 |R_t|\leq50000\cdot26+200\cdot240\cdot26^2<10^8.
\]

For $p\geq1$ choose an interval of length $1/(10^8p)$ in $I$ with
one endpoint at a minimizer. On this interval $R(b,t)\leq s(b)+1/p$.
Restricting the integral to this interval for the lower estimate
and using $R(b,t)\geq s(b)$ on $I$ for the upper estimate gives
\[
 \dfrac{e^{-ps(b)-1}}{25\cdot10^8p}
 \leq \dfrac1{|I|}\int_I e^{-pR(b,t)}\dd t
 \leq e^{-ps(b)} .
\]
Taking logarithms yields
\[
 0\leq S_p(b)-s(b)\leq\dfrac{1+\log(25\cdot10^8p)}p .
\]
For $p=\varepsilon^{-2}$ and $0<\varepsilon\leq10^{-4}$ the last
bound is at most $\varepsilon/2$. Indeed,
$\varepsilon(1+\log(25\cdot10^8/\varepsilon^2))$ is increasing
on this interval and is less than $1/2$ at the right endpoint.

Put $E_n=c_n-\alpha$ and $q_n=10^{-2^n}$. Whenever $\alpha<c_n<0$,
the new iterate $c_{n+1}$ exceeds $c_n-s(c_n)$ by an amount between
$\varepsilon_n/2$ and $\varepsilon_n$. The one-step estimate in the
proof of Theorem~\ref{thm:quadratic} therefore gives
\[
 \varepsilon_n/2\leq E_{n+1}\leq\mathcal C_{25}E_n^2+\varepsilon_n
                    \leq4E_n^2+\varepsilon_n .
\]
Now $E_0<(3/50)q_0$, $\varepsilon_n\leq q_n^2/100$ and
$4(3/50)^2+1/100=61/2500<3/50$.
Since $q_{n+1}=q_n^2$, induction gives $0<E_n<(3/50)q_n$ and
$c_n<0$ for every $n$. Finally, $\varepsilon_{n+1}=\varepsilon_n^4$
and $E_{n+1}\geq\varepsilon_n/2$ imply
$\varepsilon_{n+1}/E_{n+1}^2\leq4\varepsilon_n^2\to0$.
The perturbation is thus $o(E_n^2)$. Applying the one-step limit
for $(E_n-s(\alpha+E_n))/E_n^2$ gives \eqref{eq:cmasymptotic}.
\end{proof}

\subsection{Quadratic convergence for general parameters}

The estimate \eqref{eq:csqueeze}
extends to the case of several points of contact in \eqref{eq:cmroot}.
Each gives a lower bound for the error after one step, regardless of
the multiplicity of the zero.

\begin{theorem}\label{thm:generaliteration}
Let $a>0$, $c\geq1$ and $\alpha=\alpha_a(c)$. With the endpoints
in \eqref{eq:cmwindow}, put
\[
 \mathcal I_{a,c}=[r_0,U_0],\qquad
 \mathcal Z=\{t\in\mathcal I_{a,c}:D_\alpha(t)=0\}.
\]
For $b\geq\alpha$ define
\[
 R(b,t)=\dfrac{D_b(t)}{\dot D_b(t)},\qquad
 s_{a,c}(b)=\min_{t\in\mathcal I_{a,c}}R(b,t).
\]
For every $z_0>\alpha$, including $z_0=a$, the sequence defined by
\[
 z_{n+1}=z_n-s_{a,c}(z_n)\qquad(n\geq0)
\]
decreases strictly to $\alpha$. The errors $\delta_n=z_n-\alpha$
satisfy
\[
 \begin{gathered}
  0<\delta_{n+1}<\mathcal C(aU_0)\delta_n^2\qquad(n\geq0),\\
  \lim_{n\to\infty}\dfrac{\delta_{n+1}}{\delta_n^2}
  =\max_{t\in\mathcal Z}\dfrac{\ddot D_\alpha(t)}{2\dot D_\alpha(t)}
  \in\bigl(0,\mathcal C(aU_0)\bigr).
 \end{gathered}
\]
\end{theorem}

\begin{proof}
Theorem~\ref{thm:cm} gives $\alpha<a$ and shows that $\mathcal Z$
is nonempty. It is compact by continuity. For $b\geq\alpha$ the
measure $\mu_b$ is nonnegative by \eqref{eq:cmcriterion} and
\eqref{eq:cmseries}. Its density is positive on $(0,r_0]$ by
Lemma~\ref{lem:cmbracket} at $b=\alpha$ and on all of $\pos$ by
\eqref{eq:cmimprove} for $b>\alpha$.

Comparing the coefficients of $u$ and $u^2$ in
\eqref{eq:cmincrement}, as in Lemma~\ref{lem:cmdens}, gives
\[
 \dot D_b=v_a*\mu_b,\qquad \ddot D_b=(v_a*v_a)*\mu_b .
\]
Both derivatives are strictly positive for $t>0$ since
$\mu_b((0,t))>0$. With $v_a(0)=a$ by continuity, we have
$v_a(t)=a v(at)$. The substitution $u=ay$
in the convolution gives
\[
 (v_a*v_a)(t)=a\int_0^{at}v(u)v(at-u)\dd u
             =2\mathcal C(at)v_a(t).
\]
Thus the least constant $B$ in $(v_a*v_a)(t)\leq2Bv_a(t)$ on
$[0,U_0]$ is $\mathcal C(aU_0)$, since $\mathcal C$ is strictly
increasing by the proof of Theorem~\ref{thm:quadratic}. Moreover,
\[
 \ddot D_b(t)
 =2\int_{[0,t]}\mathcal C\bigl(a(t-y)\bigr)v_a(t-y)\,\mu_b(\dd y)
 <2\mathcal C(at)\dot D_b(t)\qquad(t>0),
\]
since $\mathcal C(a(t-y))<\mathcal C(at)$ on $(0,t)$ and
$\mu_b((0,t))>0$.

On $\mathcal I_{a,c}$ we have
$\dot D_b\geq\dot D_\alpha\geq\min_{\mathcal I_{a,c}}\dot D_\alpha>0$.
By Lemma~\ref{lem:cmdens}, $R$ is jointly continuous. Compactness
of $\mathcal I_{a,c}$ then gives continuity of $s_{a,c}$ on
$[\alpha,\infty)$. We have $s_{a,c}(\alpha)=0$ and
$s_{a,c}(b)>0$ for $b>\alpha$.
Fix $b=\alpha+\delta$ with $\delta>0$. Integration by parts gives
\[
 \delta-R(b,t)=H_b(t)-\dfrac{D_\alpha(t)}{\dot D_b(t)},\qquad
 H_b(t)=\int_\alpha^b(x-\alpha)
                \dfrac{\ddot D_x(t)}{\dot D_b(t)}\dd x .
\]
Since $\dot D_x(t)\leq\dot D_b(t)$ for $\alpha\leq x\leq b$, the
convolution bound gives $0<H_b(t)<\mathcal C(at)\delta^2$.
Choose any minimizer $t_b$ of $R(b,\cdot)$ on $\mathcal I_{a,c}$.
Evaluating the identity first on $\mathcal Z$ and then at $t_b$,
where $D_\alpha(t_b)\geq0$, yields
\[
 0<\max_{t\in\mathcal Z}H_b(t)\leq\delta-s_{a,c}(b)
 \leq H_b(t_b)<\mathcal C(aU_0)\delta^2.
\]
In particular, $\alpha<b-s_{a,c}(b)<b$. This proves the error
bound and shows that the iterates decrease to a limit at least
$\alpha$. By continuity $s_{a,c}$ vanishes at the limit, which
must therefore equal $\alpha$.

Substituting $x=\alpha+u\delta$ gives
\[
 \dfrac{H_b(t)}{\delta^2}
 =\int_0^1u\,\dfrac{\ddot D_{\alpha+u\delta}(t)}
                        {\dot D_{\alpha+\delta}(t)}\dd u
 \longrightarrow p(t)=\dfrac{\ddot D_\alpha(t)}{2\dot D_\alpha(t)}
 \qquad(\delta\downarrow0).
\]
Convergence is uniform on $\mathcal I_{a,c}$ by the positive lower
bound for the denominator and uniform continuity of the derivatives
on $[\alpha,\alpha+1]\times\mathcal I_{a,c}$.
Every accumulation point $t_0$ of $t_b$ as $b\downarrow\alpha$
belongs to $\mathcal Z$, since $R(b,t_b)=s_{a,c}(b)\to0$ implies
$R(\alpha,t_0)=0$ by joint continuity. Thus every subsequential
limit of $H_b(t_b)/\delta^2$ is $p(t_0)$ for some $t_0\in\mathcal Z$,
by compactness and uniform convergence. On the other hand,
$\max_{\mathcal Z}H_b/\delta^2\to\max_{\mathcal Z}p$. The two bounds
for $\delta-s_{a,c}(b)$ now give the asserted limit on taking $b=z_n$.
At every point of $\mathcal Z$ we have
$0<p(t)<\mathcal C(at)\leq\mathcal C(aU_0)$. The maximum is attained,
so the order of convergence is exactly two. When $0<a\leq1$,
Theorem~\ref{thm:contact} gives $\mathcal Z=\{t_{a,c}\}$, so the
maximum reduces to $p(t_{a,c})$.
\end{proof}

\section{The reciprocal and comparison with earlier results}\label{sec:comparison}

\subsection{The logarithmic threshold for the reciprocal}
For $a>0$, denote by $m_a$ the unique minimizer of $J_a$ in
Section~\ref{sec:maximum}, and put
\[
 \Psi_{a,b}(t)=A_a(t)-bw_a(t),\qquad W_a(t)=e^{at}A_a(t).
\]
The infimum of $\Psi_{a,b}$ is either its limit $-b$ at infinity
or a strictly smaller value attained at a finite point. The transition
occurs at $b=-\min_{t>0}W_a(t)$.

\begin{theorem}\label{thm:recip}
If $a=0$, then $1/F_{a,b,c}\in\LC$ if and only if $c\leq0$.
If $a>0$, the equation $A_a'(z)+aA_a(z)=0$ has a unique positive
solution $z_a$, with $0<z_a<m_a$. Put
\[
 b_{\rm r}(a)=-W_a(z_a)\in(-1,0).
\]
Then $1/F_{a,b,c}\in\LC$ if and only if $c\leq\gamma_a(b)$, where
\begin{equation}\label{eq:gamma}
 \gamma_a(b)=
 \begin{cases}
 -b,& b\geq b_{\rm r}(a),\\[2pt]
 \Psi_{a,b}(t_-),& b<b_{\rm r}(a).
 \end{cases}
\end{equation}
For $b<b_{\rm r}(a)$, the equation $J_a(t)=a^2-ab$ has a unique solution
$t_-$ in $(0,z_a)$, and $\gamma_a(b)<-b$. In all cases the same
criteria hold for $\LC_{\mathrm{s}}$.
\end{theorem}

\begin{proof}
For $a=0$, Lemma~\ref{lem:criterion} reduces the condition to
$c\leq\inf T=0$. For $a>0$ it gives $c\leq\inf_{t>0}\Psi_{a,b}(t)$.
The definition of $W_a$ and \eqref{eq:Aprime} yield
\begin{equation}\label{eq:contact}
 \Psi_{a,b}(t)+b=e^{-at}\bigl(W_a(t)+b\bigr),\qquad
 \Psi_{a,b}'(t)=e^{-at}\bigl(a^2-ab-J_a(t)\bigr).
\end{equation}
To locate the minimum of $W_a$, put $V_a=e^{-at}W_a'=A_a'+aA_a$.
Differentiating \eqref{eq:Aprime} gives the first of the relations
\[
 V_a'(t)=-e^{-at}J_a'(t),\qquad V_a(0+)=-\infty,\qquad
 V_a(\infty)=0 .
\]
The limit at zero follows from Lemma~\ref{lem:P} and \eqref{eq:Aint}.
At infinity both $A_a$ and $A_a'$ tend to zero by \eqref{eq:Tbounds}
and \eqref{eq:Aint}. Since $J_a'$ changes sign from negative to
positive at $m_a$, the function $V_a$ increases strictly on $(0,m_a)$
and decreases strictly to zero on $(m_a,\infty)$. In particular,
$V_a>0$ on $[m_a,\infty)$ and $V_a$ has precisely one zero $z_a$
in $(0,m_a)$. As $W_a'$ has the sign of $V_a$, the unique minimum
of $W_a$ occurs at $z_a$ and satisfies $0<W_a(z_a)<W_a(0+)=1$.

Suppose first that $b\geq b_{\rm r}(a)$. Then $W_a(t)+b\geq0$, so
\eqref{eq:contact} gives $\Psi_{a,b}(t)\geq-b$ for all $t>0$.
The limit at infinity shows that the infimum is $-b$. For
$b=b_{\rm r}(a)$ this value is also attained at $z_a$.

If $b<b_{\rm r}(a)$, then $\Psi_{a,b}(z_a)<-b$. Moreover, $V_a(z_a)=0$
and \eqref{eq:Aprime} give
\[
 J_a(z_a)=a^2-ab_{\rm r}(a)<a^2-ab .
\]
The function $J_a$ decreases strictly to its minimum at $m_a$
and then increases strictly, tending to infinity at both ends of
$\pos$. Hence $J_a(t)=a^2-ab$ has exactly two solutions, ordered
as $t_-<z_a<m_a<t_+$. By \eqref{eq:contact}, $\Psi_{a,b}$ decreases
on $(0,t_-)$, increases on $(t_-,t_+)$ and decreases to $-b$ on
$(t_+,\infty)$. Since $\Psi_{a,b}(t_-)<\Psi_{a,b}(z_a)<-b$, the global
minimum is $\Psi_{a,b}(t_-)$. Lemma~\ref{lem:criterion} gives strictness
in each case.
\end{proof}

Both endpoint limits of $\Psi_{1,-1}$ equal $1$, but its minimum
is strictly smaller since $-1<b_{\rm r}(1)$. Numerically,
$z_1\approx0.098111476$, $b_{\rm r}(1)\approx-0.959052590$ and
$\gamma_1(-1)\approx0.962688180$.

\subsection{Comparison with Guo and Qi}\label{sub:gq}
We write $p$ for the exponent $r$ in the function
$f_{a,b,c,r}=F_{a,b,c}^{\,r}$ of Guo and Qi \cite{GQ09}.
For $a>0$ and $p\ne0$, their Theorem~1 states that $F_{a,b,c}^{\,p}\in\CM$ implies $pc\geq\max\{p,-bp\}$.
When $p>0$, their sufficient conditions for
$F_{a,b,c}^{\,p}\in\LC$ \cite[Theorem~2]{GQ09} read
\[
 c\geq
 \begin{cases}
  1+2a-b,& b\leq a,\\
  1+2a-b+(b-a)e^{-a/(b-a)},& b>a.
 \end{cases}
\]
At $b=0$ these conditions reduce to $c\geq1+2a$, whereas
\eqref{eq:bounds} shows that $c=1$ suffices throughout $0<a\leq1$.
For $b=0$ and $c=1$, Corollary~\ref{cor:astar} gives the exact range
$0<a\leq a_*(0,1)$ for logarithmic complete monotonicity among
positive $a$. For ordinary complete monotonicity of the product itself
($p=1$), Theorem~\ref{thm:cm} gives the sharp conditions $c\geq1$ and
$b\geq\alpha_a(c)$.

For $p<0$, Guo and Qi \cite[Theorems~3 and~4]{GQ09} proved that
$c\leq-2a$ suffices for logarithmic complete monotonicity when
$b\leq2a$, and that $c\leq-b$ is necessary and sufficient when
$b>2a$. At $b=2a$ their necessary condition gives $c\leq-2a$,
so the two bounds agree. For $b\geq0$, the sufficiency of $c\leq-b$
also follows from the factorization
\[
 \dfrac1{F_{a,b,c}(x)}
 =x^{b+c}(x+a)^{-b}\dfrac1{G_0(x)}
                  \left(1+\dfrac ax\right)^{-x}.
\]
Indeed, $b\geq0$ and $b+c\leq0$ put the first two factors in $\LC$.
The third belongs to $\LC$ by \cite[Theorems~3 and~4]{QG10}.
With $y=x/a$, the last factor is the $a$th power of the Stieltjes
transform $(1+1/y)^{-y}$ of \cite[p.~84]{QGC06}. Both positive powers
and dilations preserve $\LC$. Theorem~\ref{thm:recip} extends the
criterion $c\leq-b$ to $b_{\rm r}(a)\leq b<0$ and gives the strictly smaller
upper bound $\gamma_a(b)$ for $b<b_{\rm r}(a)$.

The kernel $\rho=\rho_{a,b,c}$ in Guo and Qi \cite[Lemma~3]{GQ09}
is related to $K$ by
\begin{equation}\label{eq:rho}
 \begin{aligned}
 \rho(t)&=b+c-\bigl[a(b-a)t+b-2a\bigr]e^{-at}
                -\dfrac{2w_a(t)}t-\dfrac{t}{e^t-1}\\
        &=K(t)-tK'(t).
 \end{aligned}
\end{equation}
In fact, \eqref{eq:Tbounds} gives $T(t)-tT'(t)=t/(e^t-1)$, and
$(w_a(t)/t)'=ae^{-at}/t-w_a(t)/t^2$. Substitution in \eqref{eq:K}
proves \eqref{eq:rho}. As $K$ is bounded, $K(t)/t\to0$ at infinity,
and integration yields
\begin{equation}\label{eq:recover}
 \left(\dfrac{K(t)}t\right)'=-\dfrac{\rho(t)}{t^2},
 \qquad
 K(t)=t\int_t^\infty\dfrac{\rho(u)}{u^2}\dd u .
\end{equation}
It follows that $\rho\geq0$ implies $K\geq0$. The converse fails
at every sharp logarithmic threshold. Indeed, let $a>0$, $c\geq1$
and $b=\beta_a(c)$. At $\tau=\tau_a(c)$, \eqref{eq:double} gives
\[
 \rho(\tau)=0,\qquad \rho'(\tau)=-\tau K''(\tau)<0.
\]
Hence $\rho$ is negative immediately to the right of $\tau$, although
$K$ is nonnegative on $\pos$.

By \eqref{eq:recover}, the condition $\rho\geq0$ is equivalent to
$K(t)/t$ being nonincreasing. Either of the assumptions $F\in\St$
and $\log F\in\St$ implies the stronger property that $K(t)/t$ is
completely monotone. Indeed, the proof of Theorem~\ref{thm:st} gives
$\eta\geq0$ almost everywhere, and \eqref{eq:inverse} expresses
$K(t)/t$ as its Laplace transform. Since $K$ is not identically zero,
this transform is strictly positive. The double zero at $\tau$ thus
excludes both Stieltjes properties when $a>0$ and $b=\beta_a(c)$.

\subsection{The conditions of Qi, Chen and Cheung}
For $a\geq0$ and $b,c\in\R$, the two assertions of Qi, Chen and
Cheung \cite[Theorem~1.1, p.~437]{QCC} read, in their notation,
\begin{quote}
\textquotedblleft The functions
\[
 \begin{cases}
 F_{a,b,c}(x)&\text{for }2a\leq3b\leq-3c,\\
 1/F_{a,b,c}(x)&\text{for }2a\leq3b\text{ and }1+2b+c\geq0
 \end{cases}
\]
are logarithmically completely monotonic in $(0,\infty)$.''
\end{quote}
Both implications, as printed, admit counterexamples. They are
also quoted in the introduction to \cite{GQ09}. Take $a=b=1$. For every $c$ we have
$F_{1,1,c}(1)=4$, while
\[
 F_{1,1,-2}(2)=\dfrac{27\sqrt2}{2}>4,\qquad
 F_{1,1,1}(2)=\dfrac{27\sqrt2}{16}<4.
\]
For $c=-2$ the first hypothesis holds, yet the value of $F$ at $2$
exceeds its value at $1$. For $c=1$ the second hypothesis holds,
and the same comparison applies to $1/F$. In each case the function
in question fails to be nonincreasing. The two triples also violate
the necessary condition of \cite[Theorem~1]{GQ09} for $p=1$ and
$p=-1$, respectively.

The sign in the first assertion can be traced to the argument
following (21) in \cite[pp.~441--442]{QCC}. For $n\geq2$, write
$Y_n(x)=(-1)^n x^{n+1}(\log F)^{(n)}(x)$. In our notation,
\[
 Y_n'(x)=x^n\int_0^\infty t^{n-1}e^{-xt}\rho(t)\dd t,\qquad
 Y_n(0+)=0.
\]
The derivative identity is the case $p=1$ of the formula used by
Guo and Qi \cite[proof of Theorems~2 and~3]{GQ09}.
For a direct derivation, multiply \eqref{eq:moment} by $x^{n+1}$,
differentiate in $x$ and integrate by parts in $t$.
The bound $|Y_n(x)|\leq x\Gamma(n)\|K\|_\infty$ gives the stated
limit. Under the first hypothesis, $Y_n$ is shown in \cite{QCC} to
be decreasing. Together with $Y_n(0+)=0$, this yields $Y_n\leq0$,
the sign for the reciprocal. The opposite inequality is used in the
passage to (22) of \cite{QCC}.

\begin{corollary}\label{cor:correct}
Let $a>0$ and $b\geq a/2$. Then
\[
 F_{a,b,c}\in\LC_{\mathrm{s}}\ \Longleftrightarrow\ c\geq1,
 \qquad
 1/F_{a,b,c}\in\LC_{\mathrm{s}}\ \Longleftrightarrow\ c\leq-b .
\]
In particular, both equivalences hold throughout the range $2a\leq3b$.
\end{corollary}

\begin{proof}
For $c\geq1$, the strict bound $\beta_a(c)<a/2$ gives
$b>\beta_a(c)$. The first equivalence follows from
Theorem~\ref{thm:main}. For the second, $b\geq a/2>0>b_{\rm r}(a)$,
so Theorem~\ref{thm:recip} gives $\gamma_a(b)=-b$.
\end{proof}

Thus, for $a>0$, the first hypothesis of \cite[Theorem~1.1]{QCC}
does imply logarithmic complete monotonicity of $1/F$. The second
hypothesis alone suffices for neither $F$ nor $1/F$. For instance,
$a=b=1$ and $c=0$ satisfy it, but Corollary~\ref{cor:correct}
excludes both functions.

\smallskip
\noindent\textit{The auxiliary function.}
For the same parameter domain, Qi, Chen and Cheung
\cite[Corollary~1.2, pp.~437--438]{QCC} state that $\varphi_{a,b,c}$
is completely monotone when $0\leq2a\leq3b$ and $1+2b+c\geq0$,
and that $-\varphi_{a,b,c}$ is completely monotone when
$2a\leq3b\leq-3c$. In our notation their function is
\begin{align*}
 \varphi_{a,b,c}(x)
  &=\psi''(x)+\dfrac{2+(b+c)x-2x^2}{x^3}
       +\dfrac{3a(2a-b)+(6a-b)x+2x^2}{(x+a)^3}\\
  &=\int_0^\infty t e^{-xt}\rho(t)\dd t ,
\end{align*}
where the integral representation follows from \eqref{eq:rho} and
differentiation of the trigamma integral. For $a>0$ and $b\geq2a/3$ we have
\begin{equation}\label{eq:phi}
 \begin{aligned}
 \varphi_{a,b,c}\text{ is completely monotone}
    &\ \Longleftrightarrow\ c\geq1,\\
 -\varphi_{a,b,c}\text{ is completely monotone}
    &\ \Longleftrightarrow\ c\leq-b .
 \end{aligned}
\end{equation}
Indeed, $w_a(t)/t=\int_0^a e^{-st}\dd s$ gives
\begin{align*}
 \rho'(t)&=-\left(\dfrac{t}{e^t-1}\right)'
       -a^2[1+(a-b)t]e^{-at}+2\int_0^a s e^{-st}\dd s\\
 &\geq-\left(\dfrac{t}{e^t-1}\right)'
       +a^2(b-2a/3)t e^{-at}>0.
\end{align*}
For the inequality, factor $e^{-at}$ out of the integral and use
$e^{(a-s)t}\geq1+(a-s)t$ on $[0,a]$. Strict positivity follows
from $b\geq2a/3$ and the strictly negative derivative of
$t/(e^t-1)$. Hence $\rho$ increases from $c-1$ to $b+c$.
In particular, $1+2b+c$ cannot be a lower bound for $\rho$ as
asserted just before (21) of \cite{QCC}.

If $c\geq1$, then $\rho\geq0$, and if $c\leq-b$, then $\rho\leq0$.
The integral representation of $\varphi_{a,b,c}$ proves sufficiency
in both parts of \eqref{eq:phi}. For necessity, the substitution
$u=xt$ gives
\[
 x^2\varphi_{a,b,c}(x)=\int_0^\infty u e^{-u}\rho(u/x)\dd u .
\]
Since $\rho$ is bounded, dominated convergence gives the limits
$c-1$ as $x\to\infty$ and $b+c$ as $x\downarrow0$. The former
must be nonnegative for $\varphi_{a,b,c}\in\CM$ and the latter
nonpositive for $-\varphi_{a,b,c}\in\CM$. At $(a,b,c)=(1,1,-2)$,
the first limit is $-3$ although $1+2b+c=1$. This contradicts the
first assertion of \cite[Corollary~1.2]{QCC}. The second assertion,
concerning $-\varphi$, follows from \eqref{eq:phi} for $a>0$.
For $a=0$ the same hypothesis gives $b\geq0$ and $c\leq-b\leq0$.
Then $\rho(t)=c-t/(e^t-1)<0$ for $t>0$, and the integral
representation again gives $-\varphi_{0,b,c}\in\CM$.

\subsection{The elementary factor and the full product}
For $a>0$ write $E_{a,b}(x)=(1+a/x)^{x+b}$. Alzer and Berg
\cite[Theorem~4]{AB02} proved that $E_{a,b}-e^a$ is completely
monotone if and only if $b\geq a/2$. Qi, Niu and Cao \cite{QNC}
obtained the same criterion for $E_{a,b}\in\LC$. Combined with
the criterion of Qi and Guo \cite{QG10} for $G_c$, this gives
$F_{a,b,c}=G_c E_{a,b}\in\LC$ whenever $c\geq1$ and $b\geq a/2$.

The same elementary factor occurs in the family of Guo, Qi and
Srivastava \cite[formula~(1)]{GQS}. Indeed, with their first
parameter denoted by $\lambda$,
\[
 f_{\lambda,a}(x)=\dfrac{e^x\Gamma(x+a)}{x^{x+a-\lambda}}
    =e^{-a}f_{\lambda,0}(x+a)\,E_{a,a-\lambda}(x).
\]
Their Theorem~1 concerns the product with a shifted gamma function.
Here the factor multiplying $E_{a,b}$ contains the variable power
$\Gamma(x+1)^{1/x}$.

Theorem~\ref{thm:main} and Proposition~\ref{prop:threshold} determine
precisely how far the product extends this range. For $a>0$ and
$c\geq1$,
\[
 F_{a,b,c}\in\LC_{\mathrm{s}}\quad\text{and}\quad E_{a,b}\notin\LC
 \quad\Longleftrightarrow\quad
 \beta_a(c)\leq b<\dfrac a2 .
\]
The interval on the right is nonempty for every such $a,c$.
In \eqref{eq:split} the contribution of $G_c$ to the bound on $b$
is $(T(t)-c)/w_a(t)$, which is strictly negative at the maximizer.

\subsection{The bound of Qi, Niu and Cao}
For $a=c=1$ write $K_b(t)=1-A_1(t)+bw_1(t)$. The sufficient
condition of Qi, Niu and Cao \cite{QNC} rests on the inequality
$q_b(t)\geq0$ for all $t>0$, where
\begin{align*}
 q_b(t)={}&(t-2)e^{2t}+(t+4)e^t-(t^2+2t+2)\\
          &+bt(e^t-1)(e^t-1-t).
\end{align*}
Specializing \eqref{eq:rho} to $a=c=1$ gives
\begin{equation}\label{eq:qnc}
 q_b(t)=te^t(e^t-1)\bigl(K_b(t)-tK_b'(t)\bigr).
\end{equation}
Thus $q_b\geq0$ implies $K_b\geq0$ by \eqref{eq:recover}.
To express their constant, put
\[
 \Delta(t)=t(e^t-1)(e^t-1-t)>0,\qquad
 \chi(t)=-\dfrac{q_0(t)}{\Delta(t)}.
\]
The function $\chi$ is the quotient in the proof of
\cite[Theorem~1]{QNC}. We use this notation to distinguish it
from $\varphi_{a,b,c}$. Since $q_b=q_0+b\Delta$, the inequality
$q_b\geq0$ on $\pos$ is equivalent to
\[
 b\geq b_{\mathrm{QNC}},\qquad
 b_{\mathrm{QNC}}=b^*=\sup_{t>0}\chi(t).
\]
As $t\downarrow0$, we have $q_0(t)=t^3/2+O(t^4)$ and
$\Delta(t)\sim t^4/2$, whence $\chi(0+)=-\infty$. At the other
endpoint, $\chi(\infty)=-1$.

Qi, Niu and Cao \cite{QNCbound} and Qi, Cao, Niu and Ujevi\'c
\cite{QCNU} obtained the upper bounds $1$ and $3/10$, respectively,
for the two-variable function
\[
 \dfrac1s\left[u-(u+s+1)\left(\dfrac{u}{1+u}\right)^{s+1}\right],
 \qquad s,u>0 .
\]
We compare the two thresholds directly by studying $\chi$.

\begin{proposition}\label{prop:QNC}
The sharp logarithmic threshold for $F_{1,b,1}$ and the sufficient
bound of Qi, Niu and Cao satisfy
\begin{equation}\label{eq:separation}
 -1<\beta_1(1)<-\dfrac23<b_{\mathrm{QNC}}.
\end{equation}
In particular, $F_{1,-2/3,1}$ is strictly logarithmically completely
monotone on $\pos$ although it fails their sufficient condition.
Moreover, $\chi$ has a unique maximizer on $\pos$.
\end{proposition}

\begin{proof}
The lower bound $\beta_1(1)>-1$ follows from \eqref{eq:bounds}.
Although \eqref{eq:shortorder} gives the stronger upper bound
$\beta_1(1)<-171/250$, the comparison with $-2/3$ admits a direct
elementary proof independent of the estimates in
Section~\ref{sec:starting}. Put
\[
 g(u)=\dfrac1u-\dfrac1{e^u-1}=1-\vartheta(u).
\]
By Lemma~\ref{lem:P}, $\vartheta(0+)=1/2$ and $\vartheta'\leq1/12$, so
$g(u)\geq1/2-u/12$ for all $u>0$.
Integrating the derivative of $-e^{-u}/u$ and using
$r(u)=e^{-u}(1+r(u))$, we obtain
\begin{align}
 e^{-t}-T(t)
 &=t\int_t^\infty e^{-u}\dfrac{g(u)}u\dd u \notag\\
 &\geq te^{-t}\left(\dfrac12\int_0^\infty
                 \dfrac{e^{-v}}{t+v}\dd v-\dfrac1{12}\right)\notag\\
 &\geq te^{-t}\left(\dfrac1{2(t+1)}-\dfrac1{12}\right).
 \label{eq:gap}
\end{align}
The last inequality is Jensen's inequality for the convex function
$v\mapsto1/(t+v)$ with respect to the probability density $e^{-v}$
on $(0,\infty)$, whose mean is $1$.

Combining \eqref{eq:split} with \eqref{eq:gap} gives
\begin{align}
 B_{1,1}(t)
 &=-1+g(t)-\dfrac{e^{-t}-T(t)}{1-e^{-t}}\notag\\
 &\leq -1+g(t)-\dfrac{t}{e^t-1}
     \left(\dfrac1{2(t+1)}-\dfrac1{12}\right)
     =:M(t).
 \label{eq:majorant}
\end{align}
The sign of $-2/3-M(t)$ is the sign of
\begin{align*}
 H(t)&=12t(1+t)(e^t-1)\left(-\dfrac23-M(t)\right)\\
     &=12t+17t^2-t^3-4(3-t)(1+t)(e^t-1).
\end{align*}
Expanding the exponential, we find
\[
 H(t)=3t^2-3t^3+
       \sum_{n=4}^\infty\dfrac{4(n^2-3n-3)}{n!}\,t^n.
\]
All coefficients in the sum are positive. Retaining the terms
through degree six gives, for $t>0$,
\begin{align*}
 \dfrac{H(t)}{t^2}
 &\geq 3-3t+\dfrac{t^2}{6}+\dfrac{7t^3}{30}+\dfrac{t^4}{12}\\
 &=\left(1-\dfrac{2t}{3}\right)^2
     \left(3+t+\dfrac{t^2}{6}\right)+\dfrac{t^3(5t+6)}{540}>0.
\end{align*}
Since $12t(1+t)(e^t-1)>0$, it follows that
$B_{1,1}(t)\leq M(t)<-2/3$ throughout $\pos$.
By Theorem~\ref{thm:main}, $B_{1,1}$ attains its maximum at
$\tau_1(1)$, so $\beta_1(1)=B_{1,1}(\tau_1(1))<-2/3$.

For the last inequality in \eqref{eq:separation}, evaluate
$q_{-2/3}$ at $t=3$. Direct substitution yields
\[
 q_{-2/3}(3)=-e^6+17e^3-25<0,\qquad
 e^3>\sum_{k=0}^{5}\dfrac{3^k}{k!}=\dfrac{92}{5}>17.
\]
Since the coefficient $\Delta(3)$ of $b$ in $q_b(3)$ is positive,
\[
 b_{\mathrm{QNC}}\geq
 \dfrac{-q_0(3)}{3(e^3-1)(e^3-4)}>-\dfrac23 .
\]
The assertion about $F_{1,-2/3,1}$ now follows from
Theorem~\ref{thm:main}.

Both endpoint limits of $\chi$ are less than $-2/3$, whereas
$\chi(3)>-2/3$. Hence $\chi$ attains its supremum on $\pos$.
To prove uniqueness, write
$q_0(t)=\sum_{n\geq3}N_nt^n/n!$ and
$\Delta(t)=\sum_{n\geq3}\Delta_nt^n/n!$. Expansion gives
\[
 N_n=(n-4)2^{n-1}+n+4,\qquad \Delta_n=n(2^{n-1}-n-1).
\]
In particular, $N_3=3$, $\Delta_3=0$ and $\Delta_n>0$ for $n\geq4$.
For $n=4,5,6$ the ratios $N_n/\Delta_n$ are $2/3,1/2,37/75$,
respectively. They increase strictly to $1$ from $n=6$ onwards.
Indeed,
\begin{align*}
 N_{n+1}\Delta_n-N_n\Delta_{n+1}
 &=2^{n-1}\bigl(2^{n+2}-n^3+2n^2-9n-16\bigr)\\
 &\quad +(n+1)(n+8)>0 ,
\end{align*}
since $2^{n+2}>n^3$ for $n\geq6$ by induction, and
$2n^2-9n-16>0$ for such $n$.

Put $Q=q_{b^*}$. The first nonzero coefficient of $Q$ is positive,
and the coefficients are eventually positive because
$N_n/\Delta_n\to1$ and $b^*>-1$. At least one coefficient must
be negative, since $Q$ vanishes at every maximizer of $\chi$.
The decrease and subsequent increase of $N_n/\Delta_n$ show that
the negative coefficients form a single block, indexed by
$j,\ldots,k$ with $j\geq4$. For $\Theta=t\,\mathrm{d}/\mathrm{d}t$,
the coefficient of $t^n$ in $(\Theta-j)(\Theta-k)Q$ is
\[
 (n-j)(n-k)(N_n+b^*\Delta_n)/n!\geq0.
\]
The coefficient for $n=3$ is strictly positive. Thus
$t^{-k}(\Theta-j)Q$ has strictly positive derivative
$t^{-k-1}(\Theta-k)(\Theta-j)Q$ on $\pos$. At every maximizer
of $\chi$, the nonnegative function $Q=\Delta(b^*-\chi)$ satisfies
$Q=Q'=0$. Consequently $t^{-k}(\Theta-j)Q$ vanishes at each such
point. Its strict increase proves uniqueness.
\end{proof}

The maximum of $\chi$ occurs numerically at $t\approx2.872946900$.
Solving $q_0'\Delta-q_0\Delta'=0$ near this point gives
$b^*\approx-0.571711770$, whereas $\beta_1(1)\approx-0.684137618$.

\section{A conjecture on the reciprocal of the shifted threshold}\label{sec:bernstein}

The exponent $d=b+c$ governs the growth of $F_{a,b,c}$ at zero.
For $a>0$ and $c>1$ let $d_a(c)$ denote the least real $d$ for
which
\begin{equation}\label{eq:shifted-family}
 G_{a,d,c}(x)=[\Gamma(1+x)]^{1/x}
       \left(1+\frac ax\right)^{x+d}(x+a)^{-c},\qquad x>0,
\end{equation}
is completely monotone. Since $G_{a,d,c}=F_{a,d-c,c}$,
Theorem~\ref{thm:cm} gives
\begin{equation}\label{eq:shifted-threshold}
 d_a(c)=c+\alpha_a(c)>ae^{-2-c/a}>0.
\end{equation}

For every $a>0$ the function $d_a$ is strictly decreasing.
Indeed, put $d=d_a(c)$ and take $h>0$. The identity
$G_{a,d,c+h}(x)=(x+a)^{-h}G_{a,d,c}(x)$ and \eqref{eq:cmintro}
give the inverse Laplace density of $e^{1-a}G_{a,d,c+h}$ as
\[
 \frac1{\Gamma(h)}\int_0^t e^{-a(t-s)}(t-s)^{h-1}
             D_{\alpha_a(c)}^{(c)}(s)\dd s .
\]
It is positive for every $t>0$, since the original density is
nonnegative and positive near zero. Thus $d$ is admissible at
$c+h$, and equality $d_a(c+h)=d$ is excluded by \eqref{eq:cmroot}.

For $0<a\leq1$ Theorem~\ref{thm:contact} gives more. The reciprocal
$B_a(c)=1/d_a(c)$ is real analytic, and \eqref{eq:contactslopes}
gives $B_a'(c)=H_c/(d_a(c)^2H_d)>0$ at every $c>1$.
We ask whether its successive derivatives alternate strictly in sign.

\begin{conjecture}\label{conj:bernstein}
For every $0<a\leq1$, $B_a$ is a Bernstein function on $(1,\infty)$
in the strict sense that
\begin{equation}\label{eq:bernstein-signs}
 (-1)^{n-1}\frac{\mathrm{d}^n}{\mathrm{d}c^n}
 \left(\frac{1}{d_a(c)}\right)>0
 \qquad(c>1,\quad n=1,2,3,\ldots).
\end{equation}
\end{conjecture}

\subsection{Consequences and the second derivative}\label{sec:curvature}
In the notation of Section~\ref{sec:intro}, \eqref{eq:bernstein-signs}
says that $u\mapsto B_a'(1+u)$ belongs to $\CM_{\mathrm{s}}$ on $\pos$.
It would follow that $u\mapsto d_a(1+u)$ belongs to $\LC_{\mathrm{s}}$.
Indeed, starting with $d_a>0$, Leibniz's rule applied to $d_a'=-B_a'd_a^2$
gives $(-1)^n d_a^{(n)}>0$ by induction. Applying the same rule to
$-(\log d_a)'=B_a'd_a$ gives $(-1)^n(\log d_a)^{(n)}>0$ for $n\geq1$.

The case $n=2$ is equivalent to $d_a d_a''>2(d_a')^2$.
Strict concavity of $B_a$ would give, for distinct $c_1,c_2>1$,
\begin{equation}\label{eq:harmonic-bound}
 d_a\left(\frac{c_1+c_2}{2}\right)
 <\frac{2d_a(c_1)d_a(c_2)}{d_a(c_1)+d_a(c_2)}.
\end{equation}
The two values of $d_a$ are distinct. Thus the harmonic mean in
\eqref{eq:harmonic-bound} is strictly smaller than the geometric
mean that log-convexity alone would give. Both bounds are conditional.

We can express the second derivative test entirely in terms of
the density. Evaluate all partial derivatives of $H$ in
\eqref{eq:tiltedCM} at $(d,c,t)=(d_a(c),c,t_{a,c})$.
Put $\lambda=H_c/H_d$ and $L_0=\partial_c-\lambda\partial_d$,
holding $\lambda$ fixed when applying $L_0$ twice.
Differentiation of $H=H_t=0$ along the contact gives
$t_{a,c}'=-L_0H_t/H_{tt}$, where the prime here denotes
differentiation in $c$. A second differentiation of $H=0$ yields
\[
 H_d d_a''+L_0^2H+2t_{a,c}'L_0H_t+(t_{a,c}')^2H_{tt}=0 .
\]
Consequently
\begin{equation}\label{eq:concavitytest}
 B_a''(c)<0
 \quad\Longleftrightarrow\quad
 \frac{(L_0H_t)^2}{H_{tt}}-L_0^2H
       >\frac{2H_c^2}{d_a(c)H_d}.
\end{equation}
The signs in \eqref{eq:contactpartials} do not determine the sign of
$L_0^2H=H_{cc}-2\lambda H_{cd}+\lambda^2H_{dd}$. We have no proof
of \eqref{eq:harmonic-bound} on the full interval, even for $a=1$.

\subsection{Two asymptotic regimes}\label{sec:twolimits}
For each fixed order we can prove \eqref{eq:bernstein-signs}
in two ranges. To justify differentiation of the asymptotic
formulas we shall solve the two contact equations with complex
parameters near the limiting solutions.

\begin{theorem}\label{thm:twoasymptotics}
Let $0<a\leq1$ and $c>1$.
\begin{itemize}
\item[(i)] Put $L=\log(1/a)$. As $a\downarrow0$,
\begin{equation}\label{eq:smallshift}
 aB_a(c)=L+(c+2)\log L-\log\Gamma(c)-c+1
          +O\left(\frac{\log L}{L}\right)
\end{equation}
uniformly on each compact subinterval of $(1,\infty)$. The
remainder satisfies the same estimate after any fixed number
of differentiations in $c$. In particular, with $\psi=\Gamma'/\Gamma$,
\begin{equation}\label{eq:trigammalimit}
           \lim_{a\downarrow0}aB_a''(c)=-\psi'(c).
\end{equation}
\item[(ii)] For fixed $a$ and each integer $n\geq0$, as $c\to\infty$,
\begin{equation}\label{eq:largeshift}
 aB_a^{(n)}(c)\sim
 \left(\prod_{j=0}^{n-1}\left(\tfrac12-j\right)\right)
       c^{1/2-n}\sqrt{\log c},
\end{equation}
where the empty product is one.
\end{itemize}
\end{theorem}

\noindent\emph{A common normalization.}
Put $z=x/a$, $u=at$ and $g(w)=\log\Gamma(1+w)/w$, with
$g(0)=-\gamma_{\rm E}$. We use the branch of $\log\Gamma(1+w)$
on $\mathbb C\setminus(-\infty,-1]$ that is real for $w>-1$.
All ordinary logarithms are principal. Set
\begin{equation}\label{eq:scaletransform}
\begin{aligned}
 A(z)&=\exp\{g(az)+\gamma_{\rm E}
            +(az+d)[\log(1+z)-\log z]\},\\
 \mathcal F(z)&=e^{\gamma_{\rm E}}a^cG_{a,d,c}(az)
            =(1+z)^{-c}A(z),\qquad \mathcal F_0(z)=(1+z)^{-c}.
\end{aligned}
\end{equation}
For real $c>1$ and $d\in\R$, \eqref{eq:cmintro} and a change of variables
give the respective inverse Laplace densities
\[
 E(u)=e^{\gamma_{\rm E}+a-1}a^{c-1}D_{d-c}^{(c)}(u/a),
 \qquad E_0(u)=e^{-u}u^{c-1}/\Gamma(c).
\]
Here $E$ depends on $a,d,c$. We write $E_u$ for its derivative with
all three parameters fixed. By Theorem~\ref{thm:contact}, a real
solution of $E=E_u=0$ with $d,u>0$ necessarily has
$d=d_a(c)$ and $u=at_{a,c}$. We shall construct such a solution
in each limit. For the Taylor and sectorial Stirling expansions see
Abramowitz and Stegun (eds.), \emph{Handbook of Mathematical
Functions} (1964), \href{https://personal.math.ubc.ca/~cbm/aands/page_256.htm}{(6.1.33)}
and \href{https://personal.math.ubc.ca/~cbm/aands/page_257.htm}{(6.1.40)}.

\subsection{The limit as \texorpdfstring{$a\downarrow0$}{a tends to zero}}
\begin{proof}[Proof of Theorem~\ref{thm:twoasymptotics}(i)]
Fix a compact subinterval of $(1,\infty)$ and allow $c$ to range
over a closed complex neighbourhood contained in
$\operatorname{Re}c>1$. All estimates below are uniform there.
Assume $|d|\leq C a/L$ for a fixed $C$ and take $\eta=1/2$.
Let $\mathcal R$ consist of the rays
$z=-\eta+\rho e^{\pm3\pi i/4}$, $\rho\geq0$, oriented towards
$-\eta$ on the lower ray and away from it on the upper one.
The jump of $\mathcal F-\mathcal F_0$ on $(-\eta,0)$ gives
\begin{equation}\label{eq:smallcontour}
 \begin{aligned}
 E(u)&=E_0(u)+\int_0^\eta e^{-su}p(s)\dd s+R(u),\\
 p(s)&=e^{g(-as)+\gamma_{\rm E}}(1-s)^{-c}
       \left(\frac{1-s}{s}\right)^{d-as}\frac{\sin\pi(d-as)}{\pi},\\
 R(u)&=\frac1{2\pi i}\int_{\mathcal R}
                    e^{uz}(\mathcal F-\mathcal F_0)(z)\dd z .
 \end{aligned}
\end{equation}

To justify the formula, the lower boundary value minus the upper
one at $-s$, divided by $2\pi i$, is $p(s)$.
On $\mathcal R$ and on large circular arcs to its right we have
\[
 |(\mathcal F-\mathcal F_0)(z)|\leq C_1 a(1+|z|)^{1-\operatorname{Re}c}.
\]
Indeed, $|e^{g(az)+\gamma_{\rm E}}-1|\leq C_2a|z|$ by the Taylor
expansion near zero, compactness and Stirling's formula away from
the negative axis. The bounded parts of the rays have $az$ near
zero. The difference $\log(1+z)-\log z$ is bounded on those parts
and is $O(1/|z|)$ at infinity. Thus the remaining exponential
factor in $A$ differs from one by $O(a)$.

For real $u>0$ the last two terms in \eqref{eq:smallcontour} may
be transformed in $u$ at any $x>0$. In fact
the integral of $|(\mathcal F-\mathcal F_0)(z)|/(x-\operatorname{Re}z)$
along $\mathcal R$ with respect to arc length is finite. Replacing $e^{uz}$ by $(x-z)^{-1}$, Cauchy's formula on
the region to the right of the rays cut along $[-\eta,0]$ gives
$(\mathcal F-\mathcal F_0)(x)$. The outer arc contributes
$O(R_1^{1-\operatorname{Re}c})$ at radius $R_1$, and the arc about
zero contributes $O(\varepsilon^{3/4})$ at radius $\varepsilon$,
since $|d|<1/4$ for small $a$. Uniqueness of Laplace transforms
proves \eqref{eq:smallcontour} for real parameters. Its right side
defines the holomorphic continuation used below. On the rays
\[
 |e^{uz}|\leq\exp\{-\eta\operatorname{Re}u
     -\rho(\operatorname{Re}u-|\operatorname{Im}u|)/\sqrt2\}.
\]
In particular $R,R_u=O(ae^{-\eta\operatorname{Re}u})$ when
$\operatorname{Re}u-|\operatorname{Im}u|\geq1$.

For bounded complex $w,\lambda$ set
\begin{equation}\label{eq:smallvariables}
 u=L+(c+2)\log L-\log\Gamma(c)+w,\qquad d=\frac{a}{u-\lambda}.
\end{equation}
Then $\operatorname{Re}u\sim L$ and $|\operatorname{Im}u|=O(\log L)$.
To expand the jump, use $|e^v-1|\leq |v|e^{|v|}$ with
$v=(d-as)\log((1-s)/s)$. On $0<s<\eta$ we obtain
\[
 p(s)=(d-as)(1+cs)+
 O\bigl((|d|+as)s^2+a^2(1+|\log s|)s^{-1/4}\bigr).
\]
For $j=0,1$, multiplication by $(-s)^j$ and integration yield
\begin{equation}\label{eq:smallexp}
 \partial_u^j(E-E_0)=(-1)^j\left[
 \frac{d\,j!}{u^{j+1}}+\frac{(cd-a)(j+1)!}{u^{j+2}}
 -\frac{ca(j+2)!}{u^{j+3}}\right]+O(aL^{-j-4}).
\end{equation}
Here the logarithmic error is $O(a^2(1+\log L)L^{-j-3/4})$,
and extending the polynomial integrals to infinity costs an
exponentially small error relative to $a$.

Substitute $d$ from \eqref{eq:smallvariables} only after taking
the partial derivative in \eqref{eq:smallexp}. Since
$u^3 E_0/a=e^{-w}(u/L)^{c+2}$ and $E_{0,u}/E_0=(c-1)/u-1$,
\[
 \frac{u^3}{a}(E,E_u)
   =(e^{-w}+\lambda-c,\,1-e^{-w})+O(\log L/L).
\]
Indeed, the contribution from the jump to the first component is
$u^2/(u-\lambda)-u+cu/(u-\lambda)-2c=\lambda-c+O(1/L)$, up to
the remainder in \eqref{eq:smallexp}. In the second it is
$-u/(u-\lambda)-2c/(u-\lambda)+2+6c/u=1+O(1/L)$.

In the coordinates $y=(w,\lambda-c+1)$ the limiting pair vanishes
at $0$ with Jacobian
$J_0=\left(\begin{smallmatrix}-1&1\\1&0\end{smallmatrix}\right)$.
Write $f$ for the scaled pair. Its error is holomorphic and uniform
on a fixed complex polydisc in $y$. Cauchy's estimates give the
same bound for its first derivatives on a smaller polydisc.
Hence $y\mapsto y-J_0^{-1}f(y)$ has derivative norm less than $1/2$
on a sufficiently small fixed ball for all large $L$.
It maps the ball into itself since its value at zero is
$O(\log L/L)$. Iteration from zero converges locally uniformly
to a holomorphic solution with $y=O(\log L/L)$.
For real $c$ the solution is real by conjugation and $u,d>0$.
It follows that $aB_a(c)=u-\lambda$, which proves
\eqref{eq:smallshift}. Applying Cauchy's estimates in $c$ on
smaller discs gives the differentiated bounds and
\eqref{eq:trigammalimit}.
\end{proof}

\subsection{The limit for large \texorpdfstring{$c$}{c}}
\begin{proof}[Proof of Theorem~\ref{thm:twoasymptotics}(ii)]
Fix $0<a\leq1$. In contrast to \eqref{eq:smallvariables}, the
relevant values of $u$ now lie near $c$. Write $u=c+\sqrt c\,q$.
Let $\mathcal V$ consist of the rays
$\xi=1+\rho e^{\pm2\pi i/3}$, $\rho\geq0$, traversed towards $1$
on the lower ray and away from $1$ on the upper ray. With
$z=\xi/\sqrt c$, inversion of \eqref{eq:scaletransform} gives
\begin{equation}\label{eq:largecontour}
 M(q,d,c):=\sqrt c\,E(c+\sqrt c\,q)
  =\frac1{2\pi i}\int_{\mathcal V}
    e^{q\xi+c(z-\log(1+z))}A(z)\dd\xi .
\end{equation}
For real $c>2$, real $d$ and $u>0$, first integrate on
$\operatorname{Re}\xi=1$. Fourier inversion applies because the
exponentially weighted density is integrable by
Lemma~\ref{lem:cmdens}, and the transform on that line is
$O(|\xi|^{1-c})$ by Stirling's formula. Rotating the two half-lines
about $1$ crosses no cut. The joining arcs of radius $R$ contribute
$O(R^{2-c})$ since $|e^{uz}|$ is bounded on them. For complex
parameters we use the integral on the right of \eqref{eq:largecontour}.

Let $|\arg c|<\pi/24$, $N=|c|$ and take $N$ large. For bounded
complex $w,\lambda$ set
\begin{equation}\label{eq:largevariables}
 q^2=\log c+4\log\log c-2\log(a\sqrt{2\pi})+2w,\qquad
 d=\frac{a}{\sqrt c\,(q-\lambda/q)} .
\end{equation}
We choose the square roots with positive real part. Then
$Q=\operatorname{Re}q\sim\sqrt{\log N}$,
$\operatorname{Im}q=O(1/Q)$ and $|d|=O_a(N^{-1/2}/Q)$.
The subscript $q$ in $M_q$ denotes differentiation at fixed $d,c$.

\smallskip
\noindent\emph{Bounds on the contour.}
The points $z$ stay in a closed sector away from the negative axis.
As $|\xi|\geq\sqrt3/2$, we have
$|\log(1+z)-\log z|=O(1+\log N)$, and the product of this difference
with $z$ is bounded. Thus $|A(z)|\leq C_a(1+|z|)$ by Stirling's
formula. Also $|e^{q\xi}|\leq e^{Q-\rho Q/4}$. For sufficiently
large $|\xi|$ we have
\[
 \operatorname{Re}\{c(z-\log(1+z))\}
 =\operatorname{Re}\left(\xi^2\int_0^1\frac{v}{1+vz}\dd v\right)
 \leq-\kappa\frac{|\xi|^2}{1+|\xi|/\sqrt N}
\]
with an absolute $\kappa>0$. Indeed, on the upper ray eventually
$2\pi/3-\pi/48\leq\arg\xi\leq2\pi/3$. The argument of $1+vz$
lies between $0$ and $\arg z$, so that an argument of
$\xi^2/(1+vz)$ lies in $[5\pi/8,4\pi/3]$. The reflected bounds
apply on the lower ray. These estimates justify holomorphy and
give exponentially small tails beyond $|\xi|=N^{1/10}$, including
when the integrand is multiplied by $\xi$.

\smallskip
\noindent\emph{The Gaussian term and the logarithm.}
For $|\xi|\leq N^{1/10}$ divide the integrand in
\eqref{eq:largecontour} by $e^{q\xi+\xi^2/2}$. The resulting factor is
\[
 \begin{aligned}
 1&+\left(\frac{a\xi}{\sqrt c}+d\right)
                 (\log\sqrt c-\log\xi)
   +\frac{\zeta(2)a\xi}{2\sqrt c}-\frac{\xi^3}{3\sqrt c}\\
  &\hspace{23mm}
   +O_a\left(\frac{(1+|\xi|)^6(1+\log N)^2}{N}\right).
 \end{aligned}
\]
Here $g(az)+\gamma_{\rm E}=\zeta(2)az/2+O_a(|z|^2)$ and
$c(z-\log(1+z))=\xi^2/2-\xi^3/(3\sqrt c)+O(|\xi|^4/N)$.
The terms added to the exponent are uniformly $o(1)$ on this
part of the contour. Since $|e^{\xi^2/2}|$ decays like
$O(e^{-\kappa_1|\xi|^2})$ on the rays for some $\kappa_1>0$,
the integrated remainder is $O_a(e^Q(1+\log N)^2/N)$, also
after insertion of $\xi$. The displayed terms may be integrated
over all of $\mathcal V$.

Put
\[
 \phi(q)=\frac{e^{-q^2/2}}{\sqrt{2\pi}},\qquad
 J(q)=-\frac1{2\pi i}\int_{\mathcal V}
                   e^{q\xi+\xi^2/2}\log\xi\dd\xi .
\]
The integral with multiplier $1$ in place of
$-\log\xi$ equals $\phi(q)$ by deformation to
$\operatorname{Re}\xi=1$ and Gaussian Fourier inversion.
A factor $\xi^j$ gives $\phi^{(j)}(q)$. In view of
\eqref{eq:largevariables} we have
\[
 \phi(q)=\frac{ae^{-w}}{\sqrt c\,(\log c)^2}.
\]
Each polynomial correction therefore contributes
$O_a(N^{-1+o(1)})$, including those containing $\log\sqrt c$.
For $j=0,1$ this leaves
\begin{equation}\label{eq:largeM}
 \partial_q^j M=\phi^{(j)}(q)+dJ^{(j)}(q)
       +\frac{a}{\sqrt c}J^{(j+1)}(q)+O_a(N^{-1+o(1)}).
\end{equation}

For $j=0,1,2$, move the contour for $J^{(j)}$ first to
$\operatorname{Re}\xi=1$ and then to $\operatorname{Re}\xi=-Q$,
retaining the jump across $[-Q,0]$. The lower boundary value of
$-\log\xi$ minus its upper boundary value is $2\pi i$. An arc of radius
$\varepsilon$ about zero contributes
$O(\varepsilon^{j+1}(1+|\log\varepsilon|))$, and the horizontal
edges vanish by Gaussian decay. At $\xi=-Q+iy$ the modulus of
the exponential is $e^{-Q^2/2-y^2/2-y\operatorname{Im}q}$. Hence
\[
 J^{(j)}(q)=\int_0^Q(-s)^j e^{-qs+s^2/2}\dd s+
 O_j\bigl((1+Q)^j(1+\log Q)e^{-Q^2/2}\bigr).
\]
On $[0,Q]$, $-Qs+s^2/2\leq-Qs/2$. Expanding
$e^{s^2/2}=1+s^2/2+O(s^4e^{s^2/2})$ and extending the
polynomial integrals to infinity gives
\begin{equation}\label{eq:largeJ}
 J^{(j)}(q)=(-1)^j\left(
 \frac{j!}{q^{j+1}}+\frac{(j+2)!}{2q^{j+3}}+O_j(Q^{-j-5})\right).
\end{equation}

\smallskip
\noindent\emph{The simultaneous zero.}
Insert $d=(a/\sqrt c)(q^{-1}+\lambda q^{-3}+O(Q^{-5}))$ into
\eqref{eq:largeM} and use \eqref{eq:largeJ}. We obtain
\[
 \begin{aligned}
 \frac{\sqrt c\,q^4}{a}M
   &=e^{-w}\frac{q^4}{(\log c)^2}+\lambda-2+O_a(Q^{-2}),\\
 \frac{\sqrt c\,q^3}{a}M_q
   &=-e^{-w}\frac{q^4}{(\log c)^2}+1+O_a(Q^{-2}).
 \end{aligned}
\]
In the first equation the terms of order $q^{-2}$ in
$(\sqrt c/a)dJ+J'$ cancel, leaving the coefficient
$\lambda+1-3$ of $q^{-4}$. In the second, the corresponding
coefficient of $q^{-3}$ is $-1+2$. The limiting pair
$(e^{-w}+\lambda-2,\,1-e^{-w})$ vanishes at $(w,\lambda)=(0,1)$ with
the same Jacobian $J_0$ as in part~(i).

The convergence is uniform on bounded complex polydiscs in
$(w,\lambda-1)$. Cauchy's estimates and the contraction argument
in part~(i) give holomorphic functions $w=o(1)$ and
$\lambda=1+o(1)$ uniformly in the sector. For real $c$ the solution
is real by conjugation, with $u,d>0$. Since $M_q=cE_u$ at fixed
$d,c$, the two equations give $E=E_u=0$. Thus $aB_a(c)$ extends
holomorphically to this sector for large $|c|$, with
\[
 aB_a(c)=\sqrt c\,(q-\lambda/q)\sim\sqrt c\,\sqrt{\log c}.
\]
For real $R\to\infty$, the functions $aB_a(Rz)/\sqrt{R\log R}$
converge uniformly to $\sqrt z$ on a fixed closed disc about $1$
inside the sector. Differentiating at $z=1$ by Cauchy's formula
proves \eqref{eq:largeshift}.
\end{proof}

\subsection{The range of derivative orders}
\begin{corollary}\label{cor:fixedsigns}
For each fixed $n\geq2$, \eqref{eq:bernstein-signs} holds on any
given compact subinterval of $(1,\infty)$ for all sufficiently
small $a>0$. For each fixed $0<a\leq1$ it also holds for all
sufficiently large $c$, with a bound that may depend on $a,n$.

More precisely, let $1<c_0<c_1$, $0<r<c_0-1$ and
$0<\kappa<1/\log(c_1/r)$. For all sufficiently small $a>0$
the signs hold simultaneously for $c\in[c_0,c_1]$ and
$2\leq n\leq\kappa\log\log(1/a)$.
\end{corollary}

\begin{proof}
The large-$c$ assertion follows from the sign of the product in
\eqref{eq:largeshift}. For $a\downarrow0$, put $L=\log(1/a)$.
Differentiating \eqref{eq:smallshift} and using the polygamma series
\cite[p.~82, formula~(3)]{QGC06} gives, for $n\geq2$,
\[
 (-1)^{n-1}aB_a^{(n)}(c)
  =(n-1)!\sum_{k=0}^\infty(c+k)^{-n}+\mathcal E_n(c).
\]
The error in \eqref{eq:smallshift} is uniform on the union of the
closed discs of radius $r$ centred on $[c_0,c_1]$, by the proof of
Theorem~\ref{thm:twoasymptotics}(i). Thus Cauchy's estimate gives
$|\mathcal E_n(c)|\leq C n!r^{-n}\log L/L$ with $C$ independent
of $n$. The leading term is at least $(n-1)!\,c_1^{-n}$, so the
relative error is bounded by $Cn(c_1/r)^n\log L/L$. For
$n\leq\kappa\log L$ this tends uniformly to zero because
$\kappa\log(c_1/r)<1$.
\end{proof}

\subsection{Numerical checks and the open question}
Since $[z^n]B_a(c-z)=(-1)^n B_a^{(n)}(c)/n!$, the conjecture
predicts a negative coefficient for every $n\geq1$. We tested
orders $1$ through $50$ at the five points
\[
 (a,c)=(1,1.3),\ (1,2),\ (1,5),\ (0.6,1.2),\ (0.1,1.2).
\]
For reproducibility, the initial pairs $(d_0,t_0)$ in the same order were
\[
 \begin{gathered}
 (0.26100651,2.66885152),\quad (0.20551349,4.42465359),\quad
 (0.13226823,10.17189829),\\
 (0.11323927,7.349669),\qquad (0.01192679,83.92296).
 \end{gathered}
\]
We inverted $G_{a,d,c}$ by the fixed Talbot rule \cite{Talbot} on
$x(\theta)=r\theta(\cot\theta+i)$, $r=2N/(5t_0)$, with the
trapezoidal nodes $\theta=j\pi/N$, $0\leq j<N$, half weight at
zero and the lower half supplied by conjugation. We kept the
nodes fixed and solved the density and derivative equations by
Newton's method. At each node $x$ the inverse transform for the
$t$-derivative has the additional multiplier $x$.

Writing $d(z)=d_a(c-z)$ and $t(z)=t_{a,c-z}$, the integrand at
$z=0$ is multiplied by
\[
 \exp\bigl\{z\log(x+a)+(d(z)-d(0))[\log(x+a)-\log x]
                        +x(t(z)-t(0))\bigr\}.
\]
At each successive order the two unknown coefficients of $d$ and
$t$ enter linearly with the same Jacobian as at order zero.
Series division then gives $1/d(z)$. We used $N=132$ with $95$
decimal digits of working precision and $N=206$ with $140$ digits.
All $250$ nonconstant coefficients were negative in both runs.
Writing $b_{n,N}$ for the coefficient obtained with $N$ nodes,
we found $\max |b_{n,132}/b_{n,206}-1|<2.3\times10^{-28}$
over these five pairs and orders $1\leq n\leq50$.
This measures agreement between the two computations and gives
no certified error bound.

Theorem~\ref{thm:contact} proves the first sign everywhere in the
conjectured range. Corollary~\ref{cor:fixedsigns} allows the number
of verified signs to grow as $a$ decreases, but its bound is finite
for each $a$. It remains to prove or disprove
Conjecture~\ref{conj:bernstein}. Even for $n=2$, we do not know
whether the inequality on the right of \eqref{eq:concavitytest}
holds throughout the stated range.

\section*{Acknowledgements}
The author is grateful to Professor Feng Qi for his careful reading
of the main results and for checking the proofs of
Theorems~\ref{thm:main}, \ref{thm:st} and~\ref{thm:cm} with the help
of an AI assistant.

\end{document}